\documentclass[11pt,a4paper,reqno]{amsart}
\usepackage[T1]{fontenc}
\usepackage{lmodern} 
\usepackage{amsmath,amssymb,mathtools,amsthm}
\usepackage{mathrsfs}
\usepackage[a4paper,margin=27mm]{geometry}
\usepackage{microtype}
\usepackage{enumitem}
\usepackage[hidelinks]{hyperref}
\numberwithin{equation}{section}
\newtheorem{theorem}{Theorem}[section]
\newtheorem{proposition}[theorem]{Proposition}
\newtheorem{lemma}[theorem]{Lemma}

\theoremstyle{definition}
\newtheorem{definition}[theorem]{Definition}
\newtheorem{remark}[theorem]{Remark}
\newtheorem*{remark*}{Remark}
\newcommand{\R}{\mathbb R}
\newcommand{\C}{\mathbb C}
\newcommand{\Z}{\mathbb Z}
\newcommand{\dd}{\,\mathrm d}
\newcommand{\Ree}{\operatorname{Re}}
\newcommand{\Imm}{\operatorname{Im}}

\newcommand{\one}{\mathbf 1}
\newcommand{\calK}{\mathcal K}

\newcommand{\ip}[2]{\langle #1,#2\rangle}
\newcommand{\Om}{\Omega_-}
\newcommand{\mc}{m_{\mathrm c}}
\newcommand{\SN}{\mathcal N}
\allowdisplaybreaks[1]
\newcommand{\Mstar}{M_\star(a)}
\newcommand{\eps}{\varepsilon}

\title[Mass-critical NLS with an inverse-square potential]{Global well-posedness and scattering for the mass-critical NLS with an inverse-square potential}
\author{Xuan Liu}
\address{School of Mathematics, Hangzhou Normal University, Hangzhou 311121, China}
\email{liuxuan95@hznu.edu.cn}
 
\hypersetup{pdftitle={Mass-critical NLS in the strict Hardy range},
	pdfauthor={Xuan Liu},bookmarksdepth=2}
\begin{document}
	\begin{abstract}
		We consider the mass-critical nonlinear Schr\"odinger equation with
		an inverse-square potential $i\partial_t u+\Delta u-a|x|^{-2}u=\pm|u|^{4/d}u$
		in dimensions $d\ge3$. For every $a>-(d-2)^2/4$, we prove global
		well-posedness and scattering for arbitrary $L^2(\R^d)$ initial data
		in the defocusing case. In the focusing case, we establish the same
		conclusion for initial data of mass strictly below that of the ground
		state for $a|x|^{-2}$ when $a<0$, or that of the free ground state
		when $a\ge0$.
	\end{abstract}
	\maketitle
	
\section{Introduction}

\subsection{The main result}

We study the Cauchy problem for the mass-critical nonlinear
Schr\"odinger equation with an inverse-square potential
\begin{equation}\label{eq:nls}
	\begin{cases}
		(i\partial_t-\mathcal L_a)u=\mu|u|^{4/d}u,
		\qquad (t,x)\in\R\times\R^d,\\
		u(0)=u_0\in L^2(\R^d),
	\end{cases}
\end{equation}
where $d\ge3$, $a>-(d-2)^2/4$, and $\mathcal L_a$ is the Friedrichs
extension of $-\Delta+a|x|^{-2}$ on
$C_c^\infty(\R^d\setminus\{0\})$.
The signs $\mu=+1$ and $\mu=-1$ correspond to the defocusing
and focusing equations, respectively.
The restriction $a>-(d-2)^2/4$ guarantees the positivity of
$\mathcal L_a$. Indeed, the associated quadratic form   is given by
\begin{equation}\label{eq:quadratic-form}
	Q(f)
	=\int_{\R^d}\left|\nabla f+\sigma\frac{x}{|x|^2}f\right|^2\dd x,
	\qquad
	\sigma:=\frac{d-2}{2}
	-\sqrt{\left(\frac{d-2}{2}\right)^2+a}.
\end{equation}
The inverse-square potential is a natural scale-invariant
perturbation of the Laplacian and arises in various
problems in mathematical physics; see \cite{KMVZZSob}
and the references therein.

We are concerned with the global dynamics of solutions to
\eqref{eq:nls} with $L^2$ initial data. To state our main result
precisely, we first recall the notions of strong solution and blowup.

\begin{definition}[Strong solution]
	A function $u:I\times\R^d\to\C$, defined on a nonempty
	open interval $I$, is  called a strong $L^2$ solution of
	\eqref{eq:nls} if, for every compact interval $J\subset I$,
	\begin{equation*}
		u\in C_tL_x^2(J\times\R^d)
		\cap L^{\frac{2(d+2)}d}_{t,x}(J\times\R^d),
	\end{equation*}
	and, for all $t,t_0\in I$,
	\begin{equation*}
		u(t)=e^{-i(t-t_0)\mathcal L_a}u(t_0)
		-i\mu\int_{t_0}^t
		e^{-i(t-s)\mathcal L_a}(|u(s)|^{4/d}u(s))\dd s.
	\end{equation*}
	The interval $I$ is the lifespan of $u$.
	The solution is maximal-lifespan if it cannot be extended
	to a larger interval, and global if $I=\R$.
\end{definition}

\begin{definition}[Blowup]\label{def:blowup}
	Let $u$ be a solution of \eqref{eq:nls} with lifespan $I$, and fix $t_0\in I$.
	We say that $u$ \emph{blows up forward in time} if
	\[
	\|u\|_{L^{\frac{2(d+2)}d}_{t,x}
		([t_0,\sup I)\times\R^d)}=\infty.
	\]
	Similarly, $u$ \emph{blows up backward in time} if
	$\|u\|_{L^{\frac{2(d+2)}d}_{t,x}
		((\inf I,t_0]\times\R^d)}=\infty$.
\end{definition}

On their lifespan, solutions to \eqref{eq:nls} conserve the mass:
\[
M(u(t)):=\int_{\R^d}|u(t,x)|^2\dd x
=\int_{\R^d}|u_0(x)|^2\dd x=M(u_0).
\]
Moreover, equation \eqref{eq:nls} is mass-critical in the sense
that the scaling  
\[
u(t,x)\longmapsto\lambda^{d/2}u(\lambda^2t,\lambda x),
\qquad\lambda>0,
\]
preserves both the equation and the mass.
Thus $L^2(\R^d)$ is the natural critical space for \eqref{eq:nls}.

Combining the Strichartz estimates for $e^{-it\mathcal L_a}$
established in \cite{BPST,BPSTDecay,BM,ZZ} with the standard
contraction mapping argument, 
we obtain local well-posedness for \eqref{eq:nls} in $L^2(\R^d)$;
see Proposition~\ref{prop:local} below for details.
Moreover, if $\|u_0\|_2$ is sufficiently small, then the solution
is global and scatters in both time directions.
Here scattering means that there exist $u_\pm\in L^2(\R^d)$
such that
\begin{equation}\label{eq:scattering}
	\lim_{t\to\pm\infty}
	\|u(t)-e^{-it\mathcal L_a}u_\pm\|_2=0.
\end{equation}

In this paper, we are interested in the large-data $L^2$
theory for \eqref{eq:nls}.
For the free equation ($a=0$), Dodson established global
well-posedness and scattering for arbitrary $L^2$ initial data
in the defocusing case \cite{Dodson,DodsonOne,DodsonTwo}
and for initial data with mass strictly below that of the
ground state $Q_d$ in the focusing case \cite{DodsonFocus},
where $Q_d$ is the unique positive radial $H^1(\R^d)$
solution of
\[
-\Delta Q_d+Q_d=Q_d^{1+4/d}.
\]
In dimensions $d\ge3$, Dodson's result reads as follows.
\begin{theorem}[\cite{Dodson,DodsonFocus}]\label{thm:dodson-free}
	Let $d\ge3$, $\mu\in\{+1,-1\}$, and $v_0\in L^2(\R^d)$.
	Assume in addition that $M(v_0)<M(Q_d)$ if $\mu=-1$.
	Then the Cauchy problem
	\[
	(i\partial_t+\Delta)v=\mu|v|^{4/d}v,
	\qquad v(0)=v_0,
	\]
	has a unique global strong solution that scatters in $L^2$
	in both time directions and satisfies
	\[
	\|v\|_{L_{t,x}^{\frac{2(d+2)}d}(\R\times\R^d)}
	\le C_{d,\mu}(M(v_0)).
	\]
\end{theorem}

It is natural to ask whether Theorem~\ref{thm:dodson-free}
extends to the equation (\ref{eq:nls}) with an inverse-square potential.
The presence of the potential introduces several new
difficulties. While the mass-critical scaling is preserved,
spatial translation and Galilean invariance are lost.
Furthermore, the potential has the same scaling as the
Laplacian and thus cannot be treated as a lower-order
perturbation by rescaling. In the focusing case, the
presence of the potential also affects the mass threshold
for global well-posedness and scattering.

To identify the appropriate mass threshold, we recall
the sharp Gagliardo--Nirenberg inequality
\eqref{eq:sharp-GN} associated with $\mathcal L_a$.
For $-(d-2)^2/4<a<0$, the sharp constant is attained
by a positive radial function $Q_a\in H^1(\R^d)$,
which can be normalized to solve
\[
\mathcal L_aQ_a+Q_a=|Q_a|^{4/d}Q_a.
\]
We refer to \cite{CsoboGenoud,Dinh} for the variational
characterization of $Q_a$ and to
\cite[Section~6]{MNNHardy} and
\cite[Theorem~1.1]{YZZIntercritical} for its uniqueness.
A comparison of the sharp Gagliardo--Nirenberg constants
for $a<0$ and $a=0$ shows that $M(Q_a)<M(Q_d)$.

For $a>0$, the quadratic form increases, but translating
a free optimizer to spatial infinity makes the potential
energy tend to zero. Consequently, the sharp
Gagliardo--Nirenberg constant coincides with that of the
free equation but is not attained in $H^1(\R^d)$;
see \cite[Theorem~4.1]{Dinh}.
Thus, the attractive potential lowers the mass threshold,
whereas the repulsive potential leaves it unchanged.

To state the scattering result for both signs of the nonlinearity,
we write $Q_0=Q_d$ and set
\begin{equation}\label{eq:mass-thresholds}
	\Mstar=M(Q_{\min\{a,0\}}),\qquad
	m_\star(a,\mu)=
	\begin{cases}
		\infty,&\mu=+1,\\
		\Mstar,&\mu=-1.
	\end{cases}
\end{equation}

In the focusing case, the sharp Gagliardo--Nirenberg
inequality yields the energy coercivity estimate
\eqref{eq:potential-coercivity} below $\Mstar$.
Combining this estimate with mass and energy conservation,
Csobo--Genoud \cite{CsoboGenoud} and Dinh \cite{Dinh}
established global existence for $H^1$ initial data below
the corresponding mass threshold.

In this paper, we extend the global well-posedness theory
to $L^2(\R^d)$ and establish scattering at this regularity.
Our main result is the following.
\begin{theorem}\label{thm:scattering}
	Let $d\ge3$, $a>-(d-2)^2/4$, and $\mu\in\{+1,-1\}$.
	If $u_0\in L^2(\R^d)$ and $M(u_0)<m_\star(a,\mu)$,
	then \eqref{eq:nls} has a unique global strong solution
	and this solution scatters in both time directions in
	the sense of \eqref{eq:scattering}.
	More precisely, for every finite $0\le m_0<m_\star(a,\mu)$
	there is $C_{d,a,\mu}(m_0)<\infty$ such that
	\begin{equation}\label{eq:mainbound}
		M(u_0)\le m_0\quad\Longrightarrow\quad
		\|u\|_{L^{2(d+2)/d}_{t,x}(\R\times\R^d)}
		\le C_{d,a,\mu}(m_0).
	\end{equation}
\end{theorem}

\begin{remark}
	In the focusing case with $a\le0$, the standing wave
	$e^{it}Q_a$ has mass $\Mstar$ and infinite critical
	spacetime norm. Hence the mass restriction in
	Theorem~\ref{thm:scattering} is sharp.
	
	For $a>0$, although the sharp Gagliardo--Nirenberg
	constant is not attained, the mass threshold for the
	uniform spacetime bound \eqref{eq:mainbound} is still sharp.
	Indeed, let $|y_n|\to\infty$ and consider the translated
	free standing waves
  $	v_n(t,x)=e^{it}Q_d(x-y_n).$ 
	For every fixed $T>0$, Hardy's inequality and density give
	$\||x|^{-1}v_n\|_{L^2_{t,x}([0,T])}\to0$.
	Thus, by \eqref{eq:weightedN} and
	Proposition~\ref{prop:stability}, the solutions $u_n$
	with initial data $Q_d(\cdot-y_n)$ exist on $[0,T]$
	for sufficiently large $n$ and satisfy
	\[
	\|u_n\|_{L^{\frac{2(d+2)}d}_{t,x}([0,T])}
	=T^{\frac{d}{2(d+2)}}
	\|Q_d\|_{\frac{2(d+2)}d}+o_n(1).
	\]
	Since $T>0$ is arbitrary and $M(u_n)=\Mstar$ for all $n$,
	this sequence shows that the uniform spacetime bound
	\eqref{eq:mainbound} cannot be extended to the threshold mass. 
\end{remark} 
 
The scattering theory for the NLS with an inverse-square
potential has been extensively studied in the energy-critical
and intercritical regimes.
In the energy-critical setting,
Killip--Miao--Visan--Zhang--Zheng \cite{KMVZZNLS}
established global well-posedness and scattering for the
three-dimensional defocusing equation when
$a>-1/4+1/25$.
Yang \cite{YangEnergy} extended the defocusing result
to dimensions $4\le d\le6$ and also established scattering
in the focusing case below the ground-state threshold.
Subsequently, Yang \cite{YangRadial} and
Yang--Zhang \cite{YangZhang} proved scattering for focusing
solutions whose kinetic energy remains uniformly below
that of the ground state, provided that
  $a>-\frac{(d-2)^2}{4}
  +\left(\frac{d-2}{d+2}\right)^2,$ 
with radial symmetry required in dimension three but
not in dimensions $4\le d\le6$.
More recently, Hamano--Ikeda \cite{HI2026} established
scattering for radial initial data below the  
ground-state  for $a>0$ in all dimensions $d\ge3$.
    
For the intercritical NLS with nonlinearity $\mu|u|^\alpha u$,
where $4/d<\alpha<4/(d-2)$, Zhang--Zheng \cite{ZZScattering}
proved scattering in $H^1$ in the defocusing case for
$a\ge0$ when $d=3$ and
$a\ge 4/(\alpha+2)^2-(d-2)^2/4$ when $d\ge4$.
For the three-dimensional focusing cubic NLS,
Killip--Murphy--Visan--Zheng \cite{KMVZCubic}
established a sharp scattering threshold for $a>-1/4$.
See also Lu--Miao--Murphy \cite{LMM} for both the defocusing
and focusing cases in dimensions $3\le d\le6$ under
suitable restrictions on $\alpha$ and $a$, and
\cite{ZhengFocusing} for the radial focusing case in
dimensions $d\ge3$.

For the threshold dynamics of the focusing NLS with an
inverse-square potential, we refer to
\cite{YZZThreshold,HI2025,HI2026,MSYZThreshold}
in the energy-critical case and to
\cite{MMZThreshold,YZZIntercritical,BCMSThreshold,AMWThreshold}
in the intercritical case.
 
Theorem~\ref{thm:scattering} complements the above results
by establishing the large-data $L^2$ scattering theory
for the mass-critical equation throughout the strict
Hardy range.
\subsection{Outline of the proof}

To prove Theorem~\ref{thm:scattering}, we follow the concentration
compactness and rigidity method of Kenig--Merle \cite{KenigMerle}
in its mass-critical formulation \cite{KeraaniMass,TVZ,KV}.
The proof consists of two main steps: the construction of a
minimal-mass almost periodic blowup solution and the exclusion
of such a solution by a rigidity argument.
While the overall strategy follows that of the free equation,
the presence of the inverse-square potential requires new
arguments in both steps.

Since the free case is covered by Theorem~\ref{thm:dodson-free},
we henceforth assume $a\ne0$.
We first introduce the notion of almost periodicity modulo scaling.
\begin{definition}\label{def:almost-periodic}
	A solution $u:I\to L^2(\R^d)$ is
	\emph{almost periodic modulo scaling},
	or simply \emph{almost periodic}, if there exists
	a frequency scale $N:I\to(0,\infty)$ such that
	\begin{equation}\label{eq:ap}
		\mathcal K=
		\overline{\{N(t)^{-d/2}u(t,\cdot/N(t)):t\in I\}}
		\quad\text{is compact in }L^2(\R^d).
	\end{equation}
\end{definition}

Suppose for contradiction that \eqref{eq:mainbound} fails.
Our first task is to construct a minimal-mass blowup solution.
For fixed $d,a,\mu$, define
\[
\mathcal A_{a,\mu}(m)
=\sup_{M(u)\le m}
\|u\|_{L^{2(d+2)/d}_{t,x}(I_{\max})},
\qquad
\mc=\sup\{m>0:\mathcal A_{a,\mu}(m)<\infty\}.
\]
Small-data scattering in Proposition \ref{prop:local} ensures that $\mc>0$.
If \eqref{eq:mainbound} fails for some finite
$m_0<m_\star(a,\mu)$, then
$0<\mc\le m_0<m_\star(a,\mu)$.
A concentration-compactness argument then yields a blowup
solution with  mass $\mc$, which is also almost
periodicity modulo scaling. More precisely, we have
the following reduction theorem. 

\begin{theorem}\label{thm:reduction}
	If \eqref{eq:mainbound} fails below $m_\star(a,\mu)$,
	there is a nonzero maximal-lifespan strong solution $u$
	with  mass $\mc$ whose lifespan contains $[0,\infty)$.
	The solution blows up forward in time in the sense of Definition~\ref{def:blowup}.
	On $[0,\infty)$, it is almost periodic modulo scaling in the sense of
	Definition~\ref{def:almost-periodic}, with frequency scale $0<N(t)\le1$.
	Moreover, exactly one of the following occurs:
	\begin{enumerate}[label=\textup{(\roman*)}]
		\item \textup{Rapid frequency cascade:}
		$\displaystyle\int_0^\infty N(t)^3\dd t<\infty$.
		\item \textup{Quasi-soliton:}
		$\displaystyle\int_0^\infty N(t)^3\dd t=\infty$.
	\end{enumerate}
\end{theorem}
For the free mass-critical NLS, the construction of a
minimal-mass blowup solution goes back to Keraani
\cite{KeraaniMass} in dimensions one and two and was
extended to all dimensions by Tao--Visan--Zhang
\cite[Theorem~1.13]{TVZ}.
The argument relies on the linear profile decomposition,
the construction of nonlinear profiles, and the long-time
stability theory.
The construction of nonlinear profiles makes essential
use of the symmetries of the free equation, namely,
spatial translations, Galilean transformations, and
dilations, which are shared by the linear and nonlinear
equations.

 In the presence of an inverse-square potential, however,
spatial
translations and Galilean transformations are no longer
symmetries of the equation, but the corresponding
parameters still appear in the $L^2$ profile decomposition.
This leads to two difficulties. First, the smallness of the remainder under the free
linear flow does not directly imply its smallness under
the perturbed flow.
Second, the construction of nonlinear profiles with
unbounded translation or modulation parameters requires
a separate argument. Indeed, the rescaled potential
$a|z+y_n+2s\eta_n|^{-2}$ need not be uniformly small
in time even when $|y_n|+|\eta_n|\to\infty$.

To overcome the first difficulty, we exploit the incoming
wave operator $\Om$ and its $L^p$ boundedness established
by Miao, Su, and Zheng \cite{MSZ}.
Given a bounded sequence $(f_n)$ in $L^2$, instead of applying
the free linear profile decomposition directly to $f_n$,
we apply it to $\Om^*f_n$ and then transfer the resulting
decomposition back by $\Om$.
The unitarity of $\Om$ on $L^2$ preserves the mass decoupling,
while the intertwining identity
  $e^{-it\mathcal L_a}\Om=\Om e^{it\Delta}$ 
and the boundedness of $\Om$ on $L^{2(d+2)/d}$
ensure that the remainder is small in the critical spacetime
norm under the perturbed flow.
This yields a linear profile decomposition for $\mathcal L_a$
that preserves the parameters and orthogonality of the free
profiles; see Proposition~\ref{prop:linearprofiles} below for the details.

To deal with the second difficulty, we prove in
Lemma~\ref{lem:moving} that for every
$G\in L_t^2L_x^{\frac{2d}{d-2},2}$,
\[
\lim_{n\to\infty}\int_\R\int_{\R^d}
\frac{|G(s,z)|^2}{|z+y_n+2s\eta_n|^2}
\dd z\dd s=0
\qquad\text{whenever}\qquad
|y_n|+|\eta_n|\to\infty.
\]
Combining this estimate with weighted smoothing and
the endpoint Strichartz estimates in Lorentz spaces,
we show that escaping profiles can be approximated
by their free linear and nonlinear evolutions; see
Lemma~\ref{lem:linear-escape} and
Proposition~\ref{prop:nonlinear-escape}.

Thus, profiles with bounded translation and modulation
parameters evolve according to \eqref{eq:nls}, whereas
escaping profiles are governed asymptotically by the
free mass-critical NLS.
Since $\mc<m_\star(a,\mu)$ and $\Mstar\le M(Q_d)$,
scattering for the escaping nonlinear profiles follows
from Theorem~\ref{thm:dodson-free}.

Combining these observations with mass decoupling and
long-time stability, we show that only a single profile
with bounded translation, modulation, and rescaled time
parameters survives. This yields the Palais--Smale condition
  in Proposition~\ref{prop:PS}.
Theorem~\ref{thm:reduction} then follows from the standard
compactness   arguments.

In view of Theorem~\ref{thm:reduction}, the proof of
Theorem~\ref{thm:scattering} is reduced to the following
rigidity theorem.

\begin{theorem}\label{thm:rigidity}
	There is no almost periodic solution of \eqref{eq:nls}
	with the properties stated in Theorem~\ref{thm:reduction}.
\end{theorem}

The main new ingredients in the proof of
Theorem~\ref{thm:rigidity} are long-time Strichartz estimates
for time increments and a nonlinear elliptic approximation.
We first explain the motivation for the time-increment
estimates and then describe how these estimates are used
to exclude the two scenarios in Theorem~\ref{thm:reduction}.

\subsubsection{Long-time estimates for time increments}

For the free equation, Dodson's long-time Strichartz estimate
\cite{Dodson} controls the Fourier tail of a normalized
minimal-mass blowup solution $v$.
More precisely, if $\xi(t)$ is its frequency center and
$K(J)=\int_J N(t)^3\dd t$ on a compact interval
$J\subset[0,\infty)$, then
\[
\|P_{|\xi-\xi(t)|>L}v\|_{L_t^2L_x^{\frac{2d}{d-2}}(J)}
\lesssim_v \rho(L)\Bigl(\frac{K(J)}{L}\Bigr)^{1/2},
\qquad 0<L\le K(J),\qquad \rho(L)\to0\quad(L\to\infty).
\]
In the rapid frequency cascade scenario, frequency induction
yields more than one derivative of regularity, which,
together with almost periodicity and energy conservation,
rules out this scenario.
In the quasi-soliton scenario, the long-time Strichartz
estimate controls the frequency truncation errors in the
Morawetz argument \cite{Dodson,DodsonFocus}.

The main difficulty in adapting Dodson's frequency induction
to $\mathcal L_a$ lies in controlling nonlinear interactions
between different spectral scales. Writing $F(u)=|u|^{4/d}u$,
we decompose
\[
P_{>L}F(u)
=
P_{>L}\big[F(u)-F(u_{\le M})\big]
+
P_{>L}F(u_{\le M}),
\qquad M\ll L.
\]
For the first term, almost periodicity and the localized
smoothing estimate \eqref{eq:bandsmoothing} still allow us
to gain a factor of order $(K(J)/M)^{1/2}$ from the
high-frequency factor $u_{>M}$. To control the second term $P_{>L}F(u_{\le M})$,
one would naturally combine spectral multiplier estimates,
Sobolev norm comparison, and the fractional chain rule
to obtain, for $0<s<1$,
\begin{equation}\label{eq:low-frequency-nonlinear-estimate}
\begin{aligned}
	\|P_{>L}F(u_{\le M})\|_{\frac{2d}{d+2}}
	&\lesssim L^{-s}
	\|\mathcal L_a^{s/2}F(u_{\le M})\|_{\frac{2d}{d+2}}
	\lesssim L^{-s}
	\|(-\Delta)^{s/2}F(u_{\le M})\|_{\frac{2d}{d+2}}\\
	&\lesssim L^{-s}\|u\|_2^{4/d}
	\|(-\Delta)^{s/2}u_{\le M}\|_{\frac{2d}{d-2}} \lesssim L^{-s}\|u\|_2^{4/d}
	\|\mathcal L_a^{s/2}u_{\le M}\|_{\frac{2d}{d-2}}.
\end{aligned}
\end{equation}
Taking $M=\eta L$ with $0<\eta\ll1$ and decomposing
$u_{\le\eta L}$ into dyadic spectral pieces, we are
thus led to estimate the sum
$\sum_{M\le\eta L}(M/L)^s
\|P_Mu\|_{L_t^2L_x^{\frac{2d}{d-2}}(J)}$.
Under the inductive bound at lower frequencies, we have
\[
\begin{aligned}
	\sum_{M\le\eta L}
	\left(\frac{M}{L}\right)^s
	\|P_Mu\|_{L_t^2L_x^{\frac{2d}{d-2}}(J)}
	&\lesssim_u
	\left(\frac{K(J)}{L}\right)^{1/2}
	\sum_{M\le\eta L}
	\left(\frac{M}{L}\right)^{s-\frac12} \lesssim_{u,s}
	\eta^{s-\frac12}
	\left(\frac{K(J)}{L}\right)^{1/2},
\end{aligned}
\]
provided that $s>1/2$.

The last step in the nonlinear estimate (\ref{eq:low-frequency-nonlinear-estimate}), however,
relies on the Sobolev comparison theorem in 
\cite[Theorem~1.2]{KMVZZSob}, which gives
$\|(-\Delta)^{s/2}f\|_{\frac{2d}{d-2}}
\lesssim\|\mathcal L_a^{s/2}f\|_{\frac{2d}{d-2}}$
for $0<s<\min\{2,\sqrt{(d-2)^2/4+a}\}$.
In dimension three, this range does not reach $s=1$
for sufficiently small positive $a$, and as $a$
approaches the Hardy threshold, it does not even
allow the choice $s>1/2$ needed in the above
frequency induction argument.

Instead of pursuing spatial regularity through frequency
induction, we make use of the time translation invariance
of \eqref{eq:nls} to establish long-time Strichartz
estimates for the time increments
\[
v_h(t)=u(t+h)-u(t), \qquad h>0.
\]
Since the equation is autonomous, $v_h$ satisfies
\[
(i\partial_t-\mathcal L_a)v_h
=\mu\bigl(|u(t+h)|^{4/d}u(t+h)-|u(t)|^{4/d}u(t)\bigr).
\]
The pointwise difference estimate \eqref{eq:diffcritical} bounds
the nonlinearity by a multiple of
$(|u(t+h)|^{4/d}+|u(t)|^{4/d})|v_h|$.
By almost periodicity, we can localize the coefficient
to a ball of radius comparable to $N(t)^{-1}$, up to
a small error, and apply the localized smoothing estimate
\eqref{eq:bandsmoothing} to the high-frequency part of $v_h$.
This leads to the key nonlinear estimate in
Lemma~\ref{lem:increment-core}, without spatial differentiation
of the nonlinearity or  Sobolev norm comparison. 

Combining this nonlinear estimate with Strichartz estimates,
we establish the following long-time bound in
Proposition~\ref{prop:time-increments}: for any interval
$I=[0,T]$ consisting of complete characteristic intervals
and all sufficiently large dyadic $m\le K(I)$, where
$K(I)=\int_I N(t)^3\,dt$, we have
\[
\sup_{0<h\le4m^{-2}}
\|v_h\|_{L_t^\infty L_x^2(I)
	\cap L_t^2L_x^{\frac{2d}{d-2}}(I)}
\le \rho_u(m)\Bigl(1+\sqrt{\frac{K(I)}{m}}\Bigr),
\qquad \rho_u(m)\to0\quad(m\to\infty).
\]

We next use this estimate to rule out
 the rapid frequency cascade and quasi-soliton scenarios
 in Theorem~\ref{thm:reduction}.

\subsubsection{Exclusion of the two scenarios}

In the rapid frequency cascade scenario,
$K([0,\infty))<\infty$ and hence $N(t)\to0$.
Combining almost periodicity with a backward Strichartz
argument, we obtain
$\sup_{t\ge0}\|v_h(t)\|_2\lesssim_u h$
for all sufficiently small $h>0$, which implies
  $\|u_t\|_{L_t^\infty L_x^2([0,\infty))}\lesssim_u 1.$ 
Combining this bound with the equation and almost
periodicity, we show that $u$ has zero energy.
Energy coercivity then implies $u\equiv0$. 
See Proposition~\ref{prop:finite-rigidity} below for the details.

To rule out the quasi-soliton scenario, we use a
time-dependent Morawetz argument on intervals $I$,  with $K(I)$ can be made
arbitrarily large. Since $u$ is only known to have $L^2$ regularity,
we first need to construct a suitable approximation
to which the Morawetz identity can be applied.
In Dodson's argument, such an approximation is obtained
by frequency truncation, with the resulting nonlinear
commutator controlled by the long-time Strichartz estimate.
Here, in view of the difficulties with nonlinear spectral
interactions discussed above, we instead exploit our
long-time estimates for time increments and consider
the temporal average
\[
u_m(t)=Q_m u(t)
:=\int_0^1\psi(s)u(t+s/m^2)\,\dd s,
\]
where $\psi\in C_c^\infty((0,1))$ is nonnegative and
has integral one.

Writing $F(u)=|u|^{4/d}u$, we have
\[
(i\partial_t-\mathcal L_a)u_m
=\mu F(u_m)+\mu e_m,
\qquad
e_m=Q_m F(u)-F(u_m).
\]
Unlike the commutator arising from spectral truncation,
the error $e_m$ can be estimated directly by the time
increments of $u$. In particular,
\[
\|e_m\|_{L_t^2L_x^{\frac{2d}{d+2}}(I)}
\lesssim_u
\sup_{0<h\le m^{-2}}
\|u(t+h)-u(t)\|_{L_t^2L_x^{\frac{2d}{d-2}}(I)}.
\]
Thus, at the scale $m\sim K(I)$, the temporal average
provides an approximation with energy regularity
and a small error in the evolution equation.

However, these properties alone are insufficient
for the Morawetz argument. Indeed, for an approximate
solution $w$ with evolution error $e$, the Morawetz
identity involves the error term
\[
4\operatorname{Re}\int_I\int_{\R^d}
\overline e
\left(\nabla\phi\cdot\nabla w
+\tfrac12(\Delta\phi)w\right)\,\dd x\dd t.
\]
Controlling this term requires a weighted endpoint
estimate for the Euclidean gradient, which is not
directly available for $u_m$.

To overcome this difficulty, we construct a family of
nonlinear elliptic approximations. Let $L$ be the largest
dyadic number not exceeding $K(I)$. For each dyadic scale
$m\le L$, we construct $z_m$ on characteristic intervals
by solving
\begin{equation}
	(\mathcal L_a+m^2)z_m+\mu|z_m|^{4/d}z_m
	=i\partial_t u_m+m^2u_m.\label{E1231}
\end{equation}
We now derive the weighted derivative estimate for $z_L$
needed in the Morawetz argument.
We choose a Morawetz weight $\phi$ satisfying
 $|\nabla\phi(t,x)|\lesssim\min\{1,N(t)|x|\},$ 
which allows us to use weighted elliptic estimates
near the singularity of the potential.
A direct application of these estimates to the equation
for $z_L$, however, gives
\[
\|\nabla\phi\cdot\nabla z_L\|_{L_t^2L_x^{\frac{2d}{d-2}}(I)}
\lesssim_u
L^{-1}\|\partial_t u_L\|_{L_t^2L_x^{\frac{2d}{d-2}}(I)}
+L\|u_L\|_{L_t^2L_x^{\frac{2d}{d-2}}(I)}.
\]
The time-increment estimates control the first term,
but the available bounds for $u_L$ do not yield the
required $O(K(I))$ bound for the second term.

We therefore compare the elliptic approximations at
successive dyadic scales. Subtracting \eqref{E1231}
at scales $m$ and $m/2$ gives a linearized elliptic
equation for $z_m-z_{m/2}$.
The time-increment estimates control its right-hand side,
and the weighted elliptic estimate yields
\[
\|\nabla\phi\cdot\nabla(z_m-z_{m/2})\|
_{L_t^2L_x^{\frac{2d}{d-2}}(E_m)}
\lesssim_u \sqrt{K(I)m},
\]
where $E_m$ is the union of characteristic intervals
on which both approximations are defined.
Combining the bounds at the initial scales with the
dyadic summation
\[
\sum_{\substack{m\le L\\m\ \mathrm{dyadic}}}
\sqrt{K(I)m}
\lesssim \sqrt{K(I)L}\sim K(I)
\]
and using the bound $|\Delta\phi|\lesssim N(t)$,
we obtain the desired weighted derivative estimate 
\[
\left\|\nabla\phi\cdot\nabla z_L
+\tfrac12(\Delta\phi)z_L\right\|
_{L_t^2L_x^{\frac{2d}{d-2}}(I)}
\lesssim_u K(I).
\]

It remains to control the evolution error
$G_L=i\partial_t z_L-\mathcal L_a z_L-\mu|z_L|^{4/d}z_L$.
Using the time-increment estimates and the elliptic
equation for $z_L$, we establish
$\|G_L\|_{L_t^2L_x^{\frac{2d}{d+2}}(I)}=o_{K(I)}(1)$.
See Proposition~\ref{prop:elliptic-approximation}
for the precise statement and proof of these estimates.
By H\"older's inequality, the contribution of $G_L$
to the Morawetz identity is therefore $o(K(I))$.

Finally, using the above estimates for $z_L$ and
Dodson's frequency-scale smoothing procedure
\cite[Section~4]{DodsonFocus}, we rule out the
quasi-soliton scenario by a time-dependent Morawetz
argument and complete the proof of Theorem~\ref{thm:rigidity}.

The rest of this paper is organized as follows.
In Section~\ref{sec:linear}, we collect preliminary estimates,
establish the local well-posedness and stability theory,
and analyze escaping profiles.
In Section~\ref{sec:profiles}, we prove
Theorem~\ref{thm:reduction} by a concentration compactness
argument.
In Section~\ref{sec:longtime}, we derive long-time estimates
for the time increments of the solution.
We use these estimates in Section~\ref{sec:finite}
to rule out the rapid frequency cascade and in
Section~\ref{sec:rigidity} to rule out the quasi-soliton
scenario.
In Appendix~\ref{app:elliptic}, we construct the nonlinear
elliptic approximation.
Appendix~\ref{app:smoothing} contains the proof of the
frequency-scale smoothing lemma.

	\section{Preliminaries}\label{sec:linear}
	
\subsection{Notation, variational estimates, and spectral tools}

Throughout this paper, for nonnegative quantities $A$ and $B$,
we write $A\lesssim B$ if $A\le CB$ for some constant $C>0$,
and $A\sim B$ if both $A\lesssim B$ and $B\lesssim A$.
We write $A\ll B$ if $A\le cB$ for some sufficiently small
$c>0$. Subscripts indicate additional dependence of the
implicit constants, as in $A\lesssim_u B$.
We also write $X=O(B)$ if $|X|\lesssim B$.

Unless otherwise specified, all spatial norms and integrals
are taken over $\R^d$. We use the standard mixed spacetime norms
\[
\|u\|_{L_t^qL_x^r(I)}
=\left(\int_I\left(\int_{\R^d}|u(t,x)|^r\dd x
\right)^{q/r}\dd t\right)^{1/q},
\]
where $I\subset\R$ and $1\le q,r<\infty$, with the usual
modification when either exponent is infinite.
When $q=r$, we write $L_{t,x}^q(I)$ in place of $L_t^qL_x^q(I)$.

In addition to the usual Lebesgue spaces, we use Sobolev
spaces adapted to $\mathcal L_a$, with norms
\[
\|f\|_{\dot H_a^s}=\|\mathcal L_a^{s/2}f\|_2,\qquad
\|f\|_{H_a^s}=\|f\|_2+\|f\|_{\dot H_a^s}.
\]
In particular, since $a>-(d-2)^2/4$, Hardy's inequality
implies that the closure of the quadratic form in
\eqref{eq:quadratic-form} has domain $H^1(\R^d)$ and
satisfies
\begin{equation}\label{eq:form}
	\|\mathcal L_a^{1/2}f\|_2^2
	=Q(f)=\|\nabla f\|_2^2+a\||x|^{-1}f\|_2^2
	\sim_{d,a}\|\nabla f\|_2^2.
\end{equation}

We next recall the sharp Gagliardo--Nirenberg inequality,
which yields coercivity of the energy below the mass
threshold in the focusing case; see \cite{Weinstein}
for the free equation and
\cite[Theorem~4.1 and Remark~4.2]{Dinh} for the equation
with an inverse-square potential.

	\begin{lemma} 
		\label{lem:coercivity}
		With the mass thresholds defined in \eqref{eq:mass-thresholds}, every $f\in H^1$ satisfies
		\begin{equation}\label{eq:sharp-GN}
			\frac{d}{d+2}\|f\|_{\frac{2(d+2)}{d}}^{\frac{2(d+2)}{d}}
			\le\left(\frac{M(f)}{\Mstar}\right)^{2/d}\|\mathcal L_a^{1/2}f\|_2^2.
		\end{equation}
	 For $a<0$, the ground state $Q_a$ satisfies $M(Q_a)<M(Q_0)$,
	 while for $a>0$ the sharp constant equals the free constant
	 and is unattained. In particular, $\Mstar\le M(Q_d)$.

		The energy is defined by
		\begin{equation}\label{eq:energy}
			E_\mu(f)=\frac12\|\mathcal L_a^{1/2}f\|_2^2
			+\frac{\mu d}{2(d+2)}
			\|f\|_{\frac{2(d+2)}{d}}^{\frac{2(d+2)}{d}}.
		\end{equation}
		In particular, if $M(f)\le m_0<m_\star(a,\mu)$, then
		\begin{equation}\label{eq:potential-coercivity}
			E_\mu(f)\ge\frac{\delta_{\mu,m_0}}2
			\|\mathcal L_a^{1/2}f\|_2^2,\qquad
			\delta_{\mu,m_0}=
			\begin{cases}
				1,&\mu=+1,\\
				1-(m_0/\Mstar)^{2/d},&\mu=-1.
			\end{cases}
		\end{equation} 
	\end{lemma}

	To localize in frequency with respect to $\mathcal L_a$, fix a real,
	nonincreasing function $\varphi\in C_c^\infty([0,\infty))$
	with $\varphi=1$ on $[0,1]$ and $\varphi=0$ on $[2,\infty)$.
	For each $L>0$, define the spectral cutoffs
	\begin{equation*}
		P_{\le L}=\varphi(\mathcal L_a^{1/2}/L),\qquad
		P_{>L}=1-P_{\le L},\qquad P_L=P_{\le L}-P_{\le L/2}.
	\end{equation*}
	Frequency sums run over dyadic scales $L=2^k$, $k\in\Z$.
	The support of the cutoffs gives $P_M=P_MP_{>M/4}$ for every $M>0$.
	By homogeneity,
	\begin{equation}\label{eq:flow-scaling}
		\left[e^{-it\mathcal L_a}\bigl(\lambda^{-d/2}f(\cdot/\lambda)\bigr)\right](x)
		=\lambda^{-d/2}[e^{-i(t/\lambda^2)\mathcal L_a}f](x/\lambda).
	\end{equation}
	The same scaling holds for the free flow and, by functional calculus,
	for the spectral projections.
	We recall the $L^p$ bounds for these cutoffs from
	\cite[Theorem~1.1 and Lemmas~5.1--5.2]{KMVZZSob}.

	\begin{lemma}
		\label{lem:multiplier-bernstein}
		Let $\sigma$ be as in \eqref{eq:quadratic-form} and suppose $1<p<\infty$ satisfies
		\begin{equation}\label{eq:multiplier-range}
			\sigma<\frac dp<d-\sigma.
		\end{equation}
		Then, uniformly in $L>0$,
		\begin{equation*}
			\|P_{\le L}f\|_p+\|P_{>L}f\|_p+\|P_Lf\|_p
			\lesssim_{d,a,p}\|f\|_p.
		\end{equation*}
		More generally, spectral multipliers with uniformly bounded Mikhlin
		seminorms are uniformly bounded on $L^p$.
		
		Moreover, $P_{\le L}f\to f$ as $L\to\infty$ and
		$P_{\le L}f\to0$ as $L\downarrow0$, strongly in $L^p$.
		Both limits also hold in $L_t^qL_x^p$ for $1\le q<\infty$, with uniform
		convergence on compact subsets of the respective spaces.
	\end{lemma}

	Since $\sigma<(d-2)/2$, the range \eqref{eq:multiplier-range} contains
	$[\frac{2d}{d+2},\frac{2d}{d-2}]$. Spectral localization, Sobolev
	embedding, and duality give the endpoint Bernstein estimates
	\begin{equation}\label{eq:bernstein-endpoints}
		\|P_{\le L}f\|_{\frac{2d}{d-2}}\lesssim L\|f\|_2,
		\qquad
		\|P_{\le L}G\|_2\lesssim L\|G\|_{\frac{2d}{d+2}}.
	\end{equation}
	
	To transfer the free profile decomposition to the flow generated by
	$\mathcal L_a$, we use the following properties of the incoming wave operator.
	\begin{proposition}[{\cite[Theorem~1.1]{MSZ}}]\label{prop:incoming-wave}
		The strong limit
		\begin{equation}\label{eq:wave-definition}
			\Omega_-=\operatorname*{s-lim}_{t\to-\infty}
			e^{it\mathcal L_a}e^{it\Delta}
		\end{equation}
		exists and is unitary on $L^2$, and 
		\begin{equation}\label{eq:wave-intertwining}
			e^{-it\mathcal L_a}\Omega_-=\Omega_-e^{it\Delta},
			\qquad
			\Omega_-D_\lambda=D_\lambda\Omega_-,
			\qquad
			D_\lambda f=\lambda^{-d/2}f(\cdot/\lambda).
		\end{equation}
		Moreover, for $1<p<\infty$ satisfying \eqref{eq:multiplier-range}, we have  
		\begin{equation}\label{eq:wave-Lp}
			\|\Omega_-f\|_p+\|\Omega_-^*f\|_p
			\lesssim_{d,a,p}\|f\|_p.
		\end{equation}
	\end{proposition}

	\subsection{Local well-posedness and stability}
	\begin{definition}[Schr\"odinger-admissible pair]
		In dimension $d\ge3$, a pair $(q,r)$ is Schr\"odinger-admissible if
		$2\le q,r\le\infty$ and $2/q+d/r=d/2$.
	\end{definition}
	We record the Strichartz estimates for $e^{-it\mathcal L_a}$ 
	from \cite[Theorem~3]{BPST}  and  \cite[Theorem~1]{BPSTDecay}. 
	\begin{lemma}\label{lem:strichartz}
		For every admissible pair $(q,r)$,
		\begin{equation*}
			\|e^{-it\mathcal L_a}f\|_{L_t^qL_x^r(\R\times\R^d)}
			\lesssim_{d,a,q,r}\|f\|_2.
		\end{equation*}
		If $(i\partial_t-\mathcal L_a)w=G$ on an interval $J$ and $w(t_0)=w_0$ for some $t_0\in J$, then
		\begin{equation*}
			\|w\|_{L_t^\infty L_x^2(J)\cap L_t^2L_x^{\frac{2d}{d-2}}(J)\cap L_{t,x}^{\frac{2(d+2)}{d}}(J)}
			\lesssim_{d,a}\|w_0\|_2+
			\|G\|_{L_{t,x}^{\frac{2(d+2)}{d+4}}(J)+L_t^2L_x^{\frac{2d}{d+2}}(J)}.
		\end{equation*}
	\end{lemma}
We will also use the 	 	the free endpoint Strichartz estimates  in \cite{KT} 
	\begin{equation}\label{eq:free-lorentz}
		\|e^{it\Delta}f\|_{L_t^2L_x^{\frac{2d}{d-2},2}}\lesssim\|f\|_2,\qquad
		\left\|\int_{t_0}^te^{i(t-s)\Delta}G(s)\dd s\right\|_{L_t^2L_x^{\frac{2d}{d-2},2}}
		\lesssim\|G\|_{L_{t,x}^{\frac{2(d+2)}{d+4}}}.
	\end{equation}

	The nonlinearity in \eqref{eq:nls} satisfies the following difference
	estimates in dual Strichartz norms.

	\begin{lemma} 
		On any time interval $J$, one has
		\begin{align}
			\||v|^{4/d}v-|w|^{4/d}w\|_{L^{\frac{2(d+2)}{d+4}}_{t,x}(J)}
			&\lesssim\bigl(\|v\|_{L^{\frac{2(d+2)}{d}}_{t,x}(J)}^{4/d}
			+\|w\|_{L^{\frac{2(d+2)}{d}}_{t,x}(J)}^{4/d}\bigr)
			\|v-w\|_{L^{\frac{2(d+2)}{d}}_{t,x}(J)},\label{eq:diffcritical}\\
			\||v|^{4/d}v-|w|^{4/d}w\|_{L_t^2L_x^{\frac{2d}{d+2}}(J)}
			&\lesssim\bigl(\|v\|_{L_t^\infty L_x^2(J)}^{4/d}
			+\|w\|_{L_t^\infty L_x^2(J)}^{4/d}\bigr)
			\|v-w\|_{L_t^2L_x^{\frac{2d}{d-2}}(J)}.\label{eq:diffendpoint}
		\end{align}
	\end{lemma}
	
	\begin{proof}
		Both estimates follow  directly from
		$\bigl||v|^{4/d}v-|w|^{4/d}w\bigr|\lesssim(|v|^{4/d}+|w|^{4/d})|v-w|$
		and H\"older's inequality.  
	\end{proof}
	
	Combining Lemma~\ref{lem:strichartz} and \eqref{eq:diffcritical}
	with the standard contraction mapping argument in 
	\cite{Cazenave,CazenaveWeissler,KV}, we obtain the following
	local well-posedness result.
	\begin{proposition}
		\label{prop:local}
		There exists $\delta_{d,a}>0$ such that if $f\in L^2$, $t_0\in J$, and
		\[
		\|e^{-i(t-t_0)\mathcal L_a}f\|_{L^{\frac{2(d+2)}{d}}_{t,x}(J)}\le\delta_{d,a},
		\]
		then \eqref{eq:nls} has a unique strong solution on $J$ with
		$u(t_0)=f$, satisfying
		\begin{equation}
			\|u\|_{L^{\frac{2(d+2)}{d}}_{t,x}(J)}\le 2\|e^{-i(t-t_0)\mathcal L_a}f\|_{L^{\frac{2(d+2)}{d}}_{t,x}(J)},\qquad
			\|u\|_{C_tL_x^2(J)}+\|u\|_{L_t^2L_x^{\frac{2d}{d-2}}(J)}
			\lesssim_{d,a}\|f\|_2.
		\end{equation}
		Moreover, the following statements hold.
		\begin{enumerate}[label=\textup{(\roman*)}]
			\item Each $f\in L^2$ determines a unique maximal-lifespan solution.
			It conserves mass and depends continuously on the initial data on
			compact subintervals of its lifespan.
			\item In each time direction, the maximal solution either blows up in the
			sense of Definition~\ref{def:blowup} or is global and scatters in that
			direction. If $\|f\|_2$ is sufficiently small depending on $d,a$, the
			solution is global, scatters in both time directions, and satisfies
			$\|u\|_{L_{t,x}^{2(d+2)/d}(\R\times\R^d)}\lesssim_{d,a}\|f\|_2$.
			\item For every $f_+\in L^2$, there exists a solution of \eqref{eq:nls}
			on a forward time tail such that
			$\|u(t)-e^{-it\mathcal L_a}f_+\|_2\to0$ as $t\to+\infty$.
			The analogous statement holds as $t\to-\infty$ for every $f_-\in L^2$.
		\end{enumerate}
	\end{proposition}

	To control the potential errors $a|x|^{-2}v$ arising from
	escaping free profiles, we measure an error term $e$ on
	a time interval $J$ by the norm
	\begin{equation}\label{eq:weightedN}
		\|e\|_{\mathcal N(J)}
		=\inf_{e=e_1+|x|^{-1}G}
		\left(\|e_1\|_{L^{\frac{2(d+2)}{d+4}}_{t,x}(J)}
		+\|G\|_{L^2_{t,x}(J)}\right).
	\end{equation}
	
	To estimate the Duhamel term associated with $e$, we
	recall the weighted smoothing estimate established in
	\cite[Theorem~1]{BPST}:
	\begin{equation}
		\||x|^{-1}e^{-it\mathcal L_a}f\|
		_{L^2_{t,x}(\R\times\R^d)}
		\lesssim_{d,a}\|f\|_2.
	\end{equation}
	By duality, for every measurable set $E\subset\R$, we have
	\begin{equation}\label{eq:kato-dual}
		\left\|\int_E e^{is\mathcal L_a}|x|^{-1}G(s)
		\dd s\right\|_2
		\lesssim_{d,a}\|G\|_{L^2(E\times\R^d)}.
	\end{equation}
	Combining these estimates with the Strichartz estimates,
	we obtain the following lemma.
	
	\begin{lemma}\label{lem:weightedretarded}
		Let $J$ be a time interval and $t_0\in\overline J$,
		allowing infinite endpoints. Then
		\begin{equation}\label{eq:error-duhamel}
			\left\|\int_{t_0}^t e^{-i(t-s)\mathcal L_a}
			e(s)\dd s\right\|
			_{L_t^\infty L_x^2(J)
				\cap L^{\frac{2(d+2)}d}_{t,x}(J)}
			\lesssim_{d,a}\|e\|_{\mathcal N(J)}.
		\end{equation}
	\end{lemma}
	 
	\begin{proof}
		For any decomposition $e=e_1+|x|^{-1}G$, the contribution
		of $e_1$ is controlled by Lemma~\ref{lem:strichartz}.
		For the weighted term $|x|^{-1}G$, the
		$L_t^\infty L_x^2$ bound follows from \eqref{eq:kato-dual}
		and unitarity, while the critical spacetime bound follows
		from \eqref{eq:kato-dual}, the homogeneous Strichartz
		estimate, and the Christ--Kiselev lemma \cite{CK}.
		Taking the infimum over all such decompositions of $e$
		yields \eqref{eq:error-duhamel}.
	\end{proof}

Combining \eqref{eq:error-duhamel} and \eqref{eq:diffcritical}
with the standard stability argument in
\cite[Section~3.3, Theorem~3.7]{KV}, we obtain the
following proposition.

	\begin{proposition}[Long-time stability]\label{prop:stability}
		Fix $B<\infty$. There are $\epsilon_0(d,a,B)>0$ and $C(d,a,B)$ with the
		following property. Suppose $\widetilde u\in C_tL_x^2\cap L^{\frac{2(d+2)}{d}}_{t,x}(J)$ satisfies 
		\[
		(i\partial_t-\mathcal L_a)\widetilde u=\mu |\widetilde u|^{4/d}\widetilde u+e,\qquad
		\|\widetilde u\|_{L^{\frac{2(d+2)}{d}}_{t,x}(J)}\le B.
		\]
		If $t_0\in J$, $f\in L^2$, and
		\[
		\|f-\widetilde u(t_0)\|_2+\|e\|_{\SN(J)}\le\epsilon\le\epsilon_0,
		\]
		then the solution $u$ of \eqref{eq:nls} with $u(t_0)=f$ exists throughout $J$ and
		\begin{equation*}
			\|u-\widetilde u\|_{L_t^\infty L_x^2(J)\cap L^{\frac{2(d+2)}{d}}_{t,x}(J)}\le C(d,a,B)\epsilon.
		\end{equation*}
	\end{proposition}
	
	\subsection{Escaping profiles and the moving singularity}
	\label{subsec:escape}
	
	At the end of this section, we estimate the potential error for profiles that escape in position or
	frequency, which  allows us to
	rule out an escaping profile  
	 in Section~\ref{sec:profiles}. 
	
	\begin{lemma}\label{lem:moving}
		Let $G\in L_t^2L_x^{\frac{2d}{d-2},2}(\R\times\R^d)$. If
		$|y_n|+|\eta_n|\to\infty$ as $n\to\infty$, then
		\begin{equation*}
			\lim_{n\to\infty}\int_{\R}\int_{\R^d}
			\frac{|G(s,z)|^2}{|z+y_n+2s\eta_n|^2}\dd z\dd s=0.
		\end{equation*} 
	\end{lemma}
	
	\begin{proof}
		Since the $L^{d,\infty}$ norm of $|x-c|^{-1}$ is independent of $c$,
		H\"older's inequality in Lorentz spaces gives
		\begin{equation}\label{eq:lorentz-hardy}
			\||x-c|^{-1}g\|_2
			\lesssim\|g\|_{L^{\frac{2d}{d-2},2}}.
		\end{equation}
		By \eqref{eq:lorentz-hardy} and density, it suffices to consider
		bounded $G$ supported in $[-T,T]\times B_R$. Since $d\ge3$, we have
		\[
		\int_{B_R}|z+c|^{-2}\dd z
			\le\frac{C_R}{1+|c|^2}.
		\]
		It remains to show that
		\[
		\lim_{n\to\infty}\int_{-T}^T\frac{\dd s}{1+|y_n+2s\eta_n|^2}=0.
		\]
		After possibly passing to a subsequence, it suffices to consider the cases
		where $(\eta_n)$ is bounded or $|\eta_n|\to\infty$. In the first
		case, $|y_n|\to\infty$ and the integrand tends to zero uniformly
		on $[-T,T]$. In the second case, we project onto $e_n=\eta_n/|\eta_n|$
		and change variables to $r=y_n\cdot e_n+2s|\eta_n|$ to obtain
		\[
		\begin{aligned}
			\int_{-T}^T\frac{\dd s}{1+|y_n+2s\eta_n|^2}
			&\le\int_{\R}\frac{\dd s}{1+(y_n\cdot e_n+2s|\eta_n|)^2}\\
			&=\frac{1}{2|\eta_n|}\int_{\R}\frac{\dd r}{1+r^2}
			=\frac{\pi}{2|\eta_n|}\longrightarrow0
			\qquad(n\to\infty).
		\end{aligned}
		\]
			This completes the proof of Lemma  \ref{lem:moving}. 
	\end{proof}
	
The free Galilean identity
\begin{equation}\label{eq:galilean}
	\left[e^{it\Delta}
	\bigl(e^{i(\cdot)\cdot\eta}\phi(\cdot-y)\bigr)\right](x)
	=e^{i(x\cdot\eta-t|\eta|^2)}
	(e^{it\Delta}\phi)(x-y-2t\eta)
\end{equation}
allows us to apply Lemma~\ref{lem:moving} to the free
evolution of translated and modulated initial data.
To compare the corresponding free and perturbed
evolutions, we establish the following estimate.
	
	\begin{lemma} 
		\label{lem:linear-escape}
		For every $f\in L^2$, we have 
		\begin{equation}\label{eq:linear-comparison}
			\|e^{-it\mathcal L_a}\Om f-e^{it\Delta}f\|_{L_t^\infty L_x^2(\R)\cap L^{\frac{2(d+2)}{d}}_{t,x}(\R)}
			\lesssim_{d,a}\||x|^{-1}e^{it\Delta}f\|_{L^2_{t,x}}.
		\end{equation}
		In particular, if $|y_n|+|\eta_n|\to\infty$, then for every fixed $\phi\in L^2$, 
		\begin{equation}\label{eq:linear-escape}
			\lim_{n\to\infty}\left\|(e^{-it\mathcal L_a}\Om-e^{it\Delta})
			[e^{i(\cdot)\cdot\eta_n}\phi(\cdot-y_n)]\right\|_
			{L_t^\infty L_x^2(\R)\cap L^{\frac{2(d+2)}d}_{t,x}(\R)}
			=0.
		\end{equation}
	\end{lemma}
	
	\begin{proof}
		For regular data and $T<t$, the Duhamel formula gives
		\begin{equation*}
			e^{-i(t-T)\mathcal L_a}e^{iT\Delta}f-e^{it\Delta}f
			=-ia\int_T^t e^{-i(t-s)\mathcal L_a}
			|x|^{-2}e^{is\Delta}f\dd s.
		\end{equation*}
		Letting $T\to-\infty$ and using
		\eqref{eq:wave-definition}, \eqref{eq:free-lorentz}, \eqref{eq:lorentz-hardy},
		and \eqref{eq:kato-dual}, we obtain
		\begin{equation*}
			e^{-it\mathcal L_a}\Omega_-f-e^{it\Delta}f
			=-ia\int_{-\infty}^t e^{-i(t-s)\mathcal L_a}
			|x|^{-2}e^{is\Delta}f\dd s.
		\end{equation*}
		Taking the $L_t^\infty L_x^2(\R)\cap L_{t,x}^{2(d+2)/d}(\R)$ norm
		of both sides and applying Lemma~\ref{lem:weightedretarded}, we obtain \eqref{eq:linear-comparison}.

		For the escaping data, the Galilean identity
		\eqref{eq:galilean}, together with
		\eqref{eq:free-lorentz} and Lemma~\ref{lem:moving},
		shows that the right-hand side of
		\eqref{eq:linear-comparison} tends to zero, yielding \eqref{eq:linear-escape}.
		This completes the proof of Lemma~\ref{lem:linear-escape}.
	\end{proof}
	
We next show that escaping free nonlinear profiles
are approximate solutions of \eqref{eq:nls}.

	\begin{proposition}[Nonlinear  profiles at escape]
		\label{prop:nonlinear-escape}
		Let $v$ be a global solution of
		\[
		(i\partial_t+\Delta)v=\mu |v|^{4/d}v,
		\qquad
		\|v\|_{L^{\frac{2(d+2)}{d}}_{t,x}(\R)}<\infty.
		\]
		If $|y_n|+|\eta_n|\to\infty$ as $n\to\infty$ and
		\[
		v_n(t,x)
		=e^{i(x\cdot\eta_n-t|\eta_n|^2)}
		v(t,x-y_n-2t\eta_n),
		\]
		then, as $n\to\infty$, we have
		\begin{equation}\label{eq:nonlinear-escape-limits}
			\||x|^{-1}v_n\|_{L^2_{t,x}}\to0,
			\qquad
			\|(i\partial_t-\mathcal L_a)v_n
			-\mu |v_n|^{4/d}v_n\|_{\SN(\R)}\to0.
		\end{equation}
		These conclusions
		remain valid after arbitrary mass-critical dilations,
		time translations, and constant phases multiplication.
	\end{proposition}
	
	\begin{proof}
	By the free Duhamel formula and \eqref{eq:free-lorentz},
	we have
	\[
	\|v\|_{L_t^2L_x^{\frac{2d}{d-2},2}}
	\lesssim\|v(0)\|_2
	+\|v\|_{L^{\frac{2(d+2)}d}_{t,x}}^{1+4/d}
	<\infty.
	\]
	Thus, changing variables to $z=x-y_n-2t\eta_n$
	and applying Lemma~\ref{lem:moving}, we obtain
	\begin{equation}\label{eq:escaping-weighted-norm}
		\||x|^{-1}v_n\|_{L^2_{t,x}}^2
		=\int_\R\int_{\R^d}
		\frac{|v(t,z)|^2}{|z+y_n+2t\eta_n|^2}
		\dd z\dd t
		\longrightarrow0\qquad(n\to\infty).
	\end{equation}
		
	By Galilean invariance, $v_n$ also solves the free equation
	and hence satisfies
	\begin{equation*}
		(i\partial_t-\mathcal L_a)v_n
		=\mu|v_n|^{4/d}v_n-a|x|^{-2}v_n.
	\end{equation*}
		Taking $e_1=0$ and $G=-a|x|^{-1}v_n$ in \eqref{eq:weightedN}, we obtain
		\begin{equation}\label{eq:escaping-potential-error}
		\|(i\partial_t-\mathcal L_a)v_n
		-\mu|v_n|^{4/d}v_n\|_{\mathcal N(\R)}
		\le |a|\||x|^{-1}v_n\|_{L^2_{t,x}}
		\longrightarrow0\qquad(n\to\infty).
		\end{equation}
	Combining \eqref{eq:escaping-weighted-norm} and \eqref{eq:escaping-potential-error}, we obtain 
		  \eqref{eq:nonlinear-escape-limits}.
		
		Finally, both conclusions are preserved under mass-critical
		scaling, time translation, and constant phase multiplication.
	\end{proof}
	
	\section{Compactness reduction}\label{sec:profiles}
	In this section, we show that if Theorem~\ref{thm:scattering} fails,
	then there exists an almost periodic solution as in Theorem~\ref{thm:reduction}.
	
	\subsection{Free frames and the linear decomposition}
	\label{subsec:linearprofiles}
	
	In this subsection, we transfer the free linear profile decomposition
	of \cite{TVZ} to the flow generated by $\mathcal L_a$ using the incoming
	wave operator from Proposition~\ref{prop:incoming-wave}.
	
	For $y,\eta\in\R^d$ and $\lambda>0$, define
	\[
	T_yf(x)=f(x-y),\qquad
	M_\eta f(x)=e^{ix\cdot\eta}f(x),\qquad
	D_\lambda f(x)=\lambda^{-d/2}f(x/\lambda).
	\]
	Given parameters $(\theta_n,\lambda_n,\tau_n,y_n,\eta_n)$ with $\lambda_n>0$,
	write $\alpha_n=\tau_n/\lambda_n^2$ and define the free frame $\Gamma_n$ by
	\begin{equation}\label{eq:frame}
		\begin{aligned}
			[\Gamma_n\phi](x)
			&=\bigl[e^{i\theta_n}D_{\lambda_n}
			e^{-i\alpha_n\Delta}M_{\eta_n}T_{y_n}\phi\bigr](x)\\
			&=e^{i\theta_n}\lambda_n^{-d/2}
			\bigl[e^{-i\alpha_n\Delta}
			(e^{i(\cdot)\cdot\eta_n}\phi(\cdot-y_n))\bigr](x/\lambda_n).
		\end{aligned}
	\end{equation}
	For a spacetime function $G$, set
	$s=(t-\tau_n)/\lambda_n^2$ and $z=x/\lambda_n$.
	The corresponding spacetime transformation is
	\begin{equation*}
		\begin{aligned}
			[\mathscr T_nG](t,x)
			&=e^{i\theta_n}\bigl[D_{\lambda_n}
			(e^{-is|\eta_n|^2}M_{\eta_n}
			T_{y_n+2s\eta_n}G(s,\cdot))\bigr](x)\\
			&=e^{i\theta_n}\lambda_n^{-d/2}
			e^{i(z\cdot\eta_n-s|\eta_n|^2)}
			G(s,z-y_n-2s\eta_n).
		\end{aligned}
	\end{equation*}
	By \eqref{eq:galilean} and scaling,
	$e^{it\Delta}\Gamma_n\phi=\mathscr T_n[e^{is\Delta}\phi]$.
	Moreover, $\mathscr T_n$ preserves the
	$L_t^\infty L_x^2$ and $L_{t,x}^{2(d+2)/d}$ norms.
	In particular,
	\[
	e^{i\tau_n\Delta}\Gamma_n\phi
	=e^{i\theta_n}D_{\lambda_n}M_{\eta_n}T_{y_n}\phi.
	\]
	Thus $y_n$ and $\eta_n$ describe the translation and modulation
	at the profile time $s=0$, corresponding to $t=\tau_n$.
	
	Two free frames $\Gamma_n^j$ and $\Gamma_n^k$ are called orthogonal if,
	as $n\to\infty$,
	\begin{equation*}
		\frac{\lambda_n^j}{\lambda_n^k}
		+\frac{\lambda_n^k}{\lambda_n^j}
		+\frac{|\tau_n^j-\tau_n^k|}{(\lambda_n^j)^2}
		+\left|\eta_n^k-\frac{\lambda_n^k}{\lambda_n^j}\eta_n^j\right|
		+\left|y_n^k-\frac{\lambda_n^j}{\lambda_n^k}y_n^j
		+\frac{2(\tau_n^j-\tau_n^k)}
		{\lambda_n^j\lambda_n^k}\eta_n^j\right|
		\longrightarrow\infty.
	\end{equation*}
	Next, we establish the following linear profile decomposition
	associated with the Schr\"odinger operator $\mathcal L_a$
	with an inverse-square potential.
	\begin{proposition}[Linear profile decomposition]
		\label{prop:linearprofiles}
		Let $(f_n)$ be bounded in $L^2$.
		After passing to a subsequence, there exist
		profiles $\phi^j\in L^2$, pairwise orthogonal free frames
		$\Gamma_n^j$ with parameters
		$(\theta_n^j,\lambda_n^j,\tau_n^j,y_n^j,\eta_n^j)$
		as in \eqref{eq:frame}, where $\lambda_n^j>0$,
		and remainders $R_n^J$ such that, for every finite $J$,
		\begin{equation}\label{eq:potential-decomp}
			f_n=\sum_{j=1}^J\Om\Gamma_n^j\phi^j+R_n^J,
		\end{equation}
		\begin{equation}\label{eq:mass-decouple}
			\|f_n\|_2^2
			=\sum_{j=1}^J\|\phi^j\|_2^2+\|R_n^J\|_2^2+o_n(1),
		\end{equation}
		and
		\begin{equation}\label{eq:remainder-small}
			\lim_{J\to\infty}\limsup_{n\to\infty}
			\|e^{-it\mathcal L_a}R_n^J\|_{L^{\frac{2(d+2)}d}_{t,x}(\R)}
			=0.
		\end{equation}
		Write $s_n^j=-\tau_n^j/(\lambda_n^j)^2$.
		After passing to a further subsequence if necessary, we may assume that
		each $s_n^j$ converges in $[-\infty,\infty]$ and that each profile
		is of one of the following two types.
		\begin{enumerate}[label=\textup{(\alph*)},leftmargin=2.3em]
			\item\label{item:profile-potential}
			$y_n^j\to y^j$ and $\eta_n^j\to\eta^j$.
			With $\psi^j=\Om[M_{\eta^j}T_{y^j}\phi^j]$, we have
			\begin{equation}\label{eq:boundprofile}
				\begin{aligned}
					\Om\Gamma_n^j\phi^j
					&=e^{i\theta_n^j}D_{\lambda_n^j}
					e^{-is_n^j\mathcal L_a}\psi^j+o_{L^2}(1)\\
					&=e^{i\theta_n^j}(\lambda_n^j)^{-d/2}
					[e^{-is_n^j\mathcal L_a}\psi^j]
					(\cdot/\lambda_n^j)+o_{L^2}(1).
				\end{aligned}
			\end{equation}
			
			\item\label{item:profile-free}
			$|y_n^j|+|\eta_n^j|\to\infty$, and
			\begin{equation}\label{eq:escapeprofile}
				\|e^{-it\mathcal L_a}\Om\Gamma_n^j\phi^j
				-e^{it\Delta}\Gamma_n^j\phi^j\|_
				{L_t^\infty L_x^2(\R)\cap
					L^{\frac{2(d+2)}d}_{t,x}(\R)}
				\to0.
			\end{equation}
		\end{enumerate}
	\end{proposition}
	
	\begin{proof}
Since $\Om$ is unitary, the sequence $g_n=\Om^*f_n$ is bounded
in $L^2$. We may therefore apply the free linear profile
decomposition of \cite{TVZ} to $(g_n)$ to obtain
\begin{equation}\label{eq:free-profile-decomp}
	g_n=\sum_{j=1}^J\Gamma_n^j\phi^j+r_n^J,
	\qquad
	\|g_n\|_2^2
	=\sum_{j=1}^J\|\phi^j\|_2^2+\|r_n^J\|_2^2+o_n(1),
\end{equation}
where the frames $\Gamma_n^j$ are pairwise orthogonal
and the remainders $r_n^J$ satisfy
\begin{equation}\label{eq:free-remainder-small}
	\lim_{J\to\infty}\limsup_{n\to\infty}
	\|e^{it\Delta}r_n^J\|_{L^{\frac{2(d+2)}d}_{t,x}(\R)}=0.
\end{equation}
		Set $R_n^J=\Om r_n^J$. Applying $\Om$ to \eqref{eq:free-profile-decomp}
		and using its unitarity, we obtain \eqref{eq:potential-decomp}
		and \eqref{eq:mass-decouple}. Moreover, by the intertwining
		identity \eqref{eq:wave-intertwining} and the  bound
		\eqref{eq:wave-Lp} for $\Om$,  we have 
		\[
			\|e^{-it\mathcal L_a}R_n^J\|_{L^p_{t,x}(\R)}
			=\|\Om e^{it\Delta}r_n^J\|_{L^p_{t,x}(\R)}
			\lesssim_{d,a}\|e^{it\Delta}r_n^J\|_{L^p_{t,x}(\R)}.
		\]
		Taking $\limsup_{n\to\infty}$ and then letting $J\to\infty$,
		we obtain \eqref{eq:remainder-small} from \eqref{eq:free-remainder-small}.
		
		We next classify the profiles.
		Fix $j$. After possibly passing to a subsequence, we may assume that 
		$(y_n^j,\eta_n^j)$ either converges in $\R^{2d}$
		or leaves every compact subset.
		
		\smallskip
		\noindent\emph{Case (a):  }
		Suppose $y_n^j\to y^j$ and $\eta_n^j\to\eta^j$.
		By the strong continuity of translations and modulations,
		\begin{equation}\label{eq:frame-strong-limit}
		M_{\eta_n^j}T_{y_n^j}\phi^j
		\longrightarrow M_{\eta^j}T_{y^j}\phi^j
		\quad\text{in }L^2.
		\end{equation}
		Writing $\psi^j=\Om M_{\eta^j}T_{y^j}\phi^j$ and using
		\eqref{eq:frame} and \eqref{eq:wave-intertwining}, we obtain
		\[
		\begin{aligned}
			\Om\Gamma_n^j\phi^j
			&=e^{i\theta_n^j}\Om D_{\lambda_n^j}
			e^{is_n^j\Delta}M_{\eta_n^j}T_{y_n^j}\phi^j\\
			&=e^{i\theta_n^j}D_{\lambda_n^j}
			e^{-is_n^j\mathcal L_a}
			\Om M_{\eta_n^j}T_{y_n^j}\phi^j\\
			&=e^{i\theta_n^j}D_{\lambda_n^j}
			e^{-is_n^j\mathcal L_a}\psi^j+o_{L^2}(1),
		\end{aligned}
		\]
		where the last equality follows from \eqref{eq:frame-strong-limit}
		and unitarity on $L^2$. This proves \eqref{eq:boundprofile}.
		
		\smallskip
		\noindent\emph{Case (b):  }
		Suppose $|y_n^j|+|\eta_n^j|\to\infty$ and set $s=(t-\tau_n^j)/(\lambda_n^j)^2$.
		By \eqref{eq:frame} and the identities \eqref{eq:flow-scaling}
		and \eqref{eq:wave-intertwining}, we have
		\[
		\begin{aligned}
			e^{-it\mathcal L_a}\Om\Gamma_n^j\phi^j
			&=e^{i\theta_n^j}D_{\lambda_n^j}
			e^{-is\mathcal L_a}
			\Om M_{\eta_n^j}T_{y_n^j}\phi^j,\\
			e^{it\Delta}\Gamma_n^j\phi^j
			&=e^{i\theta_n^j}D_{\lambda_n^j}
			e^{is\Delta}M_{\eta_n^j}T_{y_n^j}\phi^j.
		\end{aligned}
		\]
		Subtracting the two identities and using the scaling invariance of both norms,
		we see that the left-hand side of \eqref{eq:escapeprofile} equals
		\[
		\bigl\|(e^{-is\mathcal L_a}\Om-e^{is\Delta})M_{\eta_n^j}T_{y_n^j}\phi^j
		\bigr\|_{L_s^\infty L_x^2\cap L_{s,x}^{\frac{2(d+2)}d}},
		\]
		which tends to zero as $n\to\infty$ by Lemma~\ref{lem:linear-escape}.
	
Finally, by a further diagonal argument, we may ensure that,
for every $j$, the $j$th profile satisfies either
\ref{item:profile-potential} or \ref{item:profile-free}
and that $s_n^j$ converges in $[-\infty,\infty]$.
	\end{proof}
	
	\subsection{Nonlinear profiles and decoupling}
	\label{subsec:nonlinearprofiles}
	
	In this subsection, we construct the nonlinear profiles associated with
	Proposition~\ref{prop:linearprofiles} and prove the decoupling estimates
	needed in Subsection~\ref{subsec:palais-smale}. We first recall a
	standard consequence of free-frame orthogonality.
	
	\begin{lemma}[Products of orthogonal frames]\label{lem:geometric}
		Let $\Gamma_n^j$ and $\Gamma_n^k$ be orthogonal free frames.
		For any $G,H\in L^{\frac{2(d+2)}{d}}_{t,x}(\R)$,
		as $n\to\infty$, we have
		\begin{equation*}
			\|(\mathscr T_n^jG)(\mathscr T_n^kH)\|_{L^{\frac{d+2}{d}}_{t,x}}\to0.
		\end{equation*}
		Consequently, for any fixed $J$ and
		$G^1,\ldots,G^J\in L^{\frac{2(d+2)}{d}}_{t,x}(\R)$,
		as $n\to\infty$,
		\begin{equation}\label{eq:Sdecouple}
			\left\|\sum_{j=1}^J\mathscr T_n^jG^j\right\|_{L^{\frac{2(d+2)}{d}}_{t,x}}^{\frac{2(d+2)}{d}}
			-\sum_{j=1}^J\|G^j\|_{L^{\frac{2(d+2)}{d}}_{t,x}}^{\frac{2(d+2)}{d}}\to0.
		\end{equation}
	\end{lemma}
	
	These are standard consequences of frame orthogonality;
	see \cite[Theorem~4.26 and Section~5.1]{KV}.
	
	We now construct the nonlinear profiles associated with
	Proposition~\ref{prop:linearprofiles}.
	Assume $\mc<m_\star(a,\mu)$, and write
	$m_j=\|\phi^j\|_2^2$ and
	$s_n^j=-\tau_n^j/(\lambda_n^j)^2$.
	By the definition of $\mc$, every potential solution
	with mass below $\mc$ is global and has finite critical
	spacetime norm.
	\begin{itemize}
	\item \emph{Potential profiles.}
	For a profile of type~\ref{item:profile-potential} with
	$m_j<\mc$, choose a global solution $U^j$ of
	\eqref{eq:nls} satisfying
	\begin{equation}\label{eq:nonlinear-match-a}
		\|U^j(s_n^j)-e^{-is_n^j\mathcal L_a}\psi^j\|_2\to0.
	\end{equation}
Indeed, if $s_n^j\to s_*^j\in\R$, we take
$U^j(s_*^j)=e^{-is_*^j\mathcal L_a}\psi^j$.
If instead $s_n^j\to\pm\infty$, we use
Proposition~\ref{prop:local} to construct a solution $U^j$
with scattering state $\psi^j$. 
In both cases,  $U^j$ is global and scatters  by mass conservation and the condition $m_j<\mc$. 
We then define the corresponding nonlinear profile by
	\begin{equation*}
		Z_n^j(t,x)=e^{i\theta_n^j}(\lambda_n^j)^{-d/2}U^j\!\left(\frac{t-\tau_n^j}{(\lambda_n^j)^2},\frac{x}{\lambda_n^j}\right),
	\end{equation*}
which is an
exact solution of the equation (\ref{eq:nls})	by the symmetries.  
	
	\item \emph{Escaping free profiles.}
	For a profile of type~\ref{item:profile-free} with
	$m_j\le\mc<m_\star(a,\mu)$, the hypotheses of Theorem~\ref{thm:dodson-free}
	hold since $\Mstar\le M(Q_d)$ in the focusing case by Lemma~\ref{lem:coercivity}.
	We then choose a global solution $V^j$ of the free equation ((\ref{eq:nls}) with $a=0$) satisfying
	\begin{equation}\label{eq:nonlinear-match-b}
		\|V^j(s_n^j)-e^{is_n^j\Delta}\phi^j\|_2\to0,\qquad
		\|V^j\|_{L^{\frac{2(d+2)}d}_{t,x}(\R)}<\infty.
	\end{equation}
	Indeed, if $s_n^j\to s_*^j\in\R$, we choose
	$V^j(s_*^j)=e^{is_*^j\Delta}\phi^j$.
	If instead $s_n^j\to\pm\infty$, we prescribe $\phi^j$ as the corresponding
	scattering state. In both cases, $V^j$ is global and scatters
	by Theorem~\ref{thm:dodson-free}.
	
	Set $Z_n^j=\mathscr T_n^jV^j$. By invariance of the critical spacetime norm,
	\begin{equation}\label{eq:escaping-profile-norm}
		\|Z_n^j\|_{L^{\frac{2(d+2)}d}_{t,x}(\R)}
		=\|V^j\|_{L^{\frac{2(d+2)}d}_{t,x}(\R)}<\infty.
	\end{equation}
	Moreover, Proposition~\ref{prop:nonlinear-escape} gives
	\begin{equation}\label{eq:profile-residual}
		(i\partial_t-\mathcal L_a)Z_n^j
		=\mu|Z_n^j|^{4/d}Z_n^j-a|x|^{-2}Z_n^j,
		\qquad
		\||x|^{-1}Z_n^j\|_{L^2_{t,x}}\to0.
	\end{equation}
	Consequently,
	$\|a|x|^{-2}Z_n^j\|_{\SN(\R)}\to0$,
	so $Z_n^j$ is an approximate solution of
	\eqref{eq:nls}, including the case when $m_j=\mc$.
	\end{itemize}

	For each fixed $j$, the initial data for either type of profile satisfy
	\begin{equation}\label{eq:profile-initial-match}
		\lim_{n\to\infty}\|Z_n^j(0)-\Om\Gamma_n^j\phi^j\|_2=0.
	\end{equation}
	Indeed, for type~\ref{item:profile-potential},
	\eqref{eq:boundprofile} and \eqref{eq:nonlinear-match-a}
	give
	\[
	\|Z_n^j(0)-\Om\Gamma_n^j\phi^j\|_2
	\le\|U^j(s_n^j)-e^{-is_n^j\mathcal L_a}\psi^j\|_2
	+o_n(1)\xrightarrow{n\to\infty}0.
	\]
	For type~\ref{item:profile-free},
	\eqref{eq:nonlinear-match-b} yields
	\[
	\|Z_n^j(0)-\Gamma_n^j\phi^j\|_2
	=\|V^j(s_n^j)-e^{is_n^j\Delta}\phi^j\|_2\xrightarrow{n\to\infty}0.
	\]
	Moreover, by \eqref{eq:escapeprofile},
	$\|\Gamma_n^j\phi^j-\Om\Gamma_n^j\phi^j\|_2\to0$ as $n\to\infty$.
	Thus \eqref{eq:profile-initial-match} follows by combining these two estimates.
	
	We now combine the preceding construction with
	Lemma~\ref{lem:geometric} to obtain the decoupling
	of nonlinear profiles.
	
	\begin{lemma}[Decoupling of nonlinear profiles]\label{lem:mixed}
		Let $Z_n^j$ be the nonlinear profiles constructed in Subsection~\ref{subsec:nonlinearprofiles}.
		In case~\ref{item:profile-potential}, $Z_n^j$ is constructed from a scattering
		solution $U^j$ of \eqref{eq:nls}, with $m_j<\mc$.
		In case~\ref{item:profile-free}, it is constructed from a scattering solution
		$V^j$ of the standard mass-critical NLS, with $m_j\le\mc$.
		Then, for each fixed pair $j\ne k$,
		\begin{equation}\label{eq:nonlinear-profile-product}
			\lim_{n\to\infty}\|Z_n^jZ_n^k\|_{L^{\frac{d+2}d}_{t,x}}=0.
		\end{equation}
		For each fixed $J$, the critical spacetime norms of $Z_n^1,\ldots,Z_n^J$
		decouple as in \eqref{eq:Sdecouple}, and
		\begin{equation}\label{eq:nonlinear-profile-error}
			\lim_{n\to\infty}
			\left\|\left|\sum_{j=1}^JZ_n^j\right|^{4/d}\sum_{j=1}^JZ_n^j
			-\sum_{j=1}^J|Z_n^j|^{4/d}Z_n^j\right\|_{L^{\frac{2(d+2)}{d+4}}_{t,x}}=0.
		\end{equation}
	\end{lemma}
	
	\begin{proof}
		For type~\ref{item:profile-free}, $Z_n^j=\mathscr T_n^jV^j$.
	For type~\ref{item:profile-potential}, applying the inverse
	transformation $(\mathscr T_n^j)^{-1}$ to $Z_n^j$, we obtain
		\[
		[(\mathscr T_n^j)^{-1}Z_n^j](s,x)
		=e^{-i((x+y_n^j)\cdot\eta_n^j+s|\eta_n^j|^2)}
		U^j(s,x+y_n^j+2s\eta_n^j).
		\]
Since $(y_n^j,\eta_n^j)\to(y^j,\eta^j)$, the right-hand side converges
in $L^{2(d+2)/d}_{s,x}$ to the same expression with $y_n^j$ and $\eta_n^j$
replaced by $y^j$ and $\eta^j$, respectively. 
		Thus each $Z_n^j$ is the image of a fixed function under $\mathscr T_n^j$
		up to an error tending to zero in the critical norm.
		Applying Lemma~\ref{lem:geometric} to these fixed functions gives
		the pairwise product estimate \eqref{eq:nonlinear-profile-product}.
		For each fixed $J$, the same lemma gives the decoupling of the critical
		spacetime norms of $Z_n^1,\ldots,Z_n^J$ as in \eqref{eq:Sdecouple}.
		Finally, the nonlinear estimate \eqref{eq:nonlinear-profile-error} then follows
		from \eqref{eq:nonlinear-profile-product} and H\"older's inequality
		as in \cite[Section~5.1,  Lemma~5.5]{KV}.
	\end{proof}
	
	\subsection{Palais--Smale compactness and a bounded forward scale}
	\label{subsec:palais-smale}
	
	In this subsection, we prove the Palais--Smale compactness condition
	modulo scaling and then complete the proof of Theorem~\ref{thm:reduction}.
	\begin{proposition}\label{prop:PS}
	Suppose $\mc<m_\star(a,\mu)$.	Let $u_n:I_n\to L^2$ be maximal solutions with $0\in I_n$
		such that, as $n\to\infty$,
		\begin{equation}\label{eq:PS-hyp}
			M(u_n)\to\mc,\qquad
			\|u_n\|_{L^{\frac{2(d+2)}{d}}_{t,x}(I_n\cap[0,\infty))}\to\infty,\qquad
			\|u_n\|_{L^{\frac{2(d+2)}{d}}_{t,x}(I_n\cap(-\infty,0])}\to\infty.
		\end{equation}
		Then, after passing to a subsequence, there exist
		$\lambda_n>0$ such that
		$\lambda_n^{d/2}u_n(0,\lambda_n\cdot)$ converges
		strongly in $L^2$ to a function of mass $\mc$.
	\end{proposition}
	
	\begin{proof}
		Applying the profile decomposition in Proposition~\ref{prop:linearprofiles} to $f_n=u_n(0)$, we obtain  
		the decomposition \eqref{eq:potential-decomp} with pairwise orthogonal
		frames and a remainder satisfying \eqref{eq:remainder-small}.
		Moreover, by \eqref{eq:mass-decouple} and \eqref{eq:PS-hyp}, $\sum_jm_j\le\mc$.

	Suppose, for contradiction, that $m_j<\mc$ for all $j\ge1$.
	Then the nonlinear profiles $Z_n^j$ constructed in
	Subsection~\ref{subsec:nonlinearprofiles} are defined globally
	and have finite critical spacetime norms. Let
	\begin{equation*}
		\widetilde u_n^J
		=\sum_{j=1}^JZ_n^j+e^{-it\mathcal L_a}R_n^J.
	\end{equation*}
	We claim that, for sufficiently large $J,n$, $\widetilde u_n^J$ is an approximate solution of
	\eqref{eq:nls} satisfying the hypotheses of the long-time
	stability result in Proposition~\ref{prop:stability}.	\begin{itemize}
		\item \emph{Uniform spacetime bound.}
		By mass decoupling \eqref{eq:mass-decouple}, we have
		$\sum_j m_j\le\mc$, and hence $m_j\to0$.
		For all sufficiently large $j$, the small-data theory
		in Proposition~\ref{prop:local}   gives
		\[
		\|Z_n^j\|_{L_{t,x}^{\frac{2(d+2)}{d}}(\R)}^{\frac{2(d+2)}{d}}
		\lesssim_{d,a} m_j^{\frac{d+2}{d}}.
		\]
		Since $\sum_j m_j<\infty$, we also have
		$\sum_j m_j^{(d+2)/d}<\infty$.
		The finitely many remaining profiles have uniformly bounded
		critical spacetime norms. Thus, by Lemma~\ref{lem:mixed}
		and \eqref{eq:remainder-small}, we obtain
		\[
		\limsup_{J\to\infty}\limsup_{n\to\infty}
		\|\widetilde u_n^J\|_{L^{\frac{2(d+2)}{d}}_{t,x}(\R)}
		<\infty.
		\]
		
		\item \emph{Smallness of the initial-data error.}
		By \eqref{eq:potential-decomp} and
		\eqref{eq:profile-initial-match}, for each fixed $J$,
		we have
		\begin{equation*}
			\begin{aligned}
				\|\widetilde u_n^J(0)-u_n(0)\|_2
				&=\left\|\sum_{j=1}^J
				(Z_n^j(0)-\Om\Gamma_n^j\phi^j)\right\|_2\\
				&\le\sum_{j=1}^J
				\|Z_n^j(0)-\Om\Gamma_n^j\phi^j\|_2
				\longrightarrow0
			\end{aligned}
		\end{equation*}
		as $n\to\infty$.
		
		\item \emph{Smallness of the evolution error.}
		A direct computation shows that
		\[
		(i\partial_t-\mathcal L_a)\widetilde u_n^J
		=\mu|\widetilde u_n^J|^{4/d}\widetilde u_n^J+e_n^J,
		\]
		where
		\begin{equation*}
			e_n^J=\mu\Bigl[
			\sum_{j=1}^J |Z_n^j|^{4/d}Z_n^j
			-|\widetilde u_n^J|^{4/d}\widetilde u_n^J
			\Bigr]
			-a|x|^{-2}
			\sum_{\substack{j\le J\\j\text{ of type (b)}}}Z_n^j.
		\end{equation*}
		Applying Lemma~\ref{lem:mixed} to the interactions among
		the nonlinear profiles, \eqref{eq:diffcritical} and
		\eqref{eq:remainder-small} to the contribution of the
		linear remainder, and \eqref{eq:profile-residual} and
		\eqref{eq:weightedN} to the potential error, we obtain
		\begin{equation*}
			\lim_{J\to\infty}\limsup_{n\to\infty}
			\|e_n^J\|_{\SN(\R)}=0.
		\end{equation*}
	\end{itemize}
Taking $J$ sufficiently large and then $n$ sufficiently large,
Proposition~\ref{prop:stability} yields a uniform critical
spacetime bound for $u_n$ on $\R$, contradicting \eqref{eq:PS-hyp}.
		
		Therefore, some profile must carry the full critical
		mass $\mc$. By the mass decoupling
		\eqref{eq:mass-decouple}, it is the only nonzero
		profile, and the remainder converges to zero in $L^2$.
		Dropping the profile index, we obtain
		\begin{equation}\label{eq:single-profile-decomp}
		u_n(0)=\Omega_-\Gamma_n\phi+o_{L^2}(1),
		\qquad \|\phi\|_2^2=\mc.
		\end{equation}
		
		We next show that this profile cannot be of
		type~\ref{item:profile-free}.
		Indeed, suppose $|y_n|+|\eta_n|\to\infty$.
		Since $\mc<m_\star(a,\mu)$, Theorem~\ref{thm:dodson-free} and the construction
		in Subsection~\ref{subsec:nonlinearprofiles}
		provide a global free solution $V$ and its associated
		escaping nonlinear profile $Z_n$. By \eqref{eq:escaping-profile-norm},
		the critical spacetime norm of $Z_n$ is uniformly bounded in $n$.
		Moreover, by \eqref{eq:profile-initial-match},
		\eqref{eq:profile-residual}, and \eqref{eq:weightedN},
		we have, as $n\to\infty$,
		\[
		\begin{aligned}
			&\|u_n(0)-Z_n(0)\|_2 +
			\|(i\partial_t-\mathcal L_a)Z_n
			-\mu|Z_n|^{4/d}Z_n\|_{\SN(\R)}
			\longrightarrow0.
		\end{aligned}
		\]
	Hence, by the stability result in Proposition~\ref{prop:stability},
	we obtain, for all sufficiently large $n$,
	\[
	\|u_n\|_{L^{\frac{2(d+2)}{d}}_{t,x}(\R)}
	\le
	\|V\|_{L^{\frac{2(d+2)}{d}}_{t,x}(\R)}
	+o_n(1),
	\]
which 	contradicts \eqref{eq:PS-hyp}.
		
	Thus the remaining profile is of type~\ref{item:profile-potential}.
	We may therefore assume that $y_n\to y$ and $\eta_n\to\eta$,
	and set $\psi=\Omega_-[M_\eta T_y\phi]$.
		Since $\Omega_-$, $M_\eta$, and $T_y$ are unitary on $L^2$,
		we have $M(\psi)=M(\phi)=\mc$. Substituting \eqref{eq:boundprofile}
		into the single-profile decomposition \eqref{eq:single-profile-decomp},
		we obtain
		\begin{equation}\label{eq:oneprofile}
			u_n(0)=e^{i\theta_n}\lambda_n^{-d/2}
			\left[e^{i(\tau_n/\lambda_n^2)\mathcal L_a}\psi\right](\cdot/\lambda_n)
			+o_{L^2}(1),\qquad M(\psi)=\mc.
		\end{equation}
		 
		If $s_n=-\tau_n/\lambda_n^2\to+\infty$ along a subsequence, then
		\eqref{eq:oneprofile}, scaling, and the Strichartz estimate give
		$\|e^{-it\mathcal L_a}u_n(0)\|_{L^{2(d+2)/d}_{t,x}([0,\infty))}\to0$.
		By Proposition~\ref{prop:local}, the forward scattering norm of $u_n$
		also tends to zero, contradicting \eqref{eq:PS-hyp}.
		The same argument on $(-\infty,0]$ excludes $s_n\to-\infty$.
		Thus $(s_n)$ is bounded. Passing to a subsequence , we may assume 
		$(s_n,e^{i\theta_n})\to(s_*,e^{i\theta_*})$. Then by \eqref{eq:oneprofile}
		\[
		\lambda_n^{d/2}u_n(0,\lambda_n\cdot)
		\longrightarrow
		e^{i\theta_*}e^{-is_*\mathcal L_a}\psi
		\quad\text{in }L^2.
		\]
		By unitarity, the limiting profile has mass $M(\psi)=\mc$, as required.
	\end{proof}
	
	We are now in a position to construct the almost periodic solution as in
	Theorem~\ref{thm:reduction}.
	
	Applying the    compactness reduction argument of 
	\cite[Sections~5.1 and~5.3]{KV} with Propositions~\ref{prop:local}, 
	\ref{prop:stability}, and~\ref{prop:PS}, we obtain  an  almost periodic solution with critical
	mass . 
	 Moreover, by the scale-selection argument
	in  \cite[Theorem~5.24]{KV}, we may choose such a solution
	whose frequency scale, after a time translation and a fixed rescaling,
	satisfies $0<N(t)\le1$ for all $t\ge0$.  More precisely, we obtain the following proposition.
	\begin{proposition}
		\label{prop:critical}
		Suppose $\mc<m_\star(a,\mu)$. There is a nonzero solution of mass $\mc$
		whose maximal lifespan contains $[0,\infty)$, with infinite forward
		critical norm, satisfying \eqref{eq:ap} on this half-line with 
		$0<N(t)\le1$. The frequency scale $N$ may be chosen locally Lipschitz
		with $|N'(t)|\lesssim_u N(t)^3$ for almost every $t\ge0$.
		Moreover, for some $\delta>0$, the characteristic intervals defined by
		\begin{equation}\label{eq:characteristic}
			t_0=0,\qquad N_j=N(t_j),\qquad
			t_{j+1}=t_j+\delta N_j^{-2},\qquad J_j=[t_j,t_{j+1}],
		\end{equation}
		cover $[0,\infty)$. On these intervals, uniformly in $j$, we have
		\begin{equation}\label{eq:scale-local-constancy}
			N(t)\sim_u N_j \qquad (t\in J_j).
		\end{equation}
	\end{proposition}

	\section{Long-time estimates for time increments}\label{sec:longtime}
	
	In this section, we establish long-time estimates for the
	time increments $u(t+h)-u(t)$ of the almost periodic solution
	from Proposition~\ref{prop:critical}. These estimates will be used
	to recover energy regularity in Section~\ref{sec:finite}
	and to construct the approximation needed for the Morawetz
	argument in Section~\ref{sec:rigidity}.
	
\subsection{Compactness and localized smoothing}
\label{subsec:ballsmoothing}

We begin with some consequences of almost periodicity
and a localized smoothing estimate, which will be used
to control the time increments of $u$ on characteristic
intervals.

Since the time increments involve both $u(t)$ and $u(t+h)$,
we shall need uniform local estimates on slightly enlarged
characteristic intervals. For each $j\ge0$, define the
normalized solution
\begin{equation}\label{eq:normalized-solution}
v_j(s,y)=N_j^{-d/2}
u(t_j+s/N_j^2,y/N_j).
\end{equation}
By \eqref{eq:ap}, we have $v_j(0)\in\calK$.
By the compactness of $\calK$ and Proposition~\ref{prop:local},
we may choose $\delta$ in \eqref{eq:characteristic} sufficiently
small so that the normalized solutions $v_j$ satisfy uniform
Strichartz bounds on $[0,2\delta]$.
Rescaling to the enlarged characteristic intervals
$J_j^+=[t_j,t_j+2\delta N_j^{-2}]$ and applying
H\"older's inequality to the nonlinear term, we obtain
\begin{equation}\label{eq:localendpoint}
	\|u\|_{L_t^\infty L_x^2(J_j^+)
		\cap L_t^2L_x^{\frac{2d}{d-2}}(J_j^+)}
	+\||u|^{4/d}u\|_{L_t^2L_x^{\frac{2d}{d+2}}(J_j^+)}
	\lesssim_u 1.
\end{equation}
In particular, since $J_j+h\subset J_j^+$ whenever
$0\le hN_j^2\le\delta/2$, these bounds also control
the corresponding time translates of $u$.

The long-time estimates below will be obtained by taking
square sums of estimates on individual characteristic
intervals. To this end, we record several elementary
relations between the frequency scales $N_j$ and $K(I)$.
By \eqref{eq:characteristic} and the local constancy
of $N(t)$, we have
\[
\int_{J_j}N(t)^3\dd t\sim_u N_j.
\]
Since $N_j\le1$, for any union $I$ of consecutive  
characteristic intervals, we obtain
\begin{equation}\label{eq:sumK}
	K(I)\sim_u\sum_{J_j\subset I}N_j,
	\qquad
	\sum_{J_j\subset I}N_j^2\lesssim_u K(I).
\end{equation}
Moreover, for any subcollection $\mathscr J$ of characteristic
intervals in $I$ satisfying $N_j\le m/C_0$, with $C_0\ge1$,
we have
\begin{equation}\label{eq:selected-square-clock}
	\sum_{j\in\mathscr J}N_j^2
	\le\frac{m}{C_0}\sum_{j\in\mathscr J}N_j
	\lesssim_u mK(I).
\end{equation}

We next exploit the compactness   to obtain uniform spectral tail estimates and
a spatial localization of the nonlinear coefficient.
 
	\begin{lemma} \label{lem:omega}
		There is a bounded nonincreasing function
		$\omega:(0,\infty)\to[0,\infty)$,
		with $\omega(D)\to0$ as $D\to\infty$, such that
		\begin{equation}\label{eq:omegadef}
			\sup_j\left(\|P_{>D}u(t_j)\|_2+
			\|P_{>D}\bigl(|u|^{4/d}u\bigr)\|
			_{L_{t,x}^{\frac{2(d+2)}{d+4}}(J_j^+)}\right)
			\le\omega(D).
		\end{equation}
		The same conclusion holds for bounded normalized time
		translates of these solutions. Furthermore, for every
		$\eps>0$ there is $C_\eps$ such that, on $J_j$ and for
		$0\le hN_j^2\le\delta/2$,
		\begin{equation}\label{eq:compact-core-coefficient}
			\begin{gathered}
				|u(t+h,x)|^{4/d}+|u(t,x)|^{4/d}
				\le A_{j,h}(t,x)
				+C_\eps N_j^2\one_{\{|x|\le C_\eps/N_j\}},\\
				\sup_{t\in J_j}\|A_{j,h}(t)\|_{d/2}
				\le C\eps^{4/d}.
			\end{gathered}
		\end{equation}
	\end{lemma}
	
	\begin{proof}
		The normalized solutions $v_j$ in \eqref{eq:normalized-solution}
		have initial data in $\calK$. Compactness of $\calK$ and continuous dependence
		in Proposition~\ref{prop:local} give relative compactness of $\{v_j\}$ in
		$C_sL_y^2([0,2\delta])\cap L_{s,y}^{2(d+2)/d}([0,2\delta])$.
		By \eqref{eq:diffcritical}, the nonlinearities $|v_j|^{4/d}v_j$ form a relatively
		compact family in $L_{s,y}^{2(d+2)/(d+4)}([0,2\delta])$.
		Applying Lemma~\ref{lem:strichartz} to differences of solutions then gives
		relative compactness of $\{v_j\}$ in $L_s^2L_y^{2d/(d-2)}([0,2\delta])$ as well.
		By equicontinuity in $L_y^2$ and uniform absolute continuity of the endpoint norms,
		\begin{equation}\label{eq:normalized-short-time}
			\lim_{\eta\downarrow0}\;\sup_{j\ge0}
			\sup_{\substack{0\le s\le s'\le2\delta\\s'-s\le\eta}}
			\left(\|v_j(s')-v_j(s)\|_2+
			\|v_j\|_{L_\tau^2L_y^{\frac{2d}{d-2}}([s,s'])}\right)=0.
		\end{equation}
		Lemma~\ref{lem:multiplier-bernstein} and the compactness of the two families give
		\[
			\omega(D):=\sup_{\substack{j\ge0\\R\ge D}}
			\left(\|P_{>R}v_j\|_{L_s^\infty L_y^2([0,2\delta])}
			+\|P_{>R}(|v_j|^{4/d}v_j)\|_{L_{s,y}^{\frac{2(d+2)}{d+4}}([0,2\delta])}\right)
			\longrightarrow0 \qquad(D\to\infty).
		\]
		The uniform multiplier bounds also give $\sup_{D>0}\omega(D)<\infty$.
		Under the change of variables in \eqref{eq:normalized-solution}, $J_j^+$ corresponds to $[0,2\delta]$ and
		the physical cutoff $D$ corresponds to $D/N_j$. Hence
		\[
			\begin{aligned}
				&\|P_{>D}u(t_j)\|_2+\|P_{>D}(|u|^{4/d}u)\|_{L_{t,x}^{\frac{2(d+2)}{d+4}}(J_j^+)}\\
				&\quad=\|P_{>D/N_j}v_j(0)\|_2
				+\|P_{>D/N_j}(|v_j|^{4/d}v_j)\|_{L_{s,y}^{\frac{2(d+2)}{d+4}}([0,2\delta])}
				\le\omega(D),
			\end{aligned}
		\]
		since $N_j\le1$. Taking the supremum over $j$ proves \eqref{eq:omegadef}.
		For $0\le hN_j^2\le\delta/2$, the translated interval $J_j+h$ corresponds
		to $[hN_j^2,\delta+hN_j^2]\subset[0,2\delta]$, so the same bound applies.
		
		To prove \eqref{eq:compact-core-coefficient}, by compactness
		of the normalized solutions, for every $\eps>0$ there exists
		$R_\eps>0$ such that the decomposition
		\[
		u(t,x)=u_{j,c}(t,x)+u_{j,s}(t,x),
		\]
		where
		\[
		u_{j,c}(t,x)
		=u(t,x)\one_{\{|x|\le R_\eps/N_j,\,
			|u(t,x)|\le R_\eps N_j^{d/2}\}},
		\qquad u_{j,s}=u-u_{j,c},
		\]
		satisfies
		\[
		\sup_{t\in J_j^+}\|u_{j,s}(t)\|_2\le\eps
		\]
		uniformly in $j$.
		Since $u_{j,c}$ and $u_{j,s}$ have disjoint supports, we have
		\[
		|u(t,x)|^{4/d}
		=|u_{j,c}(t,x)|^{4/d}+|u_{j,s}(t,x)|^{4/d}
		\le R_\eps^{4/d}N_j^2
		\one_{\{|x|\le R_\eps/N_j\}}
		+|u_{j,s}(t,x)|^{4/d}.
		\]
		Setting
		\[
		A_{j,h}(t,x)
		=|u_{j,s}(t+h,x)|^{4/d}
		+|u_{j,s}(t,x)|^{4/d},
		\]
		and using $J_j+h\subset J_j^+$, we obtain
		\[
		\sup_{t\in J_j}\|A_{j,h}(t)\|_{d/2}
		\le 2\eps^{4/d}.
		\]
		This proves \eqref{eq:compact-core-coefficient}.
	\end{proof}
	
	We next establish the localized smoothing estimate for
	high-frequency components.
	
	\begin{lemma}\label{lem:bandsmoothing}
		For $D,R>0$, we have 
		\begin{equation}\label{eq:bandsmoothing}
			\|\one_{|x|<R}e^{-it\mathcal L_a}P_{>D}f\|
			_{L^2_{t,x}(\R\times\R^d)}
			\lesssim_{d,a}(R/D)^{1/2}\|f\|_2.
		\end{equation}
		If $(i\partial_t-\mathcal L_a)v=G$ on $J=[b,c]$,
		then for some fixed $0<c_0<1/4$,
		\begin{equation}\label{eq:retarded}
			\|\one_{|x|<R}P_{>D}v\|_{L^2_{t,x}(J)}
			\lesssim_{d,a}(R/D)^{1/2}
			\left(\|P_{>c_0D}v(b)\|_2+
			\|P_{>c_0D}G\|_{L_{t,x}^{\frac{2(d+2)}{d+4}}(J)}
			\right).
		\end{equation}
	\end{lemma}
\begin{proof}
	We begin by recalling  the weighted smoothing estimate established
	in \cite[Theorem~1.2]{Mizutani}:
	\[
	\|\langle x\rangle^{-3/4}(-\Delta)^{1/4}
	e^{-it\mathcal L_a}f\|_{L^2_{t,x}}
	\lesssim_{d,a}\|f\|_2,
	\qquad a>-\frac{(d-2)^2}{4}.
	\]
	To pass from $(-\Delta)^{1/4}$ to $\mathcal L_a^{1/4}$,
	we apply the weighted Sobolev comparison theorem
	\cite[Theorem~1.1, (3)]{BDDLL} with $s=1/2$, $p=2$,
	and weight $\langle x\rangle^{-3/2}$ to obtain
	\[
	\|\langle x\rangle^{-3/4}\mathcal L_a^{1/4}g\|_2
	\lesssim_{d,a}
	\|\langle x\rangle^{-3/4}(-\Delta)^{1/4}g\|_2.
	\]
	Combining these two estimates and restricting to the unit ball,
	we get 
	\[
	\|\one_{|x|<1}\mathcal L_a^{1/4}
	e^{-it\mathcal L_a}f\|_{L^2_{t,x}}
	\lesssim_{d,a}\|f\|_2.
	\]
	Rescaling to a ball of radius $R$ and using spectral
	localization, we  obtain \eqref{eq:bandsmoothing}: 
	\[
	\begin{aligned}
		&\|\one_{|x|<R}e^{-it\mathcal L_a}P_{>D}f\|
		_{L^2_{t,x}} \lesssim_{d,a}
		R^{1/2}\|\mathcal L_a^{-1/4}P_{>D}f\|_2 \lesssim_{d,a}
		(R/D)^{1/2}\|f\|_2. 
	\end{aligned}
	\]

	Finally, combining \eqref{eq:bandsmoothing} with the dual
	Strichartz estimate and the Christ--Kiselev lemma \cite{CK},
 we obtain \eqref{eq:retarded}.
\end{proof}

	\subsection{The time-increment inequality}
	
	In this subsection, we establish the basic time-increment
	estimate using the compactness and localized smoothing
	estimates obtained in Subsection~\ref{subsec:ballsmoothing}.
	
	For $h>0$, write
	\begin{equation}\label{eq:increment-equation}
		\begin{gathered}
			v_h(t)=u(t+h)-u(t),\qquad
			(i\partial_t-\mathcal L_a)v_h=\mu G_h,\\
			G_h=|u(t+h)|^{4/d}u(t+h)-|u(t)|^{4/d}u(t).
		\end{gathered}
	\end{equation}
	For a collection $\mathscr J$ of characteristic intervals
	satisfying $hN_j^2\le\delta/2$, set
	$E=\bigcup_{j\in\mathscr J}J_j$ and define
	\[
	\mathcal H_h(D;E)=\sup_{j\in\mathscr J}
	\left(\|P_{>D}v_h(t_j)\|_2+
	\|P_{>D}G_h\|_{L_{t,x}^{\frac{2(d+2)}{d+4}}(J_j)}
	\right).
	\]
	By \eqref{eq:localendpoint}, \eqref{eq:diffcritical},
	and interpolation, we have
	\begin{equation}\label{eq:Hh-controls}
		\mathcal H_h(D;E)\lesssim_u1,
		\qquad
		\mathcal H_h(D;E)\lesssim_u\|v_h\|_{L_t^\infty L_x^2(E)\cap L_t^2L_x^{\frac{2d}{d-2}}(E)}.
	\end{equation}
	Moreover, by Lemma~\ref{lem:omega}, there exists a bounded
	function $\omega_1(D)\to0$ as $D\to\infty$ such that
	\begin{equation}\label{eq:Hh-small}
		\mathcal H_h(D;E)\le\omega_1(D)
		\qquad(D\ge1),
	\end{equation}
	uniformly in $E$ and the allowed shifts $h$.
	
	Combining the decomposition in
	Lemma~\ref{lem:omega} with the localized smoothing estimates
	in Lemma~\ref{lem:bandsmoothing}, we obtain the following
	estimate for $G_h$.
	
	\begin{lemma}
		\label{lem:increment-core}
		Let $I$ be a finite union of consecutive  
		characteristic intervals, and let
		$E=\bigcup_{j\in\mathscr J}J_j\subset I$, where each selected
		interval satisfies $hN_j^2\le\delta/2$.
		For $D>0$ with $hD^2\le C_1$, one has
		\begin{equation}\label{eq:increment-source}
			\begin{aligned}
				\|G_h\|_{L_t^2L_x^{\frac{2d}{d+2}}(E)}
				\lesssim{}&
				\eps^{4/d}\|v_h\|_{L_t^2L_x^{\frac{2d}{d-2}}(E)}
				+C_\eps\sqrt{K(I)/D}\,
				\mathcal H_h(c_0D;E)\\
				&+C_\eps h\sqrt{K(I)}
				\sum_{\ell\lesssim D}\ell^{3/2}\omega(c_0\ell)
				+C_\eps hD
				\left(\sum_{j\in\mathscr J}N_j^2\right)^{1/2},
			\end{aligned}
		\end{equation}
		where the constants may depend on the fixed $C_1$,
		but not on $I,E,D,h$.
	\end{lemma}
	
	\begin{proof}
		By the pointwise difference estimate,
		\begin{equation}
		|G_h|\lesssim
		\bigl(|u(t+h)|^{4/d}+|u(t)|^{4/d}\bigr)|v_h|.
		\end{equation}
		Combining \eqref{eq:compact-core-coefficient} with
		H\"older's inequality, we obtain, on each selected
		characteristic interval $J_j$,
		\begin{equation}\label{eq:increment-core-cost}
			\begin{aligned}
				\|G_h\|_{L_t^2L_x^{\frac{2d}{d+2}}(J_j)}
				&\lesssim
				\eps^{4/d}
				\|v_h\|_{L_t^2L_x^{\frac{2d}{d-2}}(J_j)}
				+C_\eps N_j^2|B_j|^{1/d}
				\|\one_{B_j}v_h\|_{L^2_{t,x}(J_j)}\\
				&\lesssim
				\eps^{4/d}
				\|v_h\|_{L_t^2L_x^{\frac{2d}{d-2}}(J_j)}
				+C_\eps N_j
				\|\one_{B_j}v_h\|_{L^2_{t,x}(J_j)},
			\end{aligned}
		\end{equation}
		where $B_j=B(0,C_\eps/N_j)$.
		To estimate the last term, we decompose
		$v_h=P_{>D}v_h+P_{\le D}v_h$.
		
		\smallskip
		\noindent\emph{High frequencies.}
		Applying \eqref{eq:bandsmoothing}--\eqref{eq:retarded}
		to the Duhamel formula for $P_{>D}v_h$ on $J_j$, we obtain
		\begin{equation}\label{eq:increment-high}
		N_j\|\one_{B_j}P_{>D}v_h\|_{L^2_{t,x}(J_j)}
		\lesssim_\eps (N_j/D)^{1/2}\mathcal H_h(c_0D;E).
		\end{equation}
		
		\smallskip
		\noindent\emph{Low frequencies.}
		For each spectral band $\ell\lesssim D$, the Duhamel
		formula for $u$ gives
		\begin{equation}\label{eq:increment-low-identity}
			\begin{aligned}
				P_\ell v_h(t)
				={}&(e^{-ih\mathcal L_a}-1)P_\ell u(t) -i\mu\int_0^h e^{-i(h-s)\mathcal L_a}
				P_\ell\bigl(|u(t+s)|^{4/d}u(t+s)\bigr)\dd s.
			\end{aligned}
		\end{equation}
		Since $h\ell^2\lesssim C_1$, the symbol of
		$(h\ell^2)^{-1}(e^{-ih\mathcal L_a}-1)P_\ell$ has uniformly
		bounded derivatives on  this spectral band. Thus, applying the localized smoothing estimates
		\eqref{eq:bandsmoothing} the first term in
		\eqref{eq:increment-low-identity} and using
		\eqref{eq:omegadef}, we obtain
		\[
		\|\one_{B_j}(e^{-ih\mathcal L_a}-1)P_\ell u\|
		_{L^2_{t,x}(J_j)}
		\lesssim_\eps h\ell^2(N_j\ell)^{-1/2}
		\omega(c_0\ell).
		\]
		For the second term in \eqref{eq:increment-low-identity},
		Minkowski's inequality, the Bernstein estimate \eqref{eq:bernstein-endpoints}, and
		\eqref{eq:localendpoint} give
		\[
		\begin{aligned}
			&\left\|\int_0^h e^{-i(h-s)\mathcal L_a}
			P_\ell\bigl(|u(t+s)|^{4/d}u(t+s)\bigr)\dd s
			\right\|_{L^2_{t,x}(J_j)}\\
			&\qquad\lesssim\ell\int_0^h
			\||u|^{4/d}u\|_{L_t^2L_x^{\frac{2d}{d+2}}(J_j+s)}
			\dd s
			\lesssim_u h\ell.
		\end{aligned}
		\]
		
		Combining these two estimates and summing over the low
		spectral bands, we obtain
		\begin{equation}\label{eq:increment-low}
		\begin{aligned}
			N_j\|\one_{B_j}P_{\le D}v_h\|_{L^2_{t,x}(J_j)}
			&\lesssim_\eps
			hN_j^{1/2}\sum_{\ell\lesssim D}
			\ell^{3/2}\omega(c_0\ell)
			+hN_j\sum_{\ell\lesssim D}\ell\\
			&\lesssim_\eps
			hN_j^{1/2}\sum_{\ell\lesssim D}
			\ell^{3/2}\omega(c_0\ell)
			+hDN_j.
		\end{aligned}
		\end{equation}
		Substituting \eqref{eq:increment-high} and \eqref{eq:increment-low}
		into \eqref{eq:increment-core-cost}, taking the $\ell^2$ norm over
		$j\in\mathscr J$, and using $\sum_{j\in\mathscr J}N_j\lesssim K(I)$
		from \eqref{eq:sumK}, we obtain \eqref{eq:increment-source}.
		This completes the proof of Lemma~\ref{lem:increment-core}.
	\end{proof}
	
\subsection{Time regularity and long-time estimates}

With the nonlinear difference estimate
\eqref{eq:increment-source} at hand, we now use
Strichartz estimates to control the time increments $v_h$.

We first consider the case $K([0,\infty))<\infty$, 
where the high-frequency contribution can be absorbed
by choosing $D$ sufficiently large.
This leads to the following additional time regularity result.
	\begin{proposition}
		\label{prop:finite-increments}
		If $K_\infty=K([0,\infty))<\infty$, then for some $h_u>0$,
		\begin{equation}\label{eq:finite-increment-bound}
			\|u(\cdot+h)-u\|_{L_t^\infty L_x^2([0,\infty))\cap L_t^2L_x^{\frac{2d}{d-2}}([0,\infty))}
			\lesssim_u h
			\qquad(0<h<h_u).
		\end{equation}
		In particular,
		$u\in W^{1,\infty}_{\mathrm{loc}}([0,\infty);L^2)$ and
		$\|u_t\|_{L_t^\infty L_x^2([0,\infty))}<\infty$.
	\end{proposition}
	
	\begin{proof}
		Writing the Duhamel formula for \eqref{eq:increment-equation}
		backward from $t_j$ and applying the Strichartz estimate, we obtain
		\begin{equation}\label{eq:finite-backward-strichartz}
		\|v_h\|_{L_t^\infty L_x^2([0,t_j])\cap L_t^2L_x^{\frac{2d}{d-2}}([0,t_j])}
		\lesssim
		\|v_h(t_j)\|_2+
		\|G_h\|_{L_t^2L_x^{\frac{2d}{d+2}}([0,t_j])}.
		\end{equation}
		
		To estimate the first term, note that $K_\infty<\infty$,
		together with \eqref{eq:sumK} and local constancy,
		implies $N(t)\to0$ as $t\to\infty$.
		For each fixed sufficiently small $h>0$, we have $hN_j^2\to0$.
		Hence \eqref{eq:normalized-solution} and \eqref{eq:normalized-short-time} give
		\begin{equation}\label{eq:terminal-increment}
			\|v_h(t_j)\|_2=\|v_j(hN_j^2)-v_j(0)\|_2\to0
			\qquad(j\to\infty).
		\end{equation}
		
		To estimate the second term, we apply
		Lemma~\ref{lem:increment-core} with $I=E=[0,t_j]$.
		Since $\omega$ is bounded and $N_k\le1$, we have
		\[
		\sum_{\ell\lesssim D}\ell^{3/2}\omega(c_0\ell)
		\lesssim_u D^{3/2},
		\qquad
		\sum_kN_k^2\le\sum_kN_k\lesssim_u K_\infty.
		\]
		Thus, for $h\le\min\{\delta/2,D^{-2}\}$,
		Lemma~\ref{lem:increment-core} and \eqref{eq:Hh-controls}
		yield
		\begin{equation}\label{eq:finite-source-bound}
		\begin{aligned}
			\|G_h\|_{L_t^2L_x^{\frac{2d}{d+2}}([0,t_j])}
			&\quad\lesssim
			\eps^{4/d}\|v_h\|_{L_t^2L_x^{\frac{2d}{d-2}}([0,t_j])}
			+C_\eps\sqrt{\frac{K_\infty}{D}}\,
			\mathcal H_h(c_0D;[0,t_j])\\
			&\qquad
			+C_\eps h\sqrt{K_\infty}
			\sum_{\ell\lesssim D}\ell^{3/2}\omega(c_0\ell)
			+C_\eps hD\left(\sum_{k<j}N_k^2\right)^{1/2}\\
			&\quad\lesssim
			\left(\eps^{4/d}+C_\eps\sqrt{\frac{K_\infty}{D}}\right)
			\|v_h\|_{L_t^\infty L_x^2([0,t_j])\cap L_t^2L_x^{\frac{2d}{d-2}}([0,t_j])}\\
			&\qquad+C_{\eps,u}h\sqrt{K_\infty}(D^{3/2}+D).
		\end{aligned}
		\end{equation}
		Substituting \eqref{eq:finite-source-bound} into
		\eqref{eq:finite-backward-strichartz} and choosing first $\eps$
		small and then $D$ large, we absorb the term involving
		$\|v_h\|_{L_t^\infty L_x^2([0,t_j])\cap L_t^2L_x^{\frac{2d}{d-2}}([0,t_j])}$ into the left-hand side and obtain
		\[
		\|v_h\|_{L_t^\infty L_x^2([0,t_j])\cap L_t^2L_x^{\frac{2d}{d-2}}([0,t_j])}
		\lesssim_u\|v_h(t_j)\|_2+h,
		\qquad 0<h<h_u:=\min\{\delta/2,D^{-2}\}.
		\]
		Letting $j\to\infty$ and using \eqref{eq:terminal-increment},
		we obtain \eqref{eq:finite-increment-bound}. Its $L_t^\infty L_x^2$
		component gives the Lipschitz bound in time and hence the asserted regularity.
	\end{proof}
	
At the end of this section, we establish the long-time estimates
	for time increments needed in the construction of the nonlinear
	elliptic approximation in Appendix~\ref{app:elliptic}.
	\begin{proposition}
		\label{prop:time-increments}
		Let $I=[0,T]$ consist of   characteristic intervals
		and $K=K(I)$. Fix a sufficiently large $C_0$, and for dyadic
		$0<m\le K$ define
		\begin{equation}\label{eq:selected-intervals}
			I_m=\bigcup_{\substack{J_j\subset I\\N_j\le m/C_0}}J_j.
		\end{equation}
		Then
		\begin{equation}\label{eq:increment-coarse}
			\sup_{0<h\le4m^{-2}}
			\|u(\cdot+h)-u\|_{L_t^\infty L_x^2(I_m)\cap L_t^2L_x^{\frac{2d}{d-2}}(I_m)}
			\lesssim_u\sqrt{K/m}.
		\end{equation}
		Moreover, for sufficiently large $m$, there exists a bounded
		function $\rho_u(m)\to0$ as $m\to\infty$ such that
		\begin{equation}\label{eq:increment-small}
			\sup_{0<h\le4m^{-2}}
			\|u(\cdot+h)-u\|_{L_t^\infty L_x^2(I)\cap L_t^2L_x^{\frac{2d}{d-2}}(I)}
			\le\rho_u(m)(1+\sqrt{K/m}),
		\end{equation}
		where $\rho_u$ and the implicit constants are independent of $I$.
		In particular, for the dyadic $L$ satisfying $K/2<L\le K$, we have
		\[
		\sup_{0<h\le4L^{-2}}
		\|u(\cdot+h)-u\|_{L_t^\infty L_x^2(I)\cap L_t^2L_x^{\frac{2d}{d-2}}(I)}
		=o_K(1),
		\]
		where $o_K(1)\to0$ as $K\to\infty$.
	\end{proposition}
	\begin{remark}
		The restriction to $I_m$ in \eqref{eq:increment-coarse}
		is motivated by the construction of the nonlinear
		elliptic approximation in Appendix~\ref{app:elliptic}.
		Indeed, as shown in Proposition~\ref{prop:elliptic-branch},
		the approximation $z_m$ on each characteristic interval
		$J_j$ is constructed under the condition $m\ge C_0N_j$.
	\end{remark}
	
	\begin{proof}
		Fix $0<h\le4m^{-2}$. For $C_0$ sufficiently large,
		we have $hN_j^2\le4/C_0^2\le\delta/2$ on every
		characteristic interval $J_j\subset I_m$.
		Thus Lemma~\ref{lem:increment-core} applies with
		$E=I_m$, $D=m$, and $C_1=4$.
		
		Decompose $I_m$ into its maximal consecutive intervals
		$E_\beta=[a_\beta,b_\beta]$, $1\le\beta\le B$.
		Applying the Strichartz estimate on each $E_\beta$
		and taking the square sum over $\beta$, we have 
		\[
		\begin{aligned}
			\|v_h\|_{L_t^\infty L_x^2(I_m)\cap L_t^2L_x^{\frac{2d}{d-2}}(I_m)}
			&\lesssim\left(\sum_{\beta=1}^B
			\|v_h(a_\beta)\|_2^2\right)^{1/2}
			+\|G_h\|_{L_t^2L_x^{\frac{2d}{d+2}}(I_m)}.
		\end{aligned}
		\]
		Combining this with Lemma~\ref{lem:increment-core}
		and absorbing the term
		$C\eps^{4/d}\|v_h\|_{L_t^\infty L_x^2(I_m)\cap L_t^2L_x^{\frac{2d}{d-2}}(I_m)}$ for sufficiently small
		$\eps$, we obtain
		\begin{equation}\label{eq:increment-common-bound}
			\begin{aligned}
				\|v_h\|_{L_t^\infty L_x^2(I_m)\cap L_t^2L_x^{\frac{2d}{d-2}}(I_m)}
				\lesssim_u{}&
				\left(\sum_{\beta=1}^B
				\|v_h(a_\beta)\|_2^2\right)^{1/2}
				+\sqrt{\frac Km}\,\mathcal H_h(c_0m;I_m)\\
				&+h\sqrt K\sum_{\ell\lesssim m}
				\ell^{3/2}\omega(c_0\ell)
				+hm\left(\sum_{J_j\subset I_m}N_j^2\right)^{1/2}.
			\end{aligned}
		\end{equation}
		
		\smallskip
		\noindent\emph{Proof of \eqref{eq:increment-coarse}.}
		Since any two consecutive intervals $E_\beta$ are
		separated by at least one characteristic interval
		with $N_j>m/C_0$, by \eqref{eq:sumK} we have
		\begin{equation*}
			\begin{aligned}
				B
				&\le1+\#\{J_j\subset I:N_j>m/C_0\} \le1+\frac{C_0}{m}
				\sum_{\substack{J_j\subset I\\N_j>m/C_0}}N_j
				\lesssim_u1+\frac Km.
			\end{aligned}
		\end{equation*}
		Hence, by mass conservation, \eqref{eq:Hh-controls},
		and $m\le K$, we have
		\[
		\left(\sum_{\beta=1}^B
		\|v_h(a_\beta)\|_2^2\right)^{1/2}
		+\sqrt{\frac Km}\,\mathcal H_h(c_0m;I_m)
		\lesssim_u\sqrt{\frac Km}.
		\]
		On the other hand, since $\omega$ is bounded,
		by \eqref{eq:selected-square-clock} and $h\le4m^{-2}$,
		we obtain
		\[
		\begin{aligned}
			h\sqrt K\sum_{\ell\lesssim m}
			\ell^{3/2}\omega(c_0\ell)
			&\lesssim_u h\sqrt K\,m^{3/2}
			\lesssim_u\sqrt{\frac Km},\\
			hm\left(\sum_{J_j\subset I_m}N_j^2\right)^{1/2}
			&\lesssim_u hm\sqrt{mK}
			\lesssim_u\sqrt{\frac Km}.
		\end{aligned}
		\]
		Substituting these estimates into
		\eqref{eq:increment-common-bound} and taking the
		supremum over $0<h\le4m^{-2}$, we get 
		\eqref{eq:increment-coarse}.
		
		\smallskip
		\noindent\emph{Proof of \eqref{eq:increment-small}.}
		Since $N_j\le1$, we have $I_m=I$ for $m\ge C_0$, and
		\eqref{eq:increment-common-bound} becomes
		\[
		\begin{aligned}
			\|v_h\|_{L_t^\infty L_x^2(I)\cap L_t^2L_x^{\frac{2d}{d-2}}(I)}
			\lesssim_u{}&
			\|v_h(0)\|_2
			+\sqrt{\frac Km}\,\mathcal H_h(c_0m;I)\\
			&+h\sqrt K\sum_{\ell\lesssim m}
			\ell^{3/2}\omega(c_0\ell)
			+hm\left(\sum_{J_j\subset I}N_j^2\right)^{1/2}.
		\end{aligned}
		\]
		Since $h\le4m^{-2}$, we have 
		\[
		h\sqrt K\sum_{\ell\lesssim m}
		\ell^{3/2}\omega(c_0\ell)
		\lesssim
		\left(m^{-3/2}\sum_{\ell\lesssim m}
		\ell^{3/2}\omega(c_0\ell)\right)
		\sqrt{\frac Km}.
		\]
	Furthermore, splitting the dyadic sum at $A>0$ and using
	the monotonicity of $\omega$, we obtain
\[
\begin{aligned}
	m^{-3/2}\sum_{\ell\lesssim m}
	\ell^{3/2}\omega(c_0\ell)
	&\quad\le
	m^{-3/2}\sum_{\substack{\ell\lesssim m\\\ell\le A}}
	\ell^{3/2}\omega(c_0\ell)
	+m^{-3/2}\sum_{\substack{\ell\lesssim m\\\ell>A}}
	\ell^{3/2}\omega(c_0\ell)\\
	&\quad\lesssim_u
	m^{-3/2}A^{3/2}
	+m^{-3/2}\omega(c_0A)m^{3/2}.
\end{aligned}
\]
which tends to zero by 
first letting $m\to\infty$ and then $A\to\infty$.

Next,  by \eqref{eq:sumK},
		\[
		hm\left(\sum_{J_j\subset I}N_j^2\right)^{1/2}
		\lesssim_u hm\sqrt K
		\lesssim_u m^{-1/2}\sqrt{\frac Km}.
		\]
		Combining these bounds with \eqref{eq:Hh-small},  we obtain
		\[
		\begin{aligned}
			\sup_{0<h\le4m^{-2}}\|v_h\|_{L_t^\infty L_x^2(I)\cap L_t^2L_x^{\frac{2d}{d-2}}(I)}
			\lesssim_u{}&
			\sup_{0<h\le4m^{-2}}\|v_h(0)\|_2\\
			&+\left(\omega_1(c_0m)
			+m^{-3/2}\sum_{\ell\lesssim m}
			\ell^{3/2}\omega(c_0\ell)
			+m^{-1/2}\right)\sqrt{\frac Km}.
		\end{aligned}
		\]
		By $L^2$ continuity at $t=0$ and the preceding bounds, both the first term
		and the coefficient of $\sqrt{K/m}$ tend to zero as $m\to\infty$,
		uniformly in $I$, proving \eqref{eq:increment-small}.
		
		Finally, taking $m=L$ in \eqref{eq:increment-small} with $K/2<L\le K$ gives
		\[
		\sup_{0<h\le4L^{-2}}\|v_h\|_{L_t^\infty L_x^2(I)\cap L_t^2L_x^{\frac{2d}{d-2}}(I)}
		\lesssim\rho_u(L)=o_K(1).
		\]
		This completes the proof of Proposition~\ref{prop:time-increments}.
	\end{proof}
	
\section{Exclusion of the rapid frequency cascade}
\label{sec:finite}

We now use the additional time regularity obtained in
Proposition~\ref{prop:finite-increments} to rule out the rapid frequency cascade
scenario in Theorem~\ref{thm:reduction}.

\begin{proposition}
	\label{prop:finite-rigidity}
	Let $u$ be the almost periodic solution given by
	Theorem~\ref{thm:reduction}. If
	\[
	K:=\int_0^\infty N(t)^3\dd t<\infty,
	\]
	then $u\equiv0$.
\end{proposition}

\begin{proof}
	We first show that $u$ is uniformly bounded in $H^1$.
	Since $K<\infty$, Proposition~\ref{prop:finite-increments}
	gives
	\begin{equation}\label{eq:finite-time-derivative}
	\|u_t\|_{L_t^\infty L_x^2([0,\infty))}
	\lesssim_u1.
	\end{equation}
	Testing \eqref{eq:nls} with $P_{\le D}^2u(t)$
	and using Lemma~\ref{lem:multiplier-bernstein}, we obtain
	\[
	\begin{aligned}
		\|\mathcal L_a^{1/2}P_{\le D}u(t)\|_2^2
		&\lesssim
		\|u_t(t)\|_2\|u(t)\|_2+
		\||u(t)|^{4/d}u(t)\|_{\frac{2d}{d+2}}
		\|u(t)\|_{\frac{2d}{d-2}}.
	\end{aligned}
	\]
	Letting $D\to\infty$ and using \eqref{eq:form},
	we conclude that $u(t)\in H^1$ for almost every $t\ge0$.
	
	We may therefore test \eqref{eq:nls} with $u(t)$
	and take real parts to obtain
	\begin{equation}\label{eq:energy-form-identity}
		\|\mathcal L_a^{1/2}u(t)\|_2^2
		+\mu\|u(t)\|_{\frac{2(d+2)}{d}}^{\frac{2(d+2)}{d}}
		=\Ree\ip{iu_t(t)}{u(t)}.
	\end{equation}
	By the decomposition in Lemma~\ref{lem:omega},
	H\"older's inequality, and Sobolev embedding, we have
	\[
	\|u(t)\|_{\frac{2(d+2)}{d}}^{\frac{2(d+2)}{d}}
	\le C_\eps N(t)^2M(u)
	+C_{d,a}\eps^{4/d}
	\|\mathcal L_a^{1/2}u(t)\|_2^2.
	\]
	Substituting this estimate into \eqref{eq:energy-form-identity},
	choosing $\eps$ sufficiently small, and using the uniform
	bound \eqref{eq:finite-time-derivative} on $u_t$ together with $N(t)\le1$, we obtain a uniform
	$H^1$ bound for almost every $t\ge0$.
	By weak lower semicontinuity and continuity in $L^2$,
	this bound extends to all times. Thus
	\[
	\sup_{t\ge0}\|u(t)\|_{H^1}\lesssim_u1.
	\]
	By the local theory in the energy space
	(see \cite[Section~3]{Dinh}) and uniqueness of strong
	$L^2$ solutions, $u$ conserves the energy $E_\mu$ defined in \eqref{eq:energy}.
	
	We next show that the kinetic energy of $u$ tends to zero
	along a sequence of times.
	Since $K<\infty$, it follows from \eqref{eq:sumK}
	and the local constancy of $N(t)$ that
	$N(t)\to0$ as $t\to\infty$.
	Consequently, by the compactness of $\calK$, for every
	fixed $\eta>0$, we have
	\begin{equation}\label{eq:cascade-mass-tail}
		\|P_{>\eta}u(t)\|_2\longrightarrow0
		\qquad\text{as }t\to\infty.
	\end{equation}
	Interpolating between $L^2$ and $\dot H^1$ and using
	the uniform $H^1$ bound, we obtain
	\begin{equation}\label{eq:cascade-critical-tail}
		\begin{aligned}
			\|P_{>\eta}^2u(t)\|_{\frac{2(d+2)}{d}}
			&\lesssim
			\|P_{>\eta}^2u(t)\|_2^{\frac{2}{d+2}}
			\|\mathcal L_a^{1/2}P_{>\eta}^2u(t)\|_2^{\frac{d}{d+2}}\\
			&\lesssim_u
			\|P_{>\eta}u(t)\|_2^{\frac{2}{d+2}}
			\longrightarrow0
			\qquad\text{as }t\to\infty.
		\end{aligned}
	\end{equation}
	
	To convert the above two decay estimates   into that of the
	kinetic energy, we use the equation once again.
	Choose a sequence of times $s_j\to\infty$ at which
	\eqref{eq:nls} holds in $H^{-1}$ and
	$\|u_t(s_j)\|_2\lesssim_u1$.
	Testing \eqref{eq:nls} at $s_j$ with $P_{>\eta}^2u(s_j)$
	and using the uniform $H^1$ bound, we obtain
	\begin{equation}\label{eq:cascade-high-kinetic}
		\begin{aligned}
			\|\mathcal L_a^{1/2}P_{>\eta}u(s_j)\|_2^2
			&=\Ree\ip{iu_t(s_j)}{P_{>\eta}^2u(s_j)}
			-\mu\Ree\int |u(s_j)|^{4/d}u(s_j)
			\overline{P_{>\eta}^2u(s_j)}\dd x\\
			&\le
			\|u_t(s_j)\|_2\|P_{>\eta}^2u(s_j)\|_2
			+\|u(s_j)\|_{\frac{2(d+2)}{d}}^{1+\frac4d}
			\|P_{>\eta}^2u(s_j)\|_{\frac{2(d+2)}{d}}\\
			&\lesssim_u
			\|P_{>\eta}^2u(s_j)\|_2
			+\|P_{>\eta}^2u(s_j)\|_{\frac{2(d+2)}{d}}
			\longrightarrow0
		\end{aligned}
	\end{equation}
	as $j\to\infty$, by \eqref{eq:cascade-mass-tail}
	and \eqref{eq:cascade-critical-tail}.
	On the other hand, spectral localization gives
	\begin{equation}\label{eq:cascade-low-kinetic}
		\|\mathcal L_a^{1/2}P_{\le\eta}u(s_j)\|_2
		\lesssim\eta\|u(s_j)\|_2\lesssim_u\eta.
	\end{equation}
	Combining \eqref{eq:cascade-high-kinetic} and
	\eqref{eq:cascade-low-kinetic} and letting first
	$j\to\infty$ and then $\eta\downarrow0$, we obtain
	\begin{equation}\label{eq:cascade-kinetic-limit}
	\lim_{j\to\infty}\|\mathcal L_a^{1/2}u(s_j)\|_2=0.
	\end{equation}
	
	Moreover, by the Gagliardo--Nirenberg inequality \eqref{eq:sharp-GN} and mass
	conservation, \eqref{eq:cascade-kinetic-limit} implies
	$\|u(s_j)\|_{\frac{2(d+2)}{d}}\to0$.
	Energy conservation therefore gives
	\[
	E_\mu(u(0))=\lim_{j\to\infty}E_\mu(u(s_j))=0.
	\]
	By the coercivity estimate \eqref{eq:potential-coercivity},
	we conclude that $u\equiv0$. This completes the proof of
	Proposition~\ref{prop:finite-rigidity}.
\end{proof}

	\section{Exclusion of the quasi-soliton scenario}
	\label{sec:rigidity}
	
	In this section, we exclude the quasi-soliton scenario
	$K([0,\infty))=\infty$ in Theorem~\ref{thm:reduction}
	by a time-dependent Morawetz argument. Together with
	Proposition~\ref{prop:finite-rigidity}, this proves
	Theorem~\ref{thm:rigidity} and thus completes the proof of
	Theorem~\ref{thm:scattering}.
	
	Throughout this section, we suppose the solution $u$ from Theorem~\ref{thm:reduction} satisfies
	$K([0,\infty))=\infty$. For each characteristic endpoint $T=t_j>0$,
	set $I=[0,T]$ and $K=K(I)=\int_0^T N(t)^3\dd t$.
	Then $K\to\infty$ as $j\to\infty$. For the approximation below,
	take $L$ to be the largest dyadic number at most $K$, so that $K/2<L\le K$.
	
	\subsection{Preparations for the Morawetz argument}
	\label{subsec:rigidity-approximation}
	
	In this subsection, we collect two auxiliary results
	for the time-dependent Morawetz argument: an elliptic
	approximation and a smoothed frequency scale.
	
	Since $u$ is only known to have mass regularity, we cannot
	apply the Morawetz identity directly. Choose a nonnegative
	$\psi\in C_c^\infty((0,1))$ with integral one and set
	\begin{equation}\label{eq:top-time-average}
		u_L(t)=\int_0^1\psi(s)u(t+s/L^2)\dd s.
	\end{equation}
	Although this temporal average has energy regularity
	and a small error in the evolution equation, it does not
	directly provide the weighted endpoint derivative bound
	needed to control the Morawetz error. We therefore introduce
	a nonlinear elliptic correction by solving
	\begin{equation}\label{eq:elliptic-comparison-intro}
		(\mathcal L_a+L^2)z_L+\mu|z_L|^{4/d}z_L
		=i\partial_tu_L+L^2u_L.
	\end{equation}
	Using a contraction mapping argument near $u_L$,
	together with the time-increment estimates
	\eqref{eq:increment-coarse} and \eqref{eq:increment-small}
	in Proposition~\ref{prop:time-increments}, we obtain
	the following approximation result.
	
	\begin{proposition}
		\label{prop:elliptic-approximation}
		For all sufficiently large $K$, there exists a solution
		$z=z_L\in C^1(I;H^1)$ of
		\eqref{eq:elliptic-comparison-intro} such that
		\begin{equation}\label{eq:rigidity-inputs}
			\begin{gathered}
				\|z-u\|_{L_t^\infty L_x^2(I)}=o_K(1),\\
				\sup_{J_j\subset I}
				\|z\|_{L_t^2L_x^{\frac{2d}{d-2}}(J_j)}
				\lesssim_u1,
				\qquad
				\sup_{t\in I}\|\nabla z(t)\|_2=o_K(K),
			\end{gathered}
		\end{equation}
		where $o_K(1)\to0$ as $K\to\infty$,  and $o_K(K)=Ko_K(1)$. Moreover, 
		the sum $\mathcal L_az+\mu|z|^{4/d}z$  belongs to $C(I;L^2)$, and we can write 
		\begin{equation}\label{eq:approx-evolution}
			iz_t=\mathcal L_az+\mu|z|^{4/d}z+G_L,
			\qquad
			\|G_L\|_{L_t^2L_x^{\frac{2d}{d+2}}(I)}=o_K(1).
		\end{equation}
		Finally, if a real vector field $b=b(t,x)$ satisfies,
		on each $J_j\subset I$,
		\begin{equation}\label{eq:multiplier-spatial-bounds}
			|b(t,x)|\le C_b\min\{1,N_j|x|\},
			\qquad
			|\operatorname{div}b(t,x)|\le C_bN_j,
		\end{equation}
		then
		\begin{equation}\label{eq:elliptic-multiplier-main}
			\left\|b\cdot\nabla z+\tfrac12(\operatorname{div}b)z\right\|_{L_t^2L_x^{\frac{2d}{d-2}}(I)}
			\lesssim_u C_bK.
		\end{equation}
	
	\end{proposition}
	
	The construction and proof are given in
	Appendix~\ref{app:elliptic}.
	
	To control the error arising from the time dependence
	of the Morawetz weight, we also need a smoothed frequency
	scale satisfying the following properties.
	
	\begin{lemma}\label{lem:smoothed-scale}
		There exist constants $J_0>1$ and $C_0,C<\infty$
		such that, for each integer $k\ge1$, there is a
		positive locally Lipschitz scale $n=n_k$ satisfying
		\begin{equation}\label{eq:smoothing-comparison}
			J_0^{-k}N(t)\lesssim_u n(t)\lesssim_u N(t),
			\qquad |n'(t)|\le C_0n(t)^3
			\quad\text{a.e.}
		\end{equation}
		Moreover,
		\begin{equation}\label{eq:smoothing-variation}
			\int_I n(t)N(t)^2\dd t\gtrsim_k K(I),
			\qquad
			\int_I\frac{|n'(t)|^2}{n(t)^3}\dd t
			\le C\left(1+\frac1k\int_I n(t)N(t)^2\dd t\right).
		\end{equation}
		The upper-bound constants are independent of $k$ and $T$.
		On the characteristic intervals, we also have
		\begin{equation}\label{eq:cell-n-sum}
			\sup_{J_j}n\lesssim_u\inf_{J_j}n,
			\qquad
			\sum_{J_j\subset I}\sup_{J_j}n\lesssim_u\int_I n(t)N(t)^2\dd t.
		\end{equation}
	\end{lemma}
	
	The proof of Lemma~\ref{lem:smoothed-scale} is given in
	Appendix~\ref{app:smoothing}.
	
	\subsection{Morawetz identity and localized coercivity}
	
	Using the approximation $z=z_L$ and the smoothed frequency
	scale $n$ from Subsection~\ref{subsec:rigidity-approximation},
	we now establish a time-dependent Morawetz identity and derive
	lower bounds for its spatial terms.
	
We choose a convex weight that is approximately quadratic
on the spatial scale $|x|\ll A/n(t)$ and has a uniformly
bounded gradient.  More precisely, fix $A\ge1$ and define
\begin{equation*}
	\phi(t,x)=\frac1{n(t)}\sqrt{A^2+n(t)^2|x|^2}.
\end{equation*}
	At fixed $t$, write $n=n(t)$. Direct computation gives
	\[
	\partial_r^2\phi=\frac{A^2n}{(A^2+n^2|x|^2)^{3/2}},
	\qquad \frac{\partial_r\phi}{r}=\frac{n}{(A^2+n^2|x|^2)^{1/2}},
	\qquad r=|x|.
	\]
	Thus $\partial_r^2\phi\le\partial_r\phi/r$. Direct computation also gives
	\begin{equation}\label{eq:radial-weight-identities}
		\begin{aligned}
			\Delta\phi&=(d-1)\frac{\partial_r\phi}{r}+\partial_r^2\phi
			\le \frac{dn}{A},\\
			-\Delta^2\phi&=\frac{(d-1)(d-3)n^3}{(A^2+n^2|x|^2)^{3/2}}
			+\frac{6(d-3)A^2n^3}{(A^2+n^2|x|^2)^{5/2}} +\frac{15A^4n^3}{(A^2+n^2|x|^2)^{7/2}}\ge0,\\
			\frac{r^{-1}\partial_r\phi-\partial_r^2\phi}{r^2}
			&=\frac{n^3}{(A^2+n^2|x|^2)^{3/2}}\le\frac{n^3}{A^3}, \quad\text{and}\quad 
			\left|\sqrt{\partial_r^2\phi}\,\Delta\sqrt{\partial_r^2\phi}\right|
			\lesssim_d\frac{n^3}{A^3}.
		\end{aligned}
	\end{equation}

	Define the Morawetz action by
	\begin{equation}\label{eq:action}
		\mathcal M(t)=2\Imm\int\overline{z(t)}\,
		\nabla\phi(t,x)\cdot\nabla z(t)\dd x.
	\end{equation}
	
	Write $\{f,g\}_p=\Ree(f\nabla\overline g-g\nabla\overline f)$
	for the momentum bracket. For $z\in C^1(I;H^1)$ from
	Proposition~\ref{prop:elliptic-approximation}, applying the localized virial computation
	of \cite[Section~5]{Dinh} and \cite[Section~2.5]{LMM} to the equation
	\eqref{eq:approx-evolution}, we obtain the following Morawetz identity.
	\begin{lemma}
		For fixed $I,L,A,k$, the action \eqref{eq:action} satisfies
		the following identity in integrated form.
		\begin{equation}\label{eq:forced-identity}
			\begin{split}
				\mathcal M'(t)
				={}&4\int\partial_j\partial_k\phi
				\Ree(\partial_jz\,\overline{\partial_kz})
				-\int\Delta^2\phi|z|^2
				+4a\int\frac{x\cdot\nabla\phi}{|x|^4}|z|^2\\
				&+\frac{4\mu}{d+2}
				\int\Delta\phi|z|^{\frac{2(d+2)}{d}} +2\Imm\int\overline z\,
				\partial_t\nabla\phi\cdot\nabla z
				+2\int\nabla\phi\cdot\{G_L,z\}_p,
			\end{split}
		\end{equation}
		where spatial integrals are over $\R^d$ and repeated
		indices are summed.
	\end{lemma}

	\begin{lemma}[Estimates for the boundary terms and the error term]
		\label{lem:virial-boundary-error}
		For the action \eqref{eq:action} and the error term $G_L$ in
		\eqref{eq:approx-evolution}, we have
		\begin{equation}\label{eq:virial-boundary-error}
			|\mathcal M(0)|+|\mathcal M(T)|=o_K(K),
			\qquad
			\int_I\left|2\int\nabla\phi\cdot\{G_L,z\}_p\dd x\right|\dd t=o_K(K).
		\end{equation}
	\end{lemma}
	
	\begin{proof}
		Differentiating the weight in $x$, we obtain
		\begin{equation}\label{eq:morawetz-weight-gradient}
			\nabla\phi=\frac{nx}{\sqrt{A^2+n^2|x|^2}},
			\qquad
			|\nabla\phi|\le\min\{1,n|x|/A\}.
		\end{equation}
		Thus, by
		\eqref{eq:action} and \eqref{eq:rigidity-inputs},
		\[
		\sup_{t\in I}|\mathcal M(t)|
		\le 2\sup_{t\in I}\|z(t)\|_2\|\nabla z(t)\|_2
		\lesssim_u\sup_{t\in I}\|\nabla z(t)\|_2=o_K(K).
		\]
		On each $J_j$, \eqref{eq:smoothing-comparison} and
		\eqref{eq:scale-local-constancy} give $n(t)\lesssim_u N(t)\sim_u N_j$.
		The gradient bound \eqref{eq:morawetz-weight-gradient} and the estimate
		$0\le\Delta\phi\le dn/A$ from \eqref{eq:radial-weight-identities}
		then give \eqref{eq:multiplier-spatial-bounds} for $b=\nabla\phi$,
		uniformly in $A\ge1$ and $k$. Hence
		\eqref{eq:elliptic-multiplier-main} gives
		\begin{equation}\label{eq:Morawetz-multiplier-cost}
			\left\|\nabla\phi\cdot\nabla z+\tfrac12(\Delta\phi)z\right\|
			_{L_t^2L_x^{\frac{2d}{d-2}}(I)}\lesssim_u K.
		\end{equation}
		For the error term, integration by parts in space gives
		\[
			2\int\nabla\phi\cdot\{G_L,z\}_p\dd x
			=4\Ree\ip{G_L}{\nabla\phi\cdot\nabla z+\tfrac12(\Delta\phi)z}.
		\]
		By H\"older's inequality,
		\eqref{eq:approx-evolution}, and
		\eqref{eq:Morawetz-multiplier-cost}, we have
		\[
		\begin{aligned}
			&\int_I|\Ree\ip{G_L}{\nabla\phi\cdot\nabla z+\tfrac12(\Delta\phi)z}|\dd t\\
			&\quad\le \|G_L\|_{L_t^2L_x^{\frac{2d}{d+2}}(I)}
			\left\|\nabla\phi\cdot\nabla z+\tfrac12(\Delta\phi)z\right\|_{L_t^2L_x^{\frac{2d}{d-2}}(I)}
			=o_K(K).
		\end{aligned}
		\]
		This completes the proof of lemma \ref{lem:virial-boundary-error}.
	\end{proof}
	
We next establish lower bounds for the sum of the kinetic
and potential terms in \eqref{eq:forced-identity}, which
we denote by
\[
\mathcal P(z)
=4\int\partial_j\partial_k\phi\,
\Ree(\partial_jz\,\overline{\partial_kz})\dd x
+4a\int\frac{x\cdot\nabla\phi}{|x|^4}|z|^2\dd x.
\]
Since $0<\partial_r^2\phi\le n/A$, we have
\begin{equation}\label{eq:sharp-localization}
	M\bigl(\sqrt{\partial_r^2\phi}\,z\bigr)
	\le\frac nA M(z).
\end{equation}
The following lemma relates $\mathcal P(z)$ to the
quadratic form of $\mathcal L_a$ and the weighted
kinetic energy.

\begin{lemma}[Weighted coercivity]
	\label{lem:weighted-coercivity}
	For every $z\in H^1$, at each fixed time, we have
	\begin{align}
		\mathcal P(z)
		&\ge4\bigl\|\mathcal L_a^{1/2}
		(\sqrt{\partial_r^2\phi}\,z)\bigr\|_2^2
		-C_{a,d}\frac{n^3}{A^3}M(z),
		\label{eq:weighted-energy-lower}\\
		\mathcal P(z)
		&\ge4\min\left\{1,1+\frac{4a}{(d-2)^2}\right\}
		\int\partial_r^2\phi\,|\nabla z|^2\dd x
		-C_{a,d}\frac{n^3}{A^3}M(z).
		\label{eq:weighted-Hardy-lower}
	\end{align}
\end{lemma}
	
	\begin{proof}
		Since $\partial_r^2\phi\le(\partial_r\phi)/r$,
		we have $D_x^2\phi\ge(\partial_r^2\phi)I_d$.
		Consequently, by \eqref{eq:radial-weight-identities},
		we have
		\[
		\begin{aligned}
			\mathcal P(z)
			&\ge 4\int\partial_r^2\phi|\nabla z|^2\dd x
			+4a\int\frac{\partial_r\phi}{r^3}|z|^2\dd x\\
			&=4\int\partial_r^2\phi
			\bigl(|\nabla z|^2+a|x|^{-2}|z|^2\bigr)\dd x
			+4a\int\frac{r^{-1}\partial_r\phi-\partial_r^2\phi}{r^2}\,|z|^2\dd x\\
			&\ge4\int\partial_r^2\phi
			\bigl(|\nabla z|^2+a|x|^{-2}|z|^2\bigr)\dd x
			-C_{a,d}\frac{n^3}{A^3}M(z).
		\end{aligned}
		\]
		
		Integration by parts gives
		\begin{equation}\label{eq:weighted-IMS}
			\begin{aligned}
				\bigl\|\nabla(\sqrt{\partial_r^2\phi}\,z)\bigr\|_2^2
				& =\int\partial_r^2\phi|\nabla z|^2\dd x
				-\int\sqrt{\partial_r^2\phi}\,
				\Delta\sqrt{\partial_r^2\phi}\,|z|^2\dd x.
			\end{aligned}
		\end{equation}
		Consequently, by \eqref{eq:form} and
		\eqref{eq:radial-weight-identities}, we obtain
		\[
		\begin{aligned}
			\int\partial_r^2\phi
			\bigl(|\nabla z|^2+a|x|^{-2}|z|^2\bigr)\dd x
			&\quad=\bigl\|\mathcal L_a^{1/2}(\sqrt{\partial_r^2\phi}\,z)\bigr\|_2^2
			+\int\sqrt{\partial_r^2\phi}\,
			\Delta\sqrt{\partial_r^2\phi}\,|z|^2\dd x\\
			&\quad\ge\bigl\|\mathcal L_a^{1/2}(\sqrt{\partial_r^2\phi}\,z)\bigr\|_2^2
			-C_d\frac{n^3}{A^3}M(z).
		\end{aligned}
		\]
		This proves \eqref{eq:weighted-energy-lower}.
		Furthermore, by \eqref{eq:form} and
		\eqref{eq:weighted-IMS}, we have
		\[
		\begin{aligned}
			\mathcal P(z)
			&\ge4\bigl\|\mathcal L_a^{1/2}(\sqrt{\partial_r^2\phi}\,z)\bigr\|_2^2
			-C_{a,d}\frac{n^3}{A^3}M(z)\\
			&\ge4\min\left\{1,1+\frac{4a}{(d-2)^2}\right\}
			\bigl\|\nabla(\sqrt{\partial_r^2\phi}\,z)\bigr\|_2^2
			-C_{a,d}\frac{n^3}{A^3}M(z)\\
			&\ge4\min\left\{1,1+\frac{4a}{(d-2)^2}\right\}
			\int\partial_r^2\phi|\nabla z|^2\dd x
			-C_{a,d}\frac{n^3}{A^3}M(z),
		\end{aligned}
		\]
		which proves \eqref{eq:weighted-Hardy-lower}.
	\end{proof}
	
	In the focusing case, the mass bound for $u$ reads $M(u)<\Mstar$
	by \eqref{eq:mass-thresholds}. Thus, by \eqref{eq:rigidity-inputs}, we may fix $\rho<1$
	such that, for all sufficiently large $K$,
	\begin{equation}\label{eq:approximate-mass-gap}
		\left(\frac{M(z(t))}{\Mstar}\right)^{2/d}
		\le\rho,\qquad t\in I.
	\end{equation}
Combining Lemma~\ref{lem:weighted-coercivity} with the
sharp Gagliardo--Nirenberg inequality, we obtain the
following lower bound for the sum of the first four
terms on the right-hand side of \eqref{eq:forced-identity}.
	
	\begin{lemma}
		The sum of the first four terms on the right-hand side
		of \eqref{eq:forced-identity} is
		\[
		\mathcal P(z)-\int\Delta^2\phi|z|^2\dd x
		+\frac{4\mu}{d+2}\int\Delta\phi
		|z|^{\frac{2(d+2)}{d}}\dd x.
		\]
For any fixed $C_1>0$ and sufficiently large $A/C_1$,
		this expression is bounded below, for either sign of $\mu$, by
		\begin{equation}\label{eq:spatial-lower}
			\begin{split}
				c\int\partial_r^2\phi\,|\nabla z|^2\dd x
				&+\frac{cn}{A}
				\int_{|x|\le C_1/N(t)}|z|^{\frac{2(d+2)}{d}}\dd x-\frac{C_dn}{A}
				\int_{|x|>C_1/N(t)}|z|^{\frac{2(d+2)}{d}}\dd x
				-C_{a,d,u}\frac{n^3}{A^3},
			\end{split}
		\end{equation}
		where $c>0$,  and all constants are independent of $A,C_1,k$. Moreover, one may take
		$C_d=0$ for $\mu=+1$. For $\mu=-1$, $c$ and the threshold for $A/C_1$
		may depend on $\rho$ in \eqref{eq:approximate-mass-gap}.
	\end{lemma}
	
	\begin{proof}
	We only give the proof for the focusing case $\mu=-1$,
	since the defocusing case $\mu=+1$ is simpler due to
	the positivity of the nonlinear term.
	
	Choose $0<\tau<1-\rho$. Taking a convex combination
	of \eqref{eq:weighted-energy-lower} and
	\eqref{eq:weighted-Hardy-lower} with coefficients
	$1-\tau$ and $\tau$, respectively, we obtain  
		\[
		\mathcal P(z)
		\ge4(1-\tau)
		\bigl\|\mathcal L_a^{1/2}(\sqrt{\partial_r^2\phi}\,z)\bigr\|_2^2
		+c_{a,d,\tau}\int\partial_r^2\phi\,|\nabla z|^2\dd x
		-C_{a,d}\frac{n^3}{A^3}M(z).
		\]
		Applying the sharp Gagliardo--Nirenberg inequality
		\eqref{eq:sharp-GN} to $\sqrt{\partial_r^2\phi}\,z$ and using \eqref{eq:sharp-localization}
		and \eqref{eq:approximate-mass-gap}, we obtain
		\begin{equation}\label{eq:focusing-weighted-positive}
		\mathcal P(z)
		\ge c_{a,d,\tau}\int\partial_r^2\phi\,|\nabla z|^2\dd x
		+\frac{4d(1-\tau)}{(d+2)\rho}\left(\frac An\right)^{2/d}
		\int\bigl|\sqrt{\partial_r^2\phi}\,z\bigr|^{\frac{2(d+2)}{d}}\dd x
		-C_{a,d,u}\frac{n^3}{A^3}.
		\end{equation}
		On the other hand, since $\Delta\phi\le dn/A$, we have 
		\begin{equation}\label{eq:focusing-nonlinear-split}
			\begin{aligned}
				-\frac{4}{d+2}&\int\Delta\phi \,|z|^{\frac{2(d+2)}{d}}\dd x
				\ge -\frac{4dn}{(d+2)A}\int|z|^{\frac{2(d+2)}{d}}\dd x\\
				&=-\frac{4dn}{(d+2)A}\int_{|x|\le C_1/N(t)}|z|^{\frac{2(d+2)}{d}}\dd x -\frac{4dn}{(d+2)A}\int_{|x|>C_1/N(t)}|z|^{\frac{2(d+2)}{d}}\dd x.
			\end{aligned}
		\end{equation}
		Next, we use the second term on the right-hand side of
		\eqref{eq:focusing-weighted-positive} to absorb the first term on the
		last line of \eqref{eq:focusing-nonlinear-split}.  Indeed, since
		$\partial_r^2\phi=(n/A)(1+n^2|x|^2/A^2)^{-3/2}$ and
		$n\lesssim_u N(t)$ by \eqref{eq:smoothing-comparison}, we have
		\begin{equation}\label{eq:focusing-interior-weight}
			\left(\frac An\right)^{2/d}
			\int_{|x|\le C_1/N(t)}\bigl|\sqrt{\partial_r^2\phi}\,z\bigr|^{\frac{2(d+2)}{d}}\dd x
			\ge \frac nA(1+CC_1^2/A^2)^{-\frac{3(d+2)}{2d}}
			\int_{|x|\le C_1/N(t)}|z|^{\frac{2(d+2)}{d}}\dd x.
		\end{equation}
		Since $\tau<1-\rho$, we may take $A/C_1$ large enough that
		$\frac{1-\tau}{\rho}(1+CC_1^2/A^2)^{-\frac{3(d+2)}{2d}}
		\ge 1+\frac{1-\tau-\rho}{2\rho}$.
		By \eqref{eq:focusing-interior-weight}, the absorption therefore leaves
		the interior integral with coefficient at least $cn/A$ for some $c>0$.
		Keeping the exterior error and using $-\Delta^2\phi\ge0$, we obtain  \eqref{eq:spatial-lower}.
	\end{proof}
	 
	\subsection{Exclusion of quasi-solitons}
	
	In this subsection, we use the results of the preceding two subsections
	to exclude the quasi-soliton.

	\begin{proposition}\label{P1}
		Let $u$ be the almost periodic solution given by
		Theorem~\ref{thm:reduction}. If
		\[
		\int_0^\infty N(t)^3\dd t=\infty,
		\]
		then $u\equiv0$.
	\end{proposition}
	
	\begin{proof}
		Suppose that $u\not\equiv0$. In the focusing case,
		fix the mass gap $\rho$ as in \eqref{eq:approximate-mass-gap}.
		For sufficiently large $A/C_1$, integrating
		\eqref{eq:forced-identity} over $I$ and applying
		\eqref{eq:virial-boundary-error} and \eqref{eq:spatial-lower}, we obtain
		\begin{equation}\label{eq:integrated-Morawetz-rigidity}
			\begin{aligned}
				&c\int_I\int\partial_r^2\phi|\nabla z|^2\dd x\dd t
				+\frac cA\int_I n(t)
				\int_{|x|\le C_1/N(t)}
				|z|^{\frac{2(d+2)}{d}}\dd x\dd t\\
				&\quad\le o_K(K)
				+\frac CA\int_I n(t)
				\int_{|x|>C_1/N(t)}
				|z|^{\frac{2(d+2)}{d}}\dd x\dd t\\
				&\qquad+\frac C{A^3}\int_I n(t)^3\dd t
				+2\int_I\left|\Imm\int\overline z\,
				\partial_t\nabla\phi\cdot\nabla z\dd x\right|\dd t,
			\end{aligned}
		\end{equation}
		where $c,C>0$ are independent
		of $C_1,A,k$.
		
		We claim that for each $\eps>0$, if $C_1$ is sufficiently large
		depending on $u,\eps$, the following estimates hold for all
		sufficiently large $K$, with $c_u>0$ independent of $\eps,C_1,A,k$.
		\begin{equation}\label{eq:Morawetz-core-bound}
			\frac cA\int_I n(t)
			\int_{|x|\le C_1/N(t)}
			|z|^{\frac{2(d+2)}{d}}\dd x\dd t
			\ge\frac{c_u}{A}\int_I n(t)N(t)^2\dd t.
		\end{equation}
		\begin{equation}\label{eq:Morawetz-exterior-bound}
			\begin{aligned}
				\frac1A\int_I n(t)
				\int_{|x|>C_1/N(t)}
				|z|^{\frac{2(d+2)}{d}}\dd x\dd t
				&\lesssim_u\frac{\eps^{4/d}}A
				\int_I n(t)N(t)^2\dd t.
			\end{aligned}
		\end{equation}
		\begin{equation}\label{eq:Morawetz-localization-error}
			\frac1{A^3}\int_I n(t)^3\dd t
			\lesssim_u\frac1{A^3}\int_I n(t)N(t)^2\dd t.
		\end{equation}
		\begin{equation}\label{eq:Morawetz-time-error}
			\begin{aligned}
				&2\int_I\left|\Imm\int\overline z\,
				\partial_t\nabla\phi\cdot\nabla z\dd x\right|\dd t \le
				\frac c2\int_I\int
				\partial_r^2\phi|\nabla z|^2\dd x\dd t
				+C_uA\left(1+\frac1k
				\int_I n(t)N(t)^2\dd t\right).
			\end{aligned}
		\end{equation}

		Substituting \eqref{eq:Morawetz-core-bound}--\eqref{eq:Morawetz-time-error}
		into \eqref{eq:integrated-Morawetz-rigidity}, we obtain
		\begin{equation}\label{eq:final-Morawetz}
			\begin{aligned}
				\frac{c_u}{A}\int_I n(t)N(t)^2\dd t
				\le{}&o_K(K)+C_uA +C_u\left(\frac{\eps^{4/d}}A
				+\frac1{A^3}+\frac Ak\right)
				\int_I n(t)N(t)^2\dd t,
			\end{aligned}
		\end{equation}
		Choosing $\eps$ small and then $C_1$, $A$, and $k$ successively large,
		we absorb the last term in \eqref{eq:final-Morawetz} and obtain
		\[
			\frac{c_u}{2A}\int_I n(t)N(t)^2\dd t\le o_K(K)+C_uA.
		\]
		With these parameters fixed, \eqref{eq:smoothing-variation} gives
		$\int_I n(t)N(t)^2\dd t\gtrsim_k K$. Dividing by $K$ and letting
		$K\to\infty$ gives a contradiction, completing the proof of Proposition \ref{P1}.

		It therefore remains to verify \eqref{eq:Morawetz-core-bound}--\eqref{eq:Morawetz-time-error}.

		\smallskip
		\noindent\textbf{Proof of \eqref{eq:Morawetz-core-bound}.}
		By almost periodicity, there is a constant
		$C_{\mathrm{mass}}>0$ such that
		\[
		\inf_{t\ge0}
		\int_{|x|\le C_{\mathrm{mass}}/N(t)}
		|u(t,x)|^2\dd x
		\ge\frac12M(u)>0.
		\]
		By the mass approximation in \eqref{eq:rigidity-inputs},
		a uniform positive lower bound also holds for $z$
		on $I$ for sufficiently large $K$.
		Thus H\"older's inequality gives
		\begin{equation*}
			\int_{|x|\le C_{\mathrm{mass}}/N(t)}
			|z(t,x)|^{\frac{2(d+2)}{d}}\dd x
			\gtrsim_u N(t)^2.
		\end{equation*}
		Multiplying by $cn(t)/A$ and integrating over $I$ gives
		\eqref{eq:Morawetz-core-bound} for $C_1\ge C_{\mathrm{mass}}$.

		\smallskip
		\noindent\textbf{Proof of \eqref{eq:Morawetz-exterior-bound}.}
		Given $\eps>0$, by almost periodicity and
		\eqref{eq:rigidity-inputs}, we may choose
		$C_1\ge C_{\mathrm{mass}}$ sufficiently large such that
		\begin{equation}\label{eq:morawetz-exterior-mass}
		\sup_{t\in I}
		\|z(t)\|_{L^2(|x|>C_1/N(t))}\le\eps
		\end{equation}
		for all sufficiently large $K$.
		Applying H\"older's inequality in space and then using
		\eqref{eq:morawetz-exterior-mass} and \eqref{eq:rigidity-inputs}, we obtain
		\begin{equation*}
			\begin{aligned}
				\int_{J_j}\int_{|x|>C_1/N(t)}
				|z|^{\frac{2(d+2)}{d}}\dd x\dd t
				&\quad\le
				\left(\sup_{t\in J_j}\|z(t)\|_{L^2(|x|>C_1/N(t))}\right)^{4/d}
				\|z\|_{L_t^2L_x^{\frac{2d}{d-2}}(J_j)}^2\\
				&\quad\le\eps^{4/d}\|z\|_{L_t^2L_x^{\frac{2d}{d-2}}(J_j)}^2
				\lesssim_u\eps^{4/d}.
			\end{aligned}
		\end{equation*}
		Multiplying each bound by $A^{-1}\sup_{J_j}n$, summing over $J_j\subset I$,
		and applying \eqref{eq:cell-n-sum} gives \eqref{eq:Morawetz-exterior-bound}.

		\smallskip
		\noindent\textbf{Proof of \eqref{eq:Morawetz-localization-error}.}
	Since $n\lesssim_u N$ by \eqref{eq:smoothing-comparison},
	we have $n^3\lesssim_u nN^2$. Integrating over $I$
	immediately yields \eqref{eq:Morawetz-localization-error}.

		\smallskip
		\noindent\textbf{Proof of \eqref{eq:Morawetz-time-error}.}
		Since $\partial_t\nabla\phi=(n'/n)x\,\partial_r^2\phi$ for almost every $t$, we have  
		\begin{equation*}
			\frac{|\partial_t\nabla\phi|^2}{\partial_r^2\phi}
			=\frac{|n'|^2}{n^2}r^2\partial_r^2\phi
			=A\frac{|n'|^2}{n^3}\frac{(nr/A)^2}{(1+(nr/A)^2)^{3/2}}
			\le A\frac{|n'|^2}{n^3}.
		\end{equation*}
	Applying   Cauchy--Schwarz inequality followed
	by Young's inequality, and using the above estimate together
	with the uniform mass bound for $z$, we obtain
		\[
		\begin{aligned}
			\left|2\Imm\int\overline z\,
			\partial_t\nabla\phi\cdot\nabla z\dd x\right|
			&\le2\left(\int\partial_r^2\phi|\nabla z|^2
			\dd x\right)^{1/2}
			\left(\int\frac{|\partial_t\nabla\phi|^2}
			{\partial_r^2\phi}|z|^2\dd x\right)^{1/2}\\
			&\le\frac c2\int\partial_r^2\phi|\nabla z|^2\dd x
			+C_uA\frac{|n'|^2}{n^3},
		\end{aligned}
		\]
		where $c$ is the constant in
		\eqref{eq:integrated-Morawetz-rigidity}.
		Integrating over $I$ and applying \eqref{eq:smoothing-variation}
		gives \eqref{eq:Morawetz-time-error}.
	\end{proof}

	\appendix 
	
	 \section{Construction of the nonlinear elliptic approximation}\label{app:elliptic}
	
In this appendix, we prove Proposition~\ref{prop:elliptic-approximation}.
We write $F(v)=|v|^{4/d}v$ and, with $\psi$ as in
\eqref{eq:top-time-average}, set
\[
Q_mg(t)=\int_0^1\psi(s)g(t+s/m^2)\dd s,\qquad
u_m=Q_mu,\qquad e_m=Q_mF(u)-F(u_m).
\]
We first establish some pointwise-in-time estimates for the temporal
average $u_m$ and the error $e_m$.
For $m\ge C_0N_j$ and $t\in J_j$, the interval $[t,t+m^{-2}]$ lies in
$J_j^+$ and has length $(N_j/m)^2$ in normalized time.
Thus \eqref{eq:normalized-short-time} and the definition of $Q_m$ give, uniformly in $j$,
\begin{equation}\label{eq:average-short-time}
\sup_{t\in J_j}\bigl(\|u_m(t)-u(t)\|_2+\|u\|_{L_t^2L_x^{\frac{2d}{d-2}}([t,t+m^{-2}])}\bigr)=o_{m/N_j}(1),
\end{equation}
where $o_{m/N_j}(1)\to0$ as $m/N_j\to\infty$.
Then by mass conservation, H\"older's inequality, and
Cauchy--Schwarz in time, we have
\[
\begin{aligned}
	&\|u_m(t)\|_{\frac{2d}{d-2}}
	+\|Q_mF(u)(t)\|_{\frac{2d}{d+2}}
	+\|e_m(t)\|_{\frac{2d}{d+2}} \lesssim_u m
	\|u\|_{L_t^2L_x^{\frac{2d}{d-2}}([t,t+m^{-2}])}
	=m\,o_{m/N_j}(1).
\end{aligned}
\]
Moreover, integration by parts in time variable gives
\begin{equation}
	m^{-2}(Q_mg)'(t)
	=-\int_0^1\psi'(s)[g(t+s/m^2)-g(t)]\dd s.\label{E2}
\end{equation}
Applying \eqref{E2} with $g=u$ and using the $L^2$ time-increment bound
in \eqref{eq:normalized-short-time}, we obtain
$m^{-2}\|u_m'(t)\|_2=o_{m/N_j}(1)$ uniformly on $J_j$.

 We next show that $u_m\in C_t^1H_x^1$.
 Applying $Q_m$ to \eqref{eq:nls} gives
 \begin{equation}\label{eq:averaged-nls}
 \mathcal L_au_m=iu_m'-\mu Q_mF(u).
 \end{equation}
 Testing this equation with the squared spectral cutoff
 $P_{\le D}^2u_m$ and using Lemma~\ref{lem:multiplier-bernstein} gives
 \[
 \|\mathcal L_a^{1/2}P_{\le D}u_m\|_2^2\lesssim \|u_m'\|_2\|u_m\|_2+\|Q_mF(u)\|_{\frac{2d}{d+2}}\|u_m\|_{\frac{2d}{d-2}}.
 \]
 Letting $D\to\infty$ and using the preceding estimates together
 with \eqref{eq:form}, we obtain
 $m^{-1}\|\nabla u_m\|_2=o_{m/N_j}(1)$.
 Moreover, the averaged equation gives
 $u_m=(\mathcal L_a+1)^{-1}
 \bigl(iu_m'+u_m-\mu Q_mF(u)\bigr)$.
 By temporal smoothing, $u_m\in C_t^\infty L_x^2$
 and $Q_mF(u)\in C_t^\infty H_x^{-1}$.
 The boundedness of $(\mathcal L_a+1)^{-1}:H^{-1}\to H^1$
 then yields $u_m\in C_t^1H_x^1$.
\begin{remark*}
	The above temporal average $u_m$ provides an approximation of $u$.  However, to obtain the
	weighted spatial derivative estimate required in the
	Morawetz argument, we introduce below a nonlinear elliptic
	approximation $z_m$ of $u_m$.  
\end{remark*}

To prepare for the construction of $z_m$ and its comparison
across dyadic scales, we establish long-time estimates for
the temporal averages and their errors at two adjacent scales.
For dyadic $0<m\le L$, let $E_m=I_{m/2}$, with $I_m$ as in
\eqref{eq:selected-intervals}.We claim that
\begin{equation}\label{eq:average-time-bounds}
	\begin{aligned}
		&\sum_{s\in\{m,m/2\}}\bigg[
		\|u_s-u\|_{L_t^2L_x^{\frac{2d}{d-2}}(E_m)}
		+\|e_s\|_{L_t^2L_x^{\frac{2d}{d+2}}(E_m)}\\
		&\qquad\qquad
		+m^{-2}\Big(
		\|u_s'\|_{L_t^2L_x^{\frac{2d}{d-2}}(E_m)}
		+\|(Q_sF(u))'\|_{L_t^2L_x^{\frac{2d}{d+2}}(E_m)}
		\Big)\bigg]
		\lesssim_u\sqrt{K/m},
	\end{aligned}
\end{equation}
with the right-hand side replaced by $o_K(1)$ when $m=L$.
Indeed, we can first show that each term on the left-hand side
of \eqref{eq:average-time-bounds} is bounded by
\[
C_u\sup_{0<h\le4m^{-2}}
\|u(\cdot+h)-u\|_{L_t^2L_x^{\frac{2d}{d-2}}(E_m)}.
\]
For the first term, this follows directly from the
definition of $u_s$ and Minkowski's inequality.
For the second term, we write
  $e_s=(Q_sF(u)-F(u))+(F(u)-F(u_s))$ 
and apply \eqref{eq:diffendpoint}, together with mass
conservation and the bound $\|u_s(t)\|_2\le\|u(0)\|_2$.
The last two terms are controlled by applying
\eqref{E2} with $g=u$ and $g=F(u)$, respectively,
and using \eqref{eq:diffendpoint} for the latter.

Since $E_m\subset I_m$, the estimate
\eqref{eq:increment-coarse} yields \eqref{eq:average-time-bounds}.
Moreover, when $m=L$ and $K$ is sufficiently large,
we have $E_L=I$, so the improved bound $o_K(1)$ follows
from \eqref{eq:increment-small}.

With these estimates in hand, we  now construct the nonlinear elliptic
approximation $z_m$ in a neighborhood of $u_m$.
\begin{proposition}\label{prop:elliptic-branch}
	For $C_0$ sufficiently large, on each $J_j$ with $m\ge C_0N_j$, there exists $z_m\in C_t^1H_x^1$ solving
	\begin{equation}\label{eq:elliptic-comparison}
		(\mathcal L_a+m^2)z_m+\mu F(z_m)=iu_m'+m^2u_m.
	\end{equation}
	Writing $\xi_m=z_m-u_m$, we have
	\begin{equation}\label{eq:elliptic-correction-bound}
	\|\xi_m\|_{H_m}+\|\xi_m\|_{\frac{2d}{d-2}}\lesssim\|e_m\|_{\frac{2d}{d+2}},
	\end{equation}
	where $H_m$ denotes the space $H^1$ equipped with the norm
	\[
	\|f\|_{H_m}^2=\|\mathcal L_a^{1/2}f\|_2^2+m^2\|f\|_2^2.
	\]
	In particular, $z_L$ satisfies \eqref{eq:rigidity-inputs}.
\end{proposition}

\begin{proof}
Define
$D(v,w)=\int_0^1 F'((1-s)v+sw)\dd s$,
where $F'$ denotes the real differential of $F$, given by
$F'(z)h=\partial_zF(z)h+\partial_{\overline z}F(z)\overline h$.
Thus $D(v,w)$ is a real symmetric matrix satisfying
$F(w)-F(v)=D(v,w)(w-v)$ and $|D(v,w)|\lesssim_d|v|^{4/d}+|w|^{4/d}$.

Suppose that each of $v$ and $w$ is either identically zero
or within $2\delta_0$ of $u(t)$ in $L^2$.
Using \eqref{eq:compact-core-coefficient} with $h=0$, the inequality
$|v|^{4/d}\lesssim_d|u|^{4/d}+|v-u|^{4/d}$, and its analogue for $w$,
we may decompose $D(v,w)$ into two real symmetric matrices satisfying
\begin{equation}\label{eq:elliptic-D-split}
	D(v,w)=D_s(v,w)+D_c(v,w),\quad
	\|D_s(v,w)\|_{d/2}\le\eps,\quad
	\|D_c(v,w)\|_\infty\le C_\eps N_j^2,
\end{equation}
provided that $\delta_0$ is sufficiently small depending
on $\eps$.
	
	Set $R_m=(\mathcal L_a+m^2)^{-1}$. By \eqref{eq:form}, Sobolev embedding,
	duality, and Lemma~\ref{lem:multiplier-bernstein}, we have
	\begin{equation}\label{eq:resolvent-bounds}
		\begin{gathered}
			\|R_mY\|_{H_m}+\|R_mY\|_{\frac{2d}{d-2}}
			\lesssim\|Y\|_{\frac{2d}{d+2}},\\
			\|R_m\|_{L^{\frac{2d}{d-2}}\to L^{\frac{2d}{d-2}}}\lesssim m^{-2},
			\qquad \|R_m\|_{L^2\to H_m}\le m^{-1}.
		\end{gathered}
	\end{equation}
	Combining these estimates with \eqref{eq:elliptic-D-split}
	and applying H\"older's inequality, we obtain
	\begin{equation}\label{eq:elliptic-RD-small}
		\|R_mD\|_{H_m\to H_m}
		+\|R_mD\|_{L^{\frac{2d}{d-2}}\to L^{\frac{2d}{d-2}}}
		\lesssim\eps+C_\eps(N_j/m)^2<1/2,
	\end{equation}
	by choosing $\eps$ sufficiently small, $\delta_0$ accordingly,
	and then $C_0$ sufficiently large.
	
	We now construct $z_m$ by writing $z_m=u_m+\xi_m$.
	Using the averaged equation \eqref{eq:averaged-nls} for $u_m$, we see that
	\eqref{eq:elliptic-comparison} is equivalent to the fixed-point equation
	\[
	\xi_m=\Phi_m(\xi_m):=\mu R_m[e_m-F(u_m+\xi_m)+F(u_m)].
	\]
	We claim that $\Phi_m$ is a contraction on the closed ball
	$\{\xi\in H_m:\|\xi\|_{H_m}\le\delta_0m\}$.
	Indeed, by \eqref{eq:average-short-time} and the definition of the $H_m$ norm,
	for any $\xi$ in this ball we have
	\[
	\|u_m+\xi-u\|_2
	\le\|u_m-u\|_2+m^{-1}\|\xi\|_{H_m}
	\le2\delta_0,
	\]
	for sufficiently large $C_0$. Thus, for any $\xi,\widetilde\xi$ in the ball,
	$D(u_m+\xi,u_m+\widetilde\xi)$ admits the decomposition
	\eqref{eq:elliptic-D-split}, and the operator bound \eqref{eq:elliptic-RD-small} gives
	\[
	\begin{aligned}
		\|\Phi_m(\xi)-\Phi_m(\widetilde\xi)\|_{H_m}
		&=\|R_mD(u_m+\xi,u_m+\widetilde\xi)(\xi-\widetilde\xi)\|_{H_m} \le\tfrac12\|\xi-\widetilde\xi\|_{H_m}.
	\end{aligned}
	\]
	Moreover, applying \eqref{eq:resolvent-bounds} to $e_m$ and increasing
	$C_0$ if necessary, we obtain
	\[
	\|\Phi_m(0)\|_{H_m}=	\|R_me_m\|_{H_m}
	\lesssim\|e_m\|_{\frac{2d}{d+2}}
	=m\,o_{m/N_j}(1)\le\delta_0m/4.
	\]
	Consequently,  $	\|\Phi_m(\xi)\|_{H_m}
	\le\|\Phi_m(0)\|_{H_m}+\tfrac12\|\xi\|_{H_m}
	\le\tfrac34\delta_0m.$ 
	
	The contraction mapping argument therefore gives a unique
	fixed point $\xi_m$ in the ball. In particular,
	$\|\xi_m\|_{H_m}\le2\|\Phi_m(0)\|_{H_m} \lesssim\|e_m\|_{\frac{2d}{d+2}}$,
	so $\xi_m$ lies strictly inside the ball. Sobolev embedding
	and the equivalence of norms in \eqref{eq:form} now give \eqref{eq:elliptic-correction-bound}.
	
	To establish the time regularity of $z_m$, we apply the
	implicit function theorem to \eqref{eq:elliptic-comparison},
	viewing $H^1$ and $H^{-1}$ as real Banach spaces.
	The right-hand side of \eqref{eq:elliptic-comparison}
	is continuously differentiable in time, and the map
	$F:H^1\to H^{-1}$ is continuously differentiable.
	Moreover, by \eqref{eq:elliptic-RD-small}, the linearized operator
	\[
	\mathcal L_a+m^2+\mu D(z_m,z_m)
	=(\mathcal L_a+m^2)(1+\mu R_mD(z_m,z_m))
	\]
	is invertible from $H^1$ to $H^{-1}$.
	The implicit function theorem therefore gives a local
	$C^1$ solution branch through $z_m(t_0)$ for each $t_0\in J_j$.
	By continuity, this solution branch remains inside the
	contraction ball for $t$ sufficiently close to $t_0$,
	since $z_m(t_0)$ lies strictly inside the ball.
	By uniqueness of the fixed point, the local solution
	branch coincides with $z_m$. Since $t_0$ is arbitrary,
	we conclude that $z_m\in C_t^1H_x^1$.
	
Finally, we prove the bounds for $z_L$ in \eqref{eq:rigidity-inputs}.
Since $z_m=u_m+\xi_m$, the triangle inequality, the definition of $H_m$,
and \eqref{eq:form} give the first inequality below. Applying
\eqref{eq:elliptic-correction-bound} and the pointwise bounds for
$u_m$ and $e_m$, we obtain
\begin{equation}\label{eq:elliptic-pointwise}
\begin{aligned}
	\|z_m-u\|_2+m^{-1}\|\nabla z_m\|_2
	&\quad\lesssim
	\|u_m-u\|_2+m^{-1}\|\nabla u_m\|_2
	+m^{-1}\|\xi_m\|_{H_m}\\
	&\quad\lesssim
	\|u_m-u\|_2+m^{-1}\|\nabla u_m\|_2
	+m^{-1}\|e_m\|_{\frac{2d}{d+2}}\\
	&\quad=o_{m/N_j}(1),
\end{aligned}
\end{equation}
uniformly on $J_j$. For $m=L\sim K$ and sufficiently large $K$, the condition
$m\ge C_0N_j$ holds on every characteristic interval
$J_j\subset I$, since $N_j\le1$.
Thus the preceding construction and regularity argument
apply on the whole interval $I$, giving $z_L\in C^1(I;H^1)$.
Since $L/N_j\ge L\sim K$, applying \eqref{eq:elliptic-pointwise}
with $m=L$ and taking the supremum over $J_j\subset I$ gives
\[
\|z_L-u\|_{L_t^\infty L_x^2(I)}=o_K(1),
\qquad
\sup_{t\in I}\|\nabla z_L(t)\|_2=o_K(K).
\]
Moreover, since $E_L=I$, \eqref{eq:elliptic-correction-bound} and
\eqref{eq:average-time-bounds} with $m=L$ give
\[
\begin{aligned}
	\|z_L-u\|_{L_t^2L_x^{\frac{2d}{d-2}}(I)}
	&\le
	\|u_L-u\|_{L_t^2L_x^{\frac{2d}{d-2}}(I)}
	+\|\xi_L\|_{L_t^2L_x^{\frac{2d}{d-2}}(I)}\\
	&\lesssim
	\|u_L-u\|_{L_t^2L_x^{\frac{2d}{d-2}}(I)}
	+\|e_L\|_{L_t^2L_x^{\frac{2d}{d+2}}(I)}\\
	&=o_K(1).
\end{aligned}
\]
Combining this estimate with \eqref{eq:localendpoint},
we obtain
 $\sup_{J_j\subset I}
 \|z_L\|_{L_t^2L_x^{\frac{2d}{d-2}}(J_j)}
 \lesssim_u1.$ 
This proves \eqref{eq:rigidity-inputs} and completes the proof of
Proposition~\ref{prop:elliptic-branch}.
\end{proof}

	To control the evolution error $G_L$ in \eqref{eq:approx-evolution}
	and the weighted derivative of $z_L$ in \eqref{eq:elliptic-multiplier-main},
	we use the following bounds for the inverse of the linearized elliptic operator.
\begin{lemma}
	Let $\delta_0$ and $C_0$ be chosen as in the proof of
	Proposition~\ref{prop:elliptic-branch}.
	Fix $t\in J_j$ and $m\ge C_0N_j$.
Let $D=D(v,w)$, where each $f\in\{v,w\}$ is either
identically zero or satisfies $\|f-u(t)\|_2\le2\delta_0$.
	Then the inverse operator
	$S_m=(\mathcal L_a+m^2+\mu D)^{-1}$ satisfies
	\begin{equation}\label{eq:inverse-endpoints}
		\|S_m\|_{L^{\frac{2d}{d-2}}\to L^{\frac{2d}{d-2}}}
		+\|S_m\|_{L^{\frac{2d}{d+2}}\to L^{\frac{2d}{d+2}}}
		\lesssim m^{-2}.
	\end{equation}
	Moreover, if $D=D(0,z_m)$, or if
	$D=D(z_{m/2},z_m)$ with $m/2\ge C_0N_j$, then
	\begin{equation}\label{eq:weighted-inverse}
		\|\min(1,m|x|)\nabla S_mY\|_{\frac{2d}{d-2}}
		\lesssim_u m^{-1}\|Y\|_{\frac{2d}{d-2}},
		\qquad Y\in L^2\cap L^{\frac{2d}{d-2}}.
	\end{equation}
\end{lemma}
	
	\begin{proof}
		Write $S_m=(I+\mu R_mD)^{-1}R_m$. By \eqref{eq:elliptic-RD-small},
		the Neumann series for $(I+\mu R_mD)^{-1}$ converges in operator norm
		on $L^{2d/(d-2)}$. The first bound in \eqref{eq:inverse-endpoints}
		then follows from \eqref{eq:resolvent-bounds}, and the second follows
		by duality. 
		
To prove \eqref{eq:weighted-inverse}, by scaling we may
assume $m=1$. Set
\begin{equation}\label{eq:unit-scale-definitions}
g=S_1Y,\qquad \theta(x)=\min\{1,|x|\}.
\end{equation}
By the definition of $S_1$, we have
\begin{equation}\label{eq:unit-resolvent-equation}
-\Delta g+a|x|^{-2}g+g+\mu Dg=Y.
\end{equation}
	Since $D=D(0,z_m)$ or $D=D(z_{m/2},z_m)$,
	the estimates in
	Proposition~\ref{prop:elliptic-branch} ensure that
	\eqref{eq:elliptic-D-split} applies.
	Under the above rescaling, the $L^{d/2}$ norm of $D_s$
	is invariant, while the $L^\infty$ norm of $D_c$
	is multiplied by $m^{-2}$.
	Thus, using $m\ge C_0N_j$ and retaining the original
	notation, we have 
	$D=D_s+D_c$ with $\|D_s\|_{d/2}\le\eps$ and $\|D_c\|_\infty\lesssim_u1$.
To apply local elliptic regularity away from the origin,
we cover the region $0<|x|\le1$ by dyadic annuli
$A_j=\{x:2^{-j-1}\le|x|\le2^{-j}\}$ for $j\ge0$,
with enlarged annuli
$A_j^*=\{x:2^{-j-2}<|x|<2^{-j+1}\}$.
We cover the region $|x|\ge1$ by fixed-size balls
with slightly enlarged balls that remain away from the origin.
The enlarged regions can be chosen to have bounded overlap.
For each region $A$, we denote its enlarged region by $A^*$
and its spatial scale by $\ell$, where $\ell=2^{-j}$ for
the annulus $A_j$ and $\ell=1$ for the balls.
Then, on $A^*$, we have $\theta(x)\sim\ell$ and $\ell^2|x|^{-2}\lesssim1$.
	
For every $d\ge3$, we apply the interior
$W^{2,2}$ estimate and Sobolev embedding to obtain
\begin{equation}\label{eq:rescaled-interior-gradient}
\ell\|\nabla g\|_{L^{\frac{2d}{d-2}}(A)}
\lesssim_d
\ell^{-1}\|g\|_{L^2(A^*)}
+\ell\|\Delta g\|_{L^2(A^*)}.
\end{equation}

For $d\ge5$, the Sobolev embedding
$W^{2,2}\hookrightarrow L^{\frac{2d}{d-4}}$
allows us to include
$\ell\|g\|_{L^{\frac{2d}{d-4}}(A)}$
on the left-hand side of \eqref{eq:rescaled-interior-gradient}.
Using \eqref{eq:unit-resolvent-equation},
H\"older's inequality, and
$\ell^2|x|^{-2}\lesssim1$ on $A^*$, we obtain
\[
\begin{aligned}
	&\ell\left(\|\nabla g\|_{L^{\frac{2d}{d-2}}(A)}
	+\|g\|_{L^{\frac{2d}{d-4}}(A)}\right)\lesssim_{a,d}
	\|g\|_{L^{\frac{2d}{d-2}}(A^*)}
	+\ell^2\|Y-\mu D_cg\|_{L^{\frac{2d}{d-2}}(A^*)}
	+\ell\|D_sg\|_{L^2(A^*)}.
\end{aligned}
\]
Since $\theta\sim\ell$ on $A^*$ and $\ell\le1$,
summing over all regions $A$ and using bounded overlap
and the embedding
$\ell^2\subset\ell^{\frac{2d}{d-2}}
\subset\ell^{\frac{2d}{d-4}}$, we have
\[
\begin{aligned}
	\|\theta\nabla g\|_{\frac{2d}{d-2}}
	+\|\theta g\|_{\frac{2d}{d-4}}
	\lesssim_{a,d}
	\|g\|_{\frac{2d}{d-2}}
	+\|Y-\mu D_cg\|_{\frac{2d}{d-2}}
	+\|\theta D_sg\|_2.
\end{aligned}
\]
By \eqref{eq:elliptic-D-split} and H\"older's inequality,
$\|\theta D_sg\|_2\le\eps\|\theta g\|_{\frac{2d}{d-4}}$,
so we may absorb this term into the left-hand side for sufficiently small $\eps$.
Since $g=S_1Y$ by \eqref{eq:unit-scale-definitions}, the estimate
\eqref{eq:inverse-endpoints} at $m=1$ and the bound $\|D_c\|_\infty\lesssim_u1$
give $\|\theta\nabla g\|_{\frac{2d}{d-2}}+\|\theta g\|_{\frac{2d}{d-4}}
\lesssim_u\|Y\|_{\frac{2d}{d-2}}$.

For $d=3,4$, by \eqref{eq:elliptic-pointwise} and mass
conservation, the functions $v,w$ defining $D(v,w)$
are uniformly bounded in $H^1$ after rescaling to $m=1$.
Thus, by the Sobolev embedding $H^1\hookrightarrow L^4$, we obtain
\[
\|D(v,w)\|_d \lesssim_d \|v\|_4^{4/d}+\|w\|_4^{4/d}
\lesssim_d \|v\|_{H^1}^{4/d}+\|w\|_{H^1}^{4/d} \lesssim_u 1.
\]
Consequently, H\"older's inequality gives
$\|Dg\|_2\le\|D\|_d\|g\|_{\frac{2d}{d-2}}\lesssim_u\|g\|_{\frac{2d}{d-2}}$.
Using \eqref{eq:unit-resolvent-equation} in
\eqref{eq:rescaled-interior-gradient} and summing
over the cover as above, we obtain
\[
\|\theta\nabla g\|_{\frac{2d}{d-2}}
\lesssim_u
\|Y\|_{\frac{2d}{d-2}}+\|g\|_{\frac{2d}{d-2}}
\lesssim_u\|Y\|_{\frac{2d}{d-2}},
\]
where the last inequality follows from
\eqref{eq:inverse-endpoints}.
In both cases, rescaling back to general $m$
proves \eqref{eq:weighted-inverse}.
	\end{proof}
	
	We now apply these inverse estimates to complete the proof of
	Proposition~\ref{prop:elliptic-approximation}.

	\begin{proof}[Proof of Proposition~\ref{prop:elliptic-approximation}]
		Proposition~\ref{prop:elliptic-branch} gives $z_L\in C^1(I;H^1)$
		and the bounds in \eqref{eq:rigidity-inputs}. It remains to prove the
		multiplier estimate \eqref{eq:elliptic-multiplier-main} and to bound
		the evolution error in \eqref{eq:approx-evolution}.

	For each characteristic interval $J_j\subset I$, let $m_j$
	be the unique dyadic number satisfying
	$C_0N_j\le m_j<2C_0N_j$.
	We first estimate $b\cdot\nabla z_{m_j}$ on $J_j$
	and then pass from $m_j$ to $L$ by comparing the elliptic
	approximations at consecutive dyadic scales.
	
	Averaging the local bound \eqref{eq:localendpoint}
	on $J_j^+$ and using \eqref{E2}, we obtain
	\begin{equation}\label{eq:base-scale-source}
		\|iu_{m_j}'+m_j^2u_{m_j}\|_{L_t^2L_x^{\frac{2d}{d-2}}(J_j)}
		\lesssim_u m_j^2.
	\end{equation}
	Since $F(z_{m_j})=D(0,z_{m_j})z_{m_j}$,
	\eqref{eq:elliptic-comparison} gives
	$z_{m_j}=S_{m_j}(iu_{m_j}'+m_j^2u_{m_j})$,
	with  $D=D(0,z_{m_j})$.
	Moreover, by \eqref{eq:multiplier-spatial-bounds} and
	$m_j\ge N_j$, we have $|b|\le C_b\min\{1,m_j|x|\}$ on $J_j$.
	Applying \eqref{eq:weighted-inverse} and then \eqref{eq:base-scale-source}, we obtain
	\[
	\begin{aligned}
		\|b\cdot\nabla z_{m_j}\|_{L_t^2L_x^{\frac{2d}{d-2}}(J_j)}
		&\lesssim_u C_bm_j^{-1}
		\|iu_{m_j}'+m_j^2u_{m_j}\|_{L_t^2L_x^{\frac{2d}{d-2}}(J_j)}\\
		&\lesssim_u C_bm_j\lesssim_u C_bN_j.
	\end{aligned}
	\]
	
	For each dyadic $m\le L$, recall that
	$E_m=I_{m/2}=\bigcup_{2m_j\le m}J_j$,
	so both $z_m$ and $z_{m/2}$ are defined on $E_m$.
	Subtracting \eqref{eq:elliptic-comparison} at these two
	scales, we obtain
	\[
	\begin{aligned}
		&(\mathcal L_a+m^2+\mu D(z_{m/2},z_m))(z_m-z_{m/2})=i(u_m'-u_{m/2}')+m^2(u_m-u_{m/2})
		-\tfrac34m^2\xi_{m/2}.
	\end{aligned}
	\]
	By \eqref{eq:average-time-bounds} and the bound for
	$\xi_{m/2}$ in Proposition~\ref{prop:elliptic-branch},
	the right-hand side is bounded by
	$m^2\sqrt{K/m}$ in $L_t^2L_x^{\frac{2d}{d-2}}(E_m)$. 
	Since $|b|\le C_b\min\{1,m|x|\}$ on $E_m$,
	applying \eqref{eq:weighted-inverse} yields
  $	\|b\cdot\nabla(z_m-z_{m/2})\|_{L_t^2L_x^{\frac{2d}{d-2}}(E_m)}
  \lesssim_u C_b\sqrt{Km}.$ 
	
	On each $J_j$, we have
	$z_L=z_{m_j}+\sum_{2m_j\le m\le L}(z_m-z_{m/2})$.
	We take the square sum of the bounds for $b\cdot\nabla z_{m_j}$ over $j$
	and sum the bounds for the differences over dyadic $m$.
	Using \eqref{eq:sumK} and $L\sim K$, we obtain
\begin{equation}
		\begin{aligned}
		\|b\cdot\nabla z_L\|_{L_t^2L_x^{\frac{2d}{d-2}}(I)}
		&\lesssim_u C_b\left[
		\Bigl(\sum_j N_j^2\Bigr)^{1/2}
		+\sum_{m\le L}\sqrt{Km}\right] \lesssim_u C_bK.
	\end{aligned}\label{E123}
\end{equation}
		Since $|\operatorname{div}b|\le C_bN_j$ on each $J_j$,
		the local estimate \eqref{eq:rigidity-inputs} gives
		$\|(\operatorname{div}b)z_L\|_{L_t^2L_x^{\frac{2d}{d-2}}(J_j)}
		\lesssim_u C_bN_j$. By \eqref{eq:sumK}, the square sum of these
		bounds is $\lesssim_u C_b\sqrt K$. Combining this estimate with
		the bound  (\ref{E123}) proves
		\eqref{eq:elliptic-multiplier-main}.

It remains to bound the evolution error $G_L$ in \eqref{eq:approx-evolution}.
Since $z_L=u_L+\xi_L$, the elliptic equation \eqref{eq:elliptic-comparison}
at $m=L$ gives $\mathcal L_az_L+\mu F(z_L)=iu_L'-L^2\xi_L\in C(I;L^2)$,
so $G_L=i\xi_L'+L^2\xi_L$. Subtracting the averaged equation
\eqref{eq:averaged-nls} at $m=L$ from the elliptic equation gives
$(\mathcal L_a+L^2)\xi_L+\mu F(z_L)=\mu Q_LF(u)$.
Using $F(z_L)-F(u_L)=D(u_L,z_L)\xi_L$ in the above identity,
and differentiating the same identity in $H^{-1}$ with
$z_L'=u_L'+\xi_L'$, we obtain, respectively,
\[
\begin{aligned}
	(\mathcal L_a+L^2+\mu D(u_L,z_L))\xi_L
	&=\mu e_L,\\
	(\mathcal L_a+L^2+\mu D(z_L,z_L))\xi_L'
	&=\mu[(Q_LF(u))'-D(z_L,z_L)u_L'].
\end{aligned}
\]
By \eqref{eq:average-short-time} and
\eqref{eq:elliptic-pointwise}, both $u_L$ and $z_L$
are sufficiently close to $u$ in $L_t^\infty L_x^2(I)$,
so that \eqref{eq:inverse-endpoints} applies to both
linearized operators above:
\[
\begin{aligned}
	&L^2\|\xi_L\|_{L_t^2L_x^{\frac{2d}{d+2}}(I)}
	+\|\xi_L'\|_{L_t^2L_x^{\frac{2d}{d+2}}(I)}\\
	&\quad\lesssim_u
	\|e_L\|_{L_t^2L_x^{\frac{2d}{d+2}}(I)}
	+L^{-2}\Big(
	\|(Q_LF(u))'\|_{L_t^2L_x^{\frac{2d}{d+2}}(I)}
	+\|u_L'\|_{L_t^2L_x^{\frac{2d}{d-2}}(I)}
	\Big) =o_K(1),
\end{aligned}
\]
where the last step follows from \eqref{eq:average-time-bounds}
with $m=L$. Recalling that $G_L=i\xi_L'+L^2\xi_L$, we conclude that
$\|G_L\|_{L_t^2L_x^{\frac{2d}{d+2}}(I)}=o_K(1)$,
which proves \eqref{eq:approx-evolution} and completes
the proof of Proposition~\ref{prop:elliptic-approximation}.
	\end{proof}
	
\section{Smoothing the frequency scale}\label{app:smoothing}

In this appendix, we prove Lemma~\ref{lem:smoothed-scale} by adapting the
smoothing algorithm of \cite[Section~4]{DodsonFocus}.  See also  \cite[Appendix~A.1]{LMZ}.
Let $J_j=[t_j,t_{j+1}]$ and $N_j=N(t_j)$ be as in \eqref{eq:characteristic}.
Choose $J_0>1$ such that $J_0^{-1}\le N_{j+1}/N_j\le J_0$.
Rounding the endpoint values down to powers of $J_0$ and interpolating
linearly on each $J_j$, we obtain a scale $0<\widetilde N\le1$,
$\widetilde N\sim_u N$, satisfying
\[
\widetilde N(t_j)=J_0^{i_j},\qquad i_j\in\Z_{\le0},\qquad
\frac{\widetilde N(t_j)}{\widetilde N(t_{j+1})}
\in\{1,J_0,J_0^{-1}\}.
\]
Using \eqref{eq:characteristic} and the construction of $\widetilde N$,
we obtain
\begin{equation}\label{eq:quantized-cell-clock}
	\int_{J_j}N(t)^2\dd t\sim_u1,\qquad
	|\widetilde N'|\lesssim_u\widetilde N^3\quad\text{a.e.}
\end{equation}

\begin{definition}[Peaks and valleys]\label{def:peaks-valleys}
	Let $f:[0,\infty)\to(0,\infty)$ be a continuous function
	which is linear on each characteristic interval $J_j$.
	Assume that
	\[
	f(t_j)=J_0^{i_j},\qquad i_j\in\Z,\qquad
	\frac{f(t_j)}{f(t_{j+1})}\in\{1,J_0,J_0^{-1}\}.
	\]
	Let $[a,b]$ consist of $l$ consecutive characteristic
	intervals on which $f$ is constant, with adjacent
	intervals $[a_-,a]$ and $[b,b_+]$. We call $[a,b]$ a peak
	(resp. valley) of length $l$ if
	\[
	f(a_-)=f(b_+)=J_0^{-1}f(a)
	\quad\text{(resp. }J_0f(a)\text{)}.
	\]
	The case $a=b$ corresponds to length zero.
	We consider only interior peaks and valleys, so both
	adjacent intervals exist.
	For a peak $p=[a,b]$, we call the constant value of $f$
	on $p$ its height and denote it by $f(p):=f(a)=f(b)$.
\end{definition}

\begin{lemma}[Total variation]\label{lem:peak-variation}
	For $f$ as in Definition~\ref{def:peaks-valleys}
	with $0<f\le1$, we have
	\[
	\int_0^T|f'(t)|\dd t
	\le2\sum_{p\subset(0,T)}f(p)+4,
	\]
	where the sum is over all peaks contained in $(0,T)$.
\end{lemma}

\begin{proof}
	Between consecutive peaks $p$ and $q$, the total variation
	of $f$ is at most $f(p)+f(q)$. Summing over all such pairs
	and using $0<f\le1$ to control the two boundary contributions,
	we obtain the desired estimate.
\end{proof}

We now construct the smoothed scales $\{n_k\}_{k\ge0}$
inductively, starting with $n_0=\widetilde N$.
For each peak $[a,b]$ of $n_k$, with adjacent intervals
$[a_-,a]$ and $[b,b_+]$, we set
\[
n_{k+1}(t)=n_k(a_-)=n_k(b_+)=J_0^{-1}n_k(a),
\qquad t\in[a_-,b_+],
\]
and set $n_{k+1}=n_k$ elsewhere.

	\begin{definition}[Parent peaks]
		A peak $p$ of $n_k$ is a parent of a peak $q$ of $n_{k+1}$ if $p\subset q$.
	\end{definition}
	
	\begin{proposition}
		The scales $n_k$ satisfy the following properties:
		\begin{enumerate}[label=\textup{(\roman*)}]
			\item $J_0^{-1}n_k\le n_{k+1}\le n_k$, and
			\begin{equation}\label{eq:smoothed-scale-pointwise}
				J_0^{-k}\widetilde N\le n_k\le\widetilde N,\qquad |n_k'|\lesssim_u n_k^3\quad\text{a.e.}
			\end{equation}
			\item Every peak of $n_k$ is either contained in or disjoint
			from any given peak of $n_{k+1}$; each peak of $n_{k+1}$ has a parent.
			\item Each peak of $n_k$ contains at least $2k$ characteristic intervals.
			\item For $k\ge1$ and $I=[0,T]$,
			\begin{equation}\label{eq:peak-variation-upper}
				\int_I|n_k'(t)|\dd t\lesssim_u1+\frac1k\int_I n_k(t)N(t)^2\dd t.
			\end{equation}
		\end{enumerate}
		The implicit constants in (i)--(iv) are independent of $k$ and $T$.
	\end{proposition}
\begin{proof}
	(i) and (ii) follow directly from the construction of  $n_k(t)$ and  \eqref{eq:quantized-cell-clock}.
	
	(iii) In the construction of   $n_k$,  the two small intervals adjacent to each peak of  $n_{k-1}$ are modified. Thus, each iteration adds at least 2 small intervals.

	To prove (iv), let $p_\ell^{(k)}$ be the peaks of $n_k$
	contained in $(0,T)$. By \eqref{eq:quantized-cell-clock},
	(iii), and Lemma~\ref{lem:peak-variation}, we have
	\begin{equation}
		\begin{aligned}
			\int_I n_kN^2\dd t
			&\ge\sum_\ell\sum_{J_j\subset p_\ell^{(k)}}
			\int_{J_j}n_kN^2\dd t\gtrsim_u 2k\sum_\ell n_k(p_\ell^{(k)}) \ge k\int_I|n_k'(t)|\dd t-4k.
		\end{aligned}
	\end{equation}
	This yields \eqref{eq:peak-variation-upper}.
\end{proof}
	
	\begin{proof}[Proof of Lemma~\ref{lem:smoothed-scale}]
		Set $n=n_k$. Since $\widetilde N\sim_u N$, \eqref{eq:smoothed-scale-pointwise}
		gives \eqref{eq:smoothing-comparison} and $\int_I nN^2\dd t\gtrsim_u J_0^{-k}K(I)$.
		Using \eqref{eq:smoothed-scale-pointwise} and \eqref{eq:peak-variation-upper}, we obtain
		\[
		\int_I\frac{|n'|^2}{n^3}\dd t\lesssim_u\int_I|n'|\dd t
		\lesssim_u1+\frac1k\int_I nN^2\dd t,
		\]
		which proves \eqref{eq:smoothing-variation}. Moreover, by the construction of  $n_k$, we have  
		$\sup_{J_j}n\le J_0\inf_{J_j}n$. Finally, by \eqref{eq:quantized-cell-clock},
		\[
		\sum_{J_j\subset I}\sup_{J_j}n\lesssim_u\sum_{J_j\subset I}\int_{J_j}nN^2\dd t
		\le\int_I nN^2\dd t.
		\]
		This gives \eqref{eq:cell-n-sum} and completes the proof of Lemma \ref{lem:smoothed-scale}.
	\end{proof}

	\section*{Acknowledgements}
	Xuan Liu acknowledges support from the National Natural Science Foundation of China under Grant No.~12501314.  
	
	\section*{Declaration of AI use}
	During the preparation of this manuscript, the author used ChatGPT for mathematical discussion, development and checking of draft arguments, integration of working manuscripts, editorial revision, assistance with \LaTeX, and checks of references and consistency. The author retains full responsibility for the mathematical arguments, results, and final text.

\end{document}